\documentclass[a4paper,11pt]{article}
\usepackage{amsfonts,amsmath,amssymb,amsthm,mathtools,verbatim,placeins,comment,placeins,caption,subcaption,enumerate,bm,graphicx,fancyvrb,dsfont}
\usepackage[dvipsnames]{xcolor}
\usepackage{geometry}
\usepackage{pgfplots}
\pgfplotsset{compat=1.17}
\usepackage{float}
\usepackage[pdfauthor={DG},pdfstartview={FitH},colorlinks=true,citecolor=blue,urlcolor=blue,linkcolor=blue]{hyperref}
\usepackage[english]{babel}
\usepackage[sort&compress]{natbib}

\newtheorem{theorem}{Theorem}
\newtheorem{lemma}{Lemma}

\newtheorem{proposition}{Proposition}

\newcounter{nassumption}
\renewcommand{\thenassumption}{A\arabic{nassumption}}
\newenvironment{nassumption}[1]{\refstepcounter{nassumption}\begin{trivlist}\item[\hskip\labelsep\textbf{Assumption \thenassumption#1.}]\itshape}{\end{trivlist}}
\newcommand{\Aone}{\textup{\ref{assum-kernel-1}}$(\delta)$}
\newcommand{\Atwo}[1][\beta]{\textup{\ref{assum-kernel-2}}$(\delta,#1)$}
\newcommand{\Athree}{\textup{\ref{assum-psi}}$(\delta)$}
\newcommand{\Afour}{\textup{\ref{assum-pitilde}}$(\alpha)$}
\newcommand{\Afive}{\textup{\ref{assum-stable}}$(\gamma)$}
\newcommand{\Asix}{\textup{\ref{assum-levym}}$(\beta)$}

\theoremstyle{remark}
\newtheorem{remark}{Remark}

\newcommand{\E}{\mathbb{E}}

\newcommand{\R}{\mathbb{R}}
\newcommand\1{\mathbf{1}}

\newcommand\A{\mathcal{A}}

\newcommand\mS{\mathcal{S}}

\DeclareMathOperator{\Leb}{Leb}
\newcommand{\Var}{\mathop{\mathrm{Var}}}
\newcommand{\Cov}{\mathop{\mathrm{Cov}}}

\newcommand{\fdd}{\xrightarrow{\mathrm{fdd}}}
\newcommand{\grayrule}{\noalign{\vskip2pt{\color{black!30}\hrule height 0.4pt}\vskip2pt}}

\usepackage{booktabs}
\usepackage{multirow}
\usepackage{colortbl}
\usepackage{bera}
\usepackage{xurl}
\usepackage{appendix}

\usepackage{authblk}

\makeatletter
\let\@fnsymbol\@alph
\makeatother

\title{Limit theorems for integrated mixed moving average processes}

\author[1]{Danijel Grahovac\thanks{dgrahova@mathos.hr}}
\author[1]{Magdalena Mikić\thanks{mmikic1@mathos.hr}}

\affil[1]{School of Applied Mathematics and Informatics, J.~J.~Strossmayer University of Osijek, Trg Ljudevita Gaja 6, 31000 Osijek, Croatia}

\begin{document}

\maketitle

\bigskip

\noindent \textbf{Abstract: }We prove limit theorems for integrated mixed moving average processes with general nonnegative causal kernels. Depending on the mixing measure, the kernel, and the L\'evy seed, the limit of the normalized integrated process is Brownian motion, fractional Brownian motion, a stable L\'evy process, or a stable self-similar process with stationary and dependent increments. The limiting behavior reflects an interplay between the dependence structure and the tails of the L\'evy seed. Under long-range dependence, the limit may be Gaussian even if the L\'evy seed has infinite variance, and it may be a stable L\'evy process even if the L\'evy seed has finite variance. The general results are illustrated on several classes of mixed moving average processes, where they unify and extend known limit theorems and provide new ones.

\bigskip

\noindent \textbf{Keywords:} mixed moving average processes; limit theorems; long-range dependence; infinitely divisible processes; self-similar processes\\

\noindent \textbf{MSC:} 60F05; 60G10; 60E07

\bigskip

\noindent\textbf{Funding: } This work was supported by the Croatian Science Foundation (HRZZ) grant Scaling in Stochastic Models (IP-2022-10-8081).

\bigskip
\section{Introduction}

A mixed moving average (MMA) process is a stationary process of the form
\begin{equation*}
	X(t)=\int_{V\times\R} f(x,t-s)\,\Lambda(dx,ds), \quad t\in\R,
\end{equation*}
where $\Lambda$ is a homogeneous L\'evy basis on $V\times\R$ and $f$ is a deterministic kernel. The L\'evy basis $\Lambda$ has control measure $\pi\times\Leb$, and its distribution is determined by the L\'evy seed $L$, an infinitely divisible random variable such that $\Lambda(A)$ has the distribution of $L$ whenever $(\pi\times\Leb)(A)=1$. For each $x\in V$, the function $f(x,\cdot)$ describes how a jump of the noise placed at $x$ is spread over time, and the measure $\pi$ describes how the different kernels are mixed. MMA processes were introduced in \cite{surgailis1993mma} in the stable case. The class contains L\'evy-driven moving averages, superpositions of Ornstein--Uhlenbeck type processes (supOU) \cite{barndorff2000supOU}, trawl processes \cite{barndorff2011statID}, superpositions of fractional Ornstein--Uhlenbeck processes \cite{grahovac2026marcinkiewicz,wolpert2005fou} and of CARMA processes \cite{grahovac2026superpositions}, and it is one of the building blocks of ambit stochastics \cite{barndorff2018ambit}. The marginal distribution and the dependence structure depend jointly on $f$, $\pi$, and $L$. For square-integrable processes, the correlation function depends only on $f$ and $\pi$.

We study the integrated process $X^*(t)=\int_0^t X(u)\,du$, $t\geq0$, and look for normalizing constants $A_T>0$ and a limiting process $Z$ such that
\begin{equation*}
	\left\{A_T^{-1}X^*(Tt)\right\}\fdd\left\{Z(t)\right\}, \quad T\to\infty.
\end{equation*}
For particular kernels, the answer is known to be surprisingly rich. For supOU processes, the limit may be Brownian motion, fractional Brownian motion, a stable L\'evy process, or a stable process with dependent increments, depending on the L\'evy seed and on the measure $\pi$ \cite{grahovac2019,grahovac2020}. For trawl processes, limit theorems of the same type were obtained in \cite{talarczyk2020} for symmetric L\'evy bases, and for partial sums of discretized trawl processes in \cite{pakkanen2021}. For partial sums of discrete-time moving averages with regularly varying innovations, stable L\'evy limits were obtained in \cite{avram1992weak} and \cite{davis1985limit}.

For general MMA processes, the available results are of a different type: central limit theorems for the sample mean under weak dependence were obtained in \cite{curato2019}, and Marcinkiewicz--Zygmund-type strong laws of large numbers for the integrated process in \cite{grahovac2026marcinkiewicz}. Non-Gaussian limits and limits under long-range dependence have so far been obtained only for the particular classes above.

We show that these limits are not a feature of particular kernels, but of the mixed moving average structure itself. For general MMA processes with nonnegative causal kernels, we prove five limit theorems, which together describe the limit of the integrated process in terms of the tail of the total mass of the kernels under $\pi$, an exponent $\delta\geq0$ relating the amplitude of a kernel to its time scale, and the L\'evy seed $L$, through the presence of a Gaussian part and the behavior of its L\'evy measure at infinity and near zero. For supOU and trawl processes, $\delta=0$, while for $\delta>0$ the self-similarity indices of the limits with dependent increments depend on $\delta$. As special cases, we recover the limit theorems for supOU and trawl processes under weaker assumptions, and we obtain new ones for superpositions of fractional Ornstein--Uhlenbeck and of CAR(2) processes. The limit with dependent increments is a stable self-similar mixed moving average with stationary increments. In the symmetric case, it is a dilated fractional stable motion in the sense of \cite{pipiras2002structure,pipiras2004dilated}, and for the trawl kernel it reduces to the Telecom process \cite{kaj2008convergence,pipiras2017long}.

Before turning to the general setting, we use the remainder of this section to present the results in a simple model case, which involves four parameters and already exhibits all the limits and the transitions between them.

\subsection{A model case}\label{sec:intro:model}

Let $V=(0,\infty)$, $\delta\geq0$, and suppose that all kernels have the same shape, given by a bounded probability density $\varphi$ on $[0,\infty)$ with a finite mean:
\begin{equation}\label{eq:intro:kernel}
	f(x,v)=x^{\delta}\varphi\left(\frac{v}{x}\right), \quad x>0,\ v\geq0.
\end{equation}
For each $x>0$, the kernel $f(x,\cdot)$ has time scale $x$
and amplitude $x^\delta$, and its total mass is $\int_0^\infty f(x,v)\,dv=x^{1+\delta}$. A jump of $\Lambda$ of size $z$ at the point $(x,s)$ contributes $zf(x,t-s)$ to $X(t)$, and hence $zx^{1+\delta}$ to the integrated process in total. For $\delta=0$, all kernels have the same height, as for supOU and trawl processes. For $\delta>0$, the kernels that last longer are also higher, as for the supCAR(2)-I process, where $\delta=1$ (see Section~\ref{sec:examples}). Let $(a,b,\lambda)$ be the generating triplet of $L$, so that $b\geq0$ is the variance of its Gaussian part and $\lambda$ is its L\'evy measure. Suppose further that the total masses of the kernels, the tails of $L$, and the L\'evy measure near the origin follow power laws,
\begin{equation}\label{eq:intro:powerlaws}
	\begin{aligned}
		\pi(\{x:x^{1+\delta}>r\})&\sim r^{-1-\alpha}, && r\to\infty,\\
		P(|L|>z)&\sim c_\infty z^{-\gamma}, && z\to\infty,\\
		\lambda(\{u:|u|>z\})&\sim c_0\,z^{-\beta}, && z\to0,
	\end{aligned}
\end{equation}
where $\alpha>0$, $\gamma>0$, $\beta\in(0,2)$, and $c_\infty,c_0>0$. For simplicity, we assume that $\pi$ is finite and that $L$ is symmetric. We assume that $X$ and its time integral $X^*$ are well defined. The model is then described by the exponent $\delta$, the presence or absence of the Gaussian part, and the three exponents in \eqref{eq:intro:powerlaws}:
\begin{itemize}
	\item $1+\alpha$ is the tail index of the total mass of the kernels under $\pi$ (if $\Var(L)<\infty$, the autocovariance function of $X$ is integrable for $\alpha>1$ and not integrable for $\alpha<1$),
	\item $\gamma$ is the tail index of $L$,
	\item $\beta$ is the exponent of the L\'evy measure at the origin, which is the Blumenthal--Getoor index of $L$.
\end{itemize}

For $\alpha>1$, the dependence is weak and the limits are the same as for sums of independent random variables: Brownian motion with $A_T=T^{1/2}$ if $\Var(L)<\infty$, and a $\gamma$-stable L\'evy process with $A_T=T^{1/\gamma}$ if $\gamma\in(0,2)$.

\begin{figure}[ht]
	\centering
	\centering
	\resizebox{\textwidth}{!}{
		\begin{tikzpicture}
			\begin{axis}[name=panA, width=7.6cm, height=7cm,
				xmin=0, xmax=2, ymin=0, ymax=2.9,
				xlabel={$\alpha$}, ylabel={$\gamma$},
				xtick={0,0.5,1,2}, xticklabels={$0$,$\alpha_2$,$1$,$2$}, ytick={0,1,2},
				title={(a) $b>0$}, title style={font=\small},
				label style={font=\small}, tick label style={font=\footnotesize},
				axis on top, clip=true, tick align=outside, tick style={black}]
				\fill[blue!12] (axis cs:0.5,0) rectangle (axis cs:2,2.9);
				\fill[black!10] (axis cs:1,2) rectangle (axis cs:2,2.9);
				\addplot[draw=none, fill=green!18, domain=0.5:1, samples=60] {1/(1.5-x)} -- (axis cs:1,2.9) -- (axis cs:0.5,2.9) -- cycle;
				\addplot[domain=0.5:1, samples=60, thick] {1/(1.5-x)};
				\draw[thick] (axis cs:1,2) -- (axis cs:1,2.9);
				\draw[thick] (axis cs:1,2) -- (axis cs:2,2);
				\draw[thick] (axis cs:0.5,0) -- (axis cs:0.5,2.9);
				\draw[dashed] (axis cs:0.5,2) -- (axis cs:1,2);
				\node[align=center, font=\footnotesize] at (axis cs:1.3,0.75) {$\gamma$-stable L\'evy process\\[1pt] $T^{1/\gamma}$};
				\node[align=center, font=\scriptsize] at (axis cs:0.75,2.45) {fractional\\ Brownian\\ motion\\[1pt] $T^{H_2}$};
				\node[align=center, font=\footnotesize] at (axis cs:1.5,2.45) {Brownian motion\\[1pt] $T^{1/2}$};
				\node[font=\scriptsize, anchor=north west] at (axis cs:0.86,1.52) {$\gamma=1/H_2$};
				\node[font=\scriptsize, rotate=90] at (axis cs:0.25,1.45) {$X$ not defined};
			\end{axis}
			\begin{axis}[at={(panA.south east)}, anchor=south west, xshift=1.6cm, width=7.6cm, height=7cm,
				xmin=0, xmax=2, ymin=0, ymax=2.9,
				xlabel={$\alpha$}, ylabel={$\gamma$},
				xtick={0,0.3,0.6,1,2}, xticklabels={$0$,$\alpha_\beta$,$\beta-1$,$1$,$2$},
				ytick={0,1,1.6,2}, yticklabels={$0$,$1$,$\beta$,$2$},
				title={(b) $b=0$, fixed $\beta\in(1,2)$}, title style={font=\small},
				label style={font=\small}, tick label style={font=\footnotesize},
				axis on top, clip=true, tick align=outside, tick style={black}]
				\fill[blue!12] (axis cs:0.3,0) rectangle (axis cs:2,2.9);
				\fill[black!10] (axis cs:1,2) rectangle (axis cs:2,2.9);
				\addplot[draw=none, fill=teal!22, domain=0.3:0.6, samples=60] {1.6/(2.2-2*x)} -- (axis cs:0.6,2.9) -- (axis cs:0.3,2.9) -- cycle;
				\addplot[draw=none, fill=orange!22, domain=0.6:1, samples=10] {1+x} -- (axis cs:1,2.9) -- (axis cs:0.6,2.9) -- cycle;
				\addplot[domain=0.3:0.6, samples=60, thick] {1.6/(2.2-2*x)};
				\addplot[domain=0.6:1, samples=10, thick] {1+x};
				\draw[thick] (axis cs:0.6,1.6) -- (axis cs:0.6,2.9);
				\draw[thick] (axis cs:1,2) -- (axis cs:1,2.9);
				\draw[thick] (axis cs:1,2) -- (axis cs:2,2);
				\draw[thick] (axis cs:0.3,0) -- (axis cs:0.3,2.9);
				\draw[dashed] (axis cs:0.3,2) -- (axis cs:1,2);
				\node[align=center, font=\footnotesize] at (axis cs:1.25,0.75) {$\gamma$-stable L\'evy process\\[1pt] $T^{1/\gamma}$};
				\node[align=center, font=\scriptsize] at (axis cs:0.45,2.45) {$Z_{\alpha,\beta}$\\[1pt] $T^{H_\beta}$};
				\node[align=center, font=\scriptsize] at (axis cs:0.8,2.45) {$(1+\alpha)$-\\stable\\L\'evy\\[1pt] $T^{\frac{1}{1+\alpha}}$};
				\node[align=center, font=\footnotesize] at (axis cs:1.5,2.45) {Brownian motion\\[1pt] $T^{1/2}$};
				\node[font=\scriptsize, anchor=north west] at (axis cs:0.47,1.3) {$\gamma=1/H_\beta$};
				\node[font=\scriptsize, anchor=north west] at (axis cs:0.84,1.82) {$\gamma=1+\alpha$};
				\node[font=\scriptsize, rotate=90] at (axis cs:0.15,1.45) {$X$ not defined};
			\end{axis}
		\end{tikzpicture}
	}
	\caption{Limits of the integrated process in the model case and their normalizations, as functions of $\alpha$ and $\gamma$. In panel (a), $L$ has a Gaussian part and the limit does not depend on $\beta$. In panel (b), $L$ has no Gaussian part. If $\beta\leq1$, the region of $Z_{\alpha,\beta}$ is empty and the region of the $(1+\alpha)$-stable L\'evy process extends to $\alpha=0$. The variance of $L$ is finite above the dashed line $\gamma=2$. The process $X$ is not defined for $\alpha<\alpha_2=\delta/(1+\delta)$ in panel (a) and for $\alpha<\alpha_\beta=\delta(\beta-1)/(1+\delta)$ in panel (b). These regions are empty for $\delta=0$.}
	\label{fig:regimes}
\end{figure}
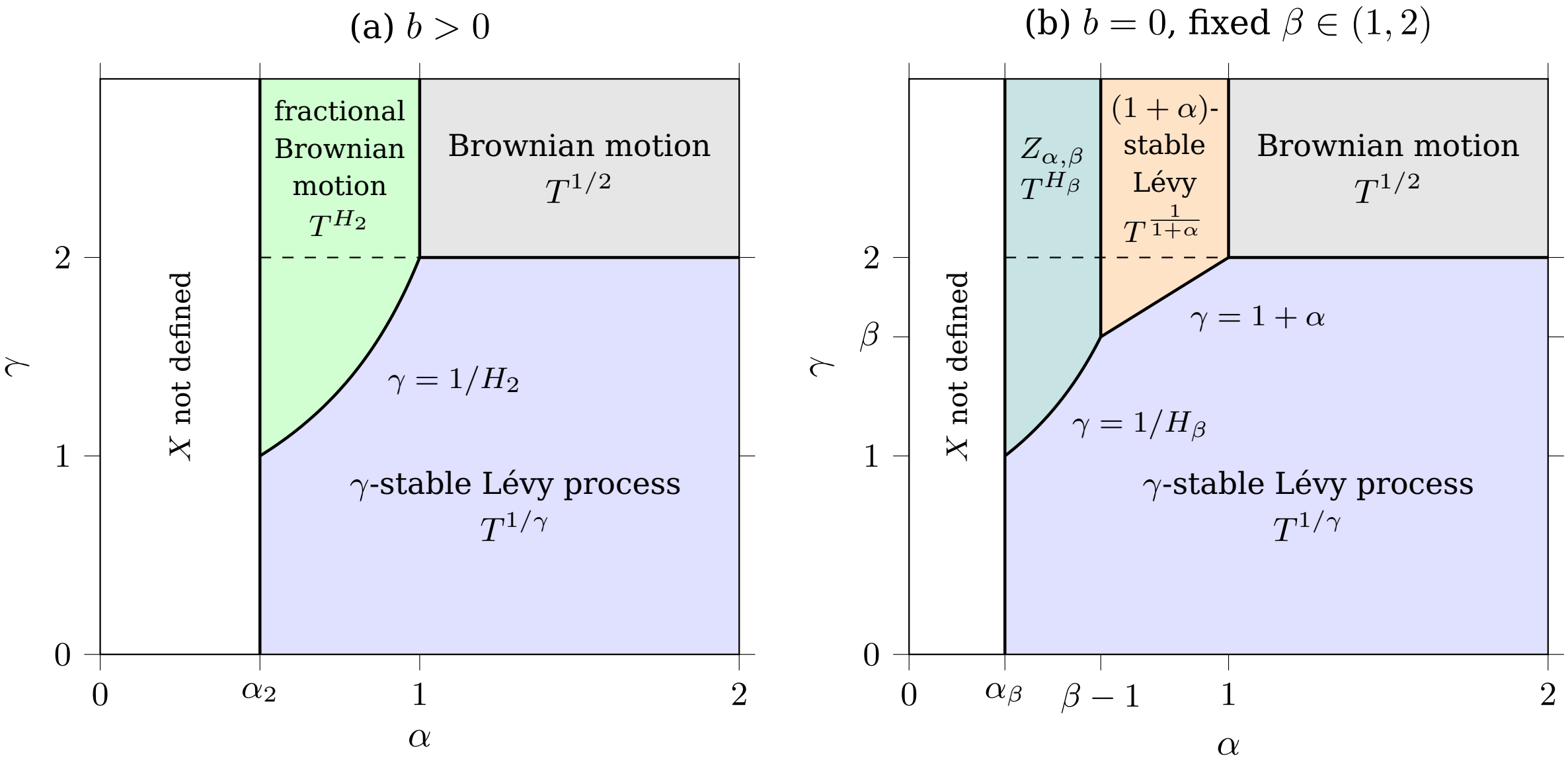

For $\alpha\in(0,1)$, four types of limits arise, depending on whether $L$ has a Gaussian part and on the exponents $\beta$ and $\gamma$. They are shown in Figure~\ref{fig:regimes}, together with the limits for $\alpha>1$. To state them, define
\begin{equation}\label{eq:intro:H}
	H_\beta=\frac{1}{\beta}+(1+\delta)\left(1-\frac{1+\alpha}{\beta}\right),
\end{equation}
and suppose that $H_2<1$ if $L$ has a Gaussian part, and that $H_\beta<1$ if $L$ has no Gaussian part and $\beta>1+\alpha$.
\begin{itemize}
	\item If $L$ has a Gaussian part and $\gamma>1/H_2$, the limit is fractional Brownian motion with Hurst index $H_2$, and $A_T=T^{H_2}$.
	\item If $L$ has no Gaussian part, $\beta<1+\alpha$, and $\gamma>1+\alpha$, the limit is a $(1+\alpha)$-stable L\'evy process, and $A_T=T^{1/(1+\alpha)}$. Its stability index comes from the measure $\pi$ and not from $L$, which may have finite variance.
	\item If $L$ has no Gaussian part, $\beta>1+\alpha$, and $\gamma>1/H_\beta$, the limit is a $\beta$-stable process with stationary and dependent increments, self-similar with index $H_\beta$, and $A_T=T^{H_\beta}$. It is given by
	\begin{equation*}
		Z_{\alpha,\beta}(t)=\int_{(0,\infty)\times\R}\left(\int_0^t y^{\delta}\varphi\left(\frac{v-w}{y}\right)\,dv\right)\,\Lambda_{\alpha,\beta}(dy,dw),
	\end{equation*}
	where $\varphi(v)=0$ for $v<0$ and $\Lambda_{\alpha,\beta}$ is the symmetric $\beta$-stable L\'evy basis defined in Section~\ref{subsec:beta-stable}.
	\item If the inequality for $\gamma$ in one of the three cases above is reversed, that is, if $\gamma<1/H_2$, $\gamma<1+\alpha$, or $\gamma<1/H_\beta$, respectively, the limit is a $\gamma$-stable L\'evy process, and $A_T=T^{1/\gamma}$.
\end{itemize}

The limits show how the dependence in $X$, governed by $\alpha$, and the tails of $L$, governed by $\gamma$, compete. For $\alpha>1$, the dependence has no effect on the type of the limit. For $\alpha\in(0,1)$ and light tails, the limit is determined by the kernels with large time scales. The normalization is then $T^{H}$, where $H$ is $H_2$, $1/(1+\alpha)$, or $H_\beta$, so that $H\in(1/2,1)$, and $H$ increases as $\alpha$ decreases. The tails of $L$ determine the limit only if $\gamma<1/H$, and the limit is then a $\gamma$-stable L\'evy process, as under weak dependence. Since $1/H<2$, infinite variance of $L$ is not sufficient for this: for $\gamma\in(1/H,2)$, the limit and the normalization are the same as for $L$ with finite variance. In particular, if $L$ has a Gaussian part and $\gamma\in(1/H_2,2)$, the limit is fractional Brownian motion although $L$ has infinite variance. The stronger the dependence, the heavier the tails of $L$ must be to change the limit. The exponent $\delta$ illustrates how the kernels themselves affect the limit. It enters only the limits with dependent increments: the indices $H_2$ and $H_\beta$ increase with $\delta$, and for $\delta>0$ the conditions $H_2<1$ and $H_\beta<1$ restrict the range of $\alpha$ and $\beta$, since otherwise $X$ is not defined (see Figure~\ref{fig:regimes}).

\subsection{General results and organization of the paper}

The results of Section~\ref{sec:main} relax the model case in several directions. The space $V$, the measure $\pi$, and the kernel are general. The time scale and the amplitude scale of a kernel are defined as powers of its total mass $f_1(x)=\int_0^\infty f(x,v)\,dv$, namely $f_1(x)^{1/(1+\delta)}$ and $f_1(x)^{\delta/(1+\delta)}$, in agreement with \eqref{eq:intro:kernel}. The kernel is required to satisfy two integral bounds in terms of these scales, and the common shape $\varphi$ is replaced by an asymptotic condition on the kernels with large time scales, which is needed only for the limits with dependent increments. The power laws for the total masses and for the tails of $L$ in \eqref{eq:intro:powerlaws} are replaced by regular variation, so that slowly varying functions appear in the normalizations. The L\'evy seed need not be symmetric, except for $\gamma=1$, and the limits may be skewed. Whenever the L\'evy seed has a finite mean, we assume that it is zero. Finally, the power law for the small jumps is needed only for the limit $Z_{\alpha,\beta}$ and for the $\gamma$-stable limit that replaces it when $\gamma<1/H_\beta$. In the other regimes, a condition on the Blumenthal--Getoor index suffices. All our limit theorems concern convergence of finite-dimensional distributions. We do not address functional convergence here.

The paper is organized as follows. Section~\ref{sec:preliminaries} contains the notation, the preliminaries on L\'evy bases, and the definition of MMA processes and of the integrated process. The assumptions are stated and discussed in Section~\ref{sec:assumptions}. The main results are given in Section~\ref{sec:main}, with a summary in Section~\ref{subsec:summary}. Section~\ref{sec:examples} contains the examples, and Section~\ref{sec:proofs} the proofs.

\section{The setting}\label{sec:preliminaries}

In this section, we fix the notation, recall the necessary facts about L\'evy bases, and introduce mixed moving average processes and the integrated process, together with the standing assumption used throughout the paper.

\subsection{Notation}

Throughout the paper $c$ will denote a constant that may change from line to line. For a random vector $Y\in\R^d$, we denote its cumulant (generating) function by
\begin{equation*}
	\kappa_Y(\bm{z})= \log \E e^{i \bm{z}^T Y}, \quad \bm{z}\in\R^d,
\end{equation*}
and we also write $C(\bm{z};\,Y)=\kappa_Y(\bm{z})$. For a measure $\pi$ on $(0,\infty)$ and $q \in \R$, we denote by
\begin{equation*}
	m_q(\pi) = \int_{(0,\infty)} y^q \, \pi(dy)
\end{equation*}
the $q$-th moment of $\pi$. 

A random variable $Z$ has a stable distribution $\mS_{\gamma}(\sigma, \rho, \mu)$, where $0 < \gamma < 2$, $\sigma > 0$, $-1 \leq \rho \leq 1$ and $\mu \in \R$, if
\begin{equation*}
	\kappa_Z(\zeta) = i\mu\zeta- \sigma^{\gamma} |\zeta|^{\gamma} \left( 1-i \rho \, \operatorname{sign}(\zeta) \chi(\zeta,\gamma) \right), \quad \zeta \in \R,
\end{equation*}
where
\begin{equation*}
	\chi(\zeta,\gamma)= \begin{cases}
		\tan \left( \frac{\pi\gamma}{2} \right), & \gamma \neq 1,\\
		-\frac{2}{\pi} \log|\zeta|, & \gamma = 1.
	\end{cases}
\end{equation*}

Some of the normalizing sequences appearing in the limit theorems below involve the de Bruijn conjugate of a slowly varying function \cite[Subsection 1.5.7]{bingham1989regular}. The de Bruijn conjugate of a slowly varying function $h$ is defined as a slowly varying function $h^{\#}$ satisfying
\begin{equation*}
	h(x) h^{\#}(xh(x)) \to 1, \quad h^{\#}(x) h(xh^{\#}(x)) \to 1,
\end{equation*}
as $x \to \infty$. Such a function always exists and is unique up to asymptotic equivalence \cite[Theorem 1.5.13]{bingham1989regular}.

\subsection{L\'evy bases}

Let $(V,\mathcal{V})$ be a standard Borel space equipped with a $\sigma$-finite measure $\pi$. A L\'evy basis $\Lambda$ on $V\times\R$ is an infinitely divisible independently scattered random measure, that is, a collection of infinitely divisible random variables $\Lambda(A)$, indexed by the measurable sets $A\subseteq V\times\R$ with $(\pi\times\Leb)(A)<\infty$, which is almost surely countably additive and takes independent values on disjoint sets. We refer to \cite{rajput1989spectral,barndorff2018ambit,samorodnitsky2016book} for details.

We consider only homogeneous L\'evy bases, for which there exists an infinitely divisible random variable $L$, called the L\'evy seed, such that, for every measurable set $A\subseteq V\times\R$ with $(\pi\times\Leb)(A)<\infty$ and every $\zeta\in\R$,
\begin{equation*}
	\begin{aligned}
		C(\zeta;\,\Lambda(A)) &= (\pi\times\Leb)(A)\kappa_L(\zeta),\\
		\kappa_L(\zeta) &= i\zeta a-\frac{\zeta^2}{2}b + \int_\R\left(e^{i\zeta z}-1-i\zeta z\1(|z|\leq1)\right)\,\lambda(dz).
	\end{aligned}
\end{equation*}
The second line is the L\'evy--Khintchine formula for $L$, with $a\in\R$, $b\geq0$ and $\lambda$ a L\'evy measure on $\R$, that is, a measure such that $\lambda(\{0\})=0$ and $\int_\R(1\wedge z^2)\,\lambda(dz)<\infty$. The quadruple $(a,b,\lambda,\pi)$ is the generating quadruple of $\Lambda$ and determines its distribution.

By \cite[Theorem~2.7]{rajput1989spectral}, a measurable function $f\colon V\times\R\to\R$ is integrable with respect to $\Lambda$ if and only if
\begin{equation}\label{eq:rajros:gen}
	\begin{aligned}
		&\int_{V\times\R}\left|a f(x,s)+\int_\R
		\left(\tau(zf(x,s))-f(x,s)\tau(z)\right)\,\lambda(dz)\right|
		\,ds\,\pi(dx)<\infty,\\
		&\int_{V\times\R}b f(x,s)^2\,ds\,\pi(dx)<\infty,\\
		&\int_{V\times\R}\left(\int_\R\left(1\wedge|zf(x,s)|^2\right)
		\,\lambda(dz)\right)\,ds\,\pi(dx)<\infty,
	\end{aligned}
\end{equation}
where $\tau(z)=z\1(|z|\leq1)$. For any $\Lambda$-integrable function $f$, it holds that \cite[Proposition~2.6]{rajput1989spectral}
\begin{equation}\label{eq:int-formula}
	C\left(\zeta;\,\int_{V\times\R} f\,d\Lambda\right)
	=\int_{V\times\R}\kappa_L(\zeta f(x,s))\,ds\,\pi(dx).
\end{equation}

\subsection{MMA processes and the integrated process}\label{sec:MMA}

Let $f \colon V \times \R \to [0,\infty)$ be a $\Lambda$-integrable function such that $f \in L^1(\pi  \times \Leb)$. A mixed moving average (MMA) process $X = \{X(t), \, t \in \R\}$ is defined by
\begin{equation}\label{eq:mma:def}
	X(t) = \int_{V \times \R} f(x, t-s) \, \Lambda(d x, d s).
\end{equation}
Clearly, $X$ is a strictly stationary process. We restrict our attention to causal processes by assuming $f(x,v) = 0$ for $v < 0$. For $x \in V$ and $u \geq 0$, we define
\begin{equation*}
	f_1(x) \coloneqq \int_0^\infty f(x,v) \, dv,
	\quad
	f_2(x,u) \coloneqq \int_u^\infty f(x,v) \, dv.
\end{equation*}
Since $f\in L^1(\pi\times\Leb)$, we have $f_1\in L^1(\pi)$. Since the set $\{f_1=0\}$ does not contribute to $X$ and $f_1<\infty$ $\pi$-almost everywhere, we assume without loss of generality that $0<f_1(x)<\infty$ for every $x\in V$.

The cumulative process in this context is the time integrated process
\begin{equation*}
	X^*(t) = \int_0^t X(u) \, d u, \quad t\geq 0.
\end{equation*}
The process $X^*$ has stationary increments and it falls in the class of stationary increments mixed moving average (SIMMA) processes \cite{basseOconnor2013finiteVar}. To represent $X^*$ as an integral with respect to $\Lambda$, we need to interchange the two integrals. By \cite[Lemma~1.1]{grahovac2026marcinkiewiczSupp}, the stochastic Fubini theorem applies if $\E|X(1)|<\infty$, or if
\begin{align}
	\int_V \int_{\R} \int_{|z|\leq 1} |z| f(x,s) \1(|z| f(x,s)>1) \, \lambda(dz) \, ds \,\pi(dx) &< \infty, \label{eq:fubini1} \\
	\int_V \int_{|z|>1} (1\wedge |z|f_1(x)) \1(f_1(x) \leq 1) \, \lambda(dz) \,\pi(dx) &< \infty, \label{eq:fubini2}
\end{align}
and there exists a measurable function $g\colon V \times \R \to [0,\infty)$ such that for every $t>0$, $x \in V$ and $s < 0$,
\begin{equation}
	\int_0^t f(x,u-s)\,du \leq t g(x,-s), \label{eq:fubini3a}
\end{equation}
and
\begin{equation}
	\int_V \int_0^\infty \int_{|z|>1} (1\wedge |z| g(x,s)) \, \lambda(dz) \, ds \,\pi(dx) < \infty. \label{eq:fubini3b}
\end{equation}

\medskip
\noindent\textbf{Standing assumption.} Throughout the paper, $X$ is a causal MMA process with a nonnegative, $\Lambda$-integrable kernel $f\in L^1(\pi\times\Leb)$, and either $\E|X(1)|<\infty$ or \eqref{eq:fubini1}--\eqref{eq:fubini3b} hold.
\medskip

Under the standing assumption, the integrated process can be represented as
\begin{equation*}
	X^*(t) = \int_{V \times \R} F_t(x,s) \, \Lambda(d x, d s), \quad t\geq0,
\end{equation*}
where
\begin{equation*}
	F_t(x,s)=\int_0^t f(x,u-s)\,du=
	\begin{cases}
		f_2(x,-s)-f_2(x,t-s), & s\leq0,\\
		f_1(x)-f_2(x,t-s), & 0<s\leq t,\\
		0, & s>t.
	\end{cases}
\end{equation*}
Sufficient conditions for \eqref{eq:fubini1}--\eqref{eq:fubini3b} are given in \cite[Lemma~1.2]{grahovac2026marcinkiewiczSupp}, and several classes of kernels are treated in Section~\ref{sec:examples}. Moment formulas for $X$ and $X^*$ are given in Section~\ref{subsec:prelim}.

\section{Assumptions}\label{sec:assumptions}

In this section, we introduce the assumptions on the kernel, on the measure $\pi$ and on the L\'evy seed. These assumptions are not imposed simultaneously. Those required for each result are stated explicitly, and Table~\ref{tab:summary} in Section~\ref{subsec:summary} gives an overview. Each assumption is named together with the parameters it involves.

\subsection{The kernel}

\begin{figure}[ht]
	\centering
	\pgfplotsset{kern/.style={width=8.6cm, height=5.8cm, xmin=0, xmax=8, ymin=0,
			axis lines=left, xlabel={$v$}, xtick=\empty, ytick=\empty,
			every axis x label/.style={at={(ticklabel* cs:1)}, anchor=north east, yshift=-2pt},
			domain=0:8, samples=200, clip=false,
			legend style={draw=none, fill=none, font=\footnotesize, at={(0.99,0.99)}, anchor=north east},
			legend cell align=left}}
	\resizebox{\textwidth}{!}{%
		\begin{tikzpicture}
			\begin{axis}[kern, ymax=1.25, title={(a) $\delta=0$}]
				\addplot[thick] {4*x*exp(-2*x)};               \addlegendentry{$f(x_1,\cdot)$}
				\addplot[thick, dashed] {2*x*exp(-x)};         \addlegendentry{$f(x_2,\cdot)$}
				\addplot[thick, densely dotted] {x*exp(-x/2)}; \addlegendentry{$f(x_3,\cdot)$}
				\draw[densely dashed, black!40] (axis cs:-0.3,0.736) -- (axis cs:1,0.736);
				\draw[<->] (axis cs:-0.3,0) -- node[left, font=\footnotesize, align=right] {$c\,\A_\delta(x_2)$\\$=c$} (axis cs:-0.3,0.736);
			\end{axis}
		\end{tikzpicture}\hspace{5mm}%
		\begin{tikzpicture}
			\begin{axis}[kern, ymax=4.6, title={(b) $\delta=1$}]
				\addplot[thick] {4*x*exp(-2*x)};                 \addlegendentry{$f(x_1,\cdot)$}
				\addplot[thick, dashed] {4*x*exp(-x)};           \addlegendentry{$f(x_2,\cdot)$}
				\addplot[thick, densely dotted] {4*x*exp(-x/2)}; \addlegendentry{$f(x_3,\cdot)$}
				\draw[densely dashed, black!40] (axis cs:-0.3,1.472) -- (axis cs:1,1.472);
				\draw[<->] (axis cs:-0.3,0) -- node[left, font=\footnotesize] {$c\,\A_\delta(x_2)$} (axis cs:-0.3,1.472);
			\end{axis}
	\end{tikzpicture}}
	\caption{Two families of kernels, with amplitude exponent $\delta=0$ in (a) and $\delta=1$ in (b). In each panel, $f(x,\cdot)$ is shown for three values $x_1,x_2,x_3$ with increasing time scales $\omega_\delta(x_1)<\omega_\delta(x_2)<\omega_\delta(x_3)$. For $\delta=0$ the kernels have the same height and differ only by a stretch in time, while for $\delta=1$ the height increases with the time scale.}
	\label{fig:kernels}
\end{figure}
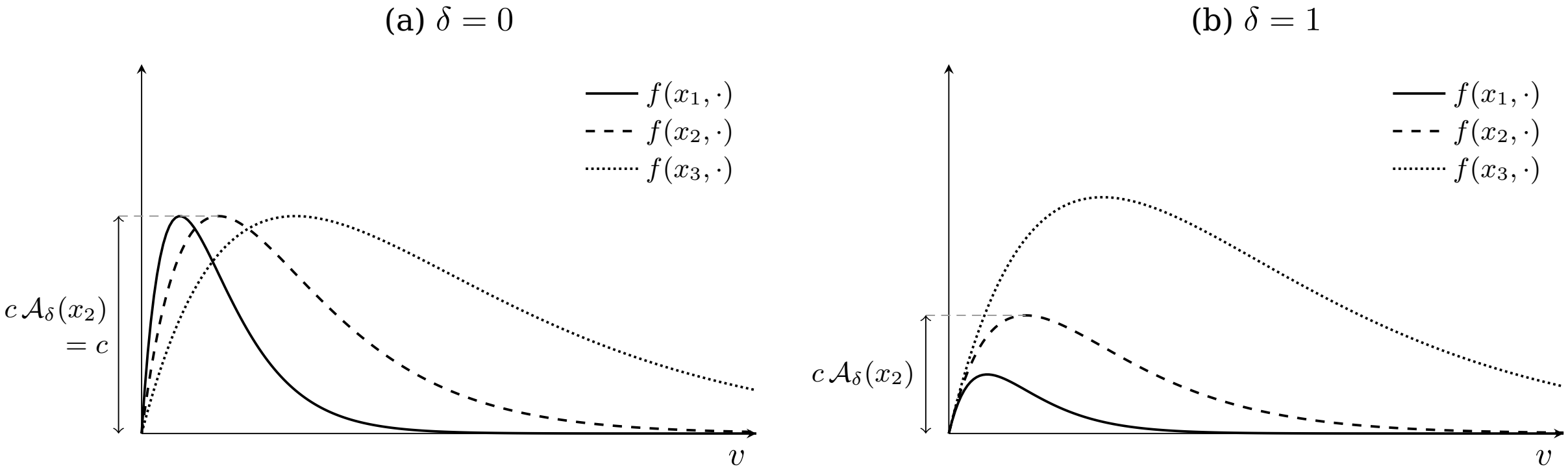

We first introduce two functions associated with the kernel. For $\delta \geq 0$, define
\begin{equation*}
	\omega_\delta(x) \coloneqq f_1(x)^{1/(1+\delta)}, \quad
	\A_\delta(x) \coloneqq \frac{f_1(x)}{\omega_\delta(x)} = \omega_\delta(x)^\delta,
\end{equation*}
for $x \in V$. We refer to $\omega_\delta$ and $\A_\delta$ as the time scale and the amplitude scale of the kernel, respectively, and we call $\delta$ the amplitude exponent. These names are motivated by kernels of the form
\begin{equation*}
	f(x,v)=\A_\delta(x)\varphi(v/\omega_\delta(x)), \quad v \geq 0,
\end{equation*}
where $\varphi$ is a fixed probability density on $[0,\infty)$. For such kernels, $\omega_\delta$ determines the time scaling and $\A_\delta$ the vertical scaling (see Figure~\ref{fig:kernels}). In general, $f_1(x)=\omega_\delta(x)\A_\delta(x)$, and for $\delta=0$ we have $\omega_\delta(x)=f_1(x)$ and $\A_\delta(x)=1$.

For a general kernel, we use these scales to formulate the following two bounds.

\begin{nassumption}{$(\delta)$}\label{assum-kernel-1}
	There exists a constant $c_1>0$ such that, for $\pi$-almost every $x \in V$,
	\begin{equation*}
		\int_0^{\infty} v f(x,v)\,dv \leq c_1 \omega_\delta(x)f_1(x).
	\end{equation*}
\end{nassumption}

\begin{nassumption}{$(\delta,p)$}\label{assum-kernel-2}
	For $p \in (1,2]$, there exists a constant $c_p>0$ such that, for $\pi$-almost every $x \in V$,
	\begin{equation*}
		\int_0^{\infty} f(x,v)^{p}\,dv \leq c_{p} \A_\delta(x)^{p-1}f_1(x).
	\end{equation*}
\end{nassumption}

To interpret these bounds, recall that the jump part of $\Lambda$ places random jumps at points $(x,s)$ of $V\times\R$. A jump of size $z$ at $(x,s)$ contributes $zf(x,t-s)$ to $X(t)$ for $t\geq s$. Its contribution integrated over all times after $s$ is
\begin{equation*}
	\int_s^\infty zf(x,t-s)\,dt = z\int_0^\infty f(x,v)\,dv = zf_1(x).
\end{equation*}
Assumptions~\Aone{} and~\Atwo[p]{} control how this contribution is spread over time. The part of it that is realized after a lag $u>0$, that is, at times later than $s+u$, is
\begin{equation*}
	\int_{s+u}^\infty zf(x,t-s)\,dt = z\int_u^\infty f(x,v)\,dv = zf_2(x,u),
\end{equation*}
so that $f_2(x,u)/f_1(x)$ is the fraction of the contribution that remains to be realized after the lag $u$. Assumption~\Aone{} gives
\begin{equation*}
	\frac{f_2(x,u)}{f_1(x)} \leq \frac{1}{u f_1(x)}\int_0^\infty v f(x,v)\,dv \leq \frac{c_1\omega_\delta(x)}{u}.
\end{equation*}
Thus, if the lag $u$ is large compared to the time scale $\omega_\delta(x)$, almost all of the contribution has already been realized by lag $u$.

\begin{figure}[ht]
	\centering
	\pgfplotsset{kernb/.style={width=8.6cm, height=5.4cm, xmin=0, xmax=9, ymin=0, ymax=0.95,
			axis lines=left, xlabel={$v$}, ytick=\empty,
			every axis x label/.style={at={(ticklabel* cs:1)}, anchor=north east, yshift=-2pt},
			tick label style={font=\footnotesize},
			domain=0:9, samples=200, clip=false}}
	\resizebox{\textwidth}{!}{%
		\begin{tikzpicture}
			\begin{axis}[kernb, title={(a) Assumption~\Aone{}}, xtick={5}, xticklabels={$u$}]
				\addplot[fill=black!18, draw=none, domain=5:9] {2*x*exp(-x)} \closedcycle;
				\addplot[thick] {2*x*exp(-x)};
				\draw[densely dashed, black!50] (axis cs:5,0) -- (axis cs:5,0.0674);
				\node[font=\footnotesize, anchor=south, align=center] (t) at (axis cs:6.6,0.36) {at most\\[1pt] $\dfrac{c_1\,\omega_\delta(x)}{u}\,f_1(x)$};
				\draw[black!60, thin] (t.south) -- (axis cs:5.6,0.02);
				\node[font=\footnotesize] at (axis cs:2.9,0.6) {$f(x,\cdot)$};
				\path (axis cs:2.4,-0.17) -- node[below, font=\footnotesize] {\phantom{$h\,\omega_\delta(x)$}} (axis cs:3.2,-0.17);
			\end{axis}
		\end{tikzpicture}\hspace{5mm}%
		\begin{tikzpicture}
			\begin{axis}[kernb, title={(b) Assumption~\Atwo[p]{}}, xtick={2.4}, xticklabels={$u$}]
				\addplot[fill=black!18, draw=none, domain=2.4:3.2] {2*x*exp(-x)} \closedcycle;
				\addplot[thick] {2*x*exp(-x)};
				\draw[densely dashed, black!50] (axis cs:2.4,0) -- (axis cs:2.4,0.4355);
				\draw[densely dashed, black!50] (axis cs:3.2,0) -- (axis cs:3.2,0.2609);
				\draw[<->] (axis cs:2.4,-0.17) -- node[below, font=\footnotesize] {$h\,\omega_\delta(x)$} (axis cs:3.2,-0.17);
				\node[font=\footnotesize, anchor=south west, align=center] (t) at (axis cs:4.3,0.38) {at most\\[1pt] $c_p^{1/p}h^{1-1/p}f_1(x)$};
				\draw[black!60, thin] (t.south west) -- (axis cs:2.8,0.15);
				\node[font=\footnotesize] at (axis cs:1.9,0.78) {$f(x,\cdot)$};
			\end{axis}
	\end{tikzpicture}}
	\caption{The two kernel bounds. (a) Under Assumption~\Aone{}, the mass of $f(x,\cdot)$ beyond a lag $u$ is small when $u$ is large compared to $\omega_\delta(x)$. (b) Under Assumption~\Atwo[p]{}, the mass in an interval of length $h\omega_\delta(x)$ is small when $h$ is small.}
	\label{fig:bounds}
\end{figure}
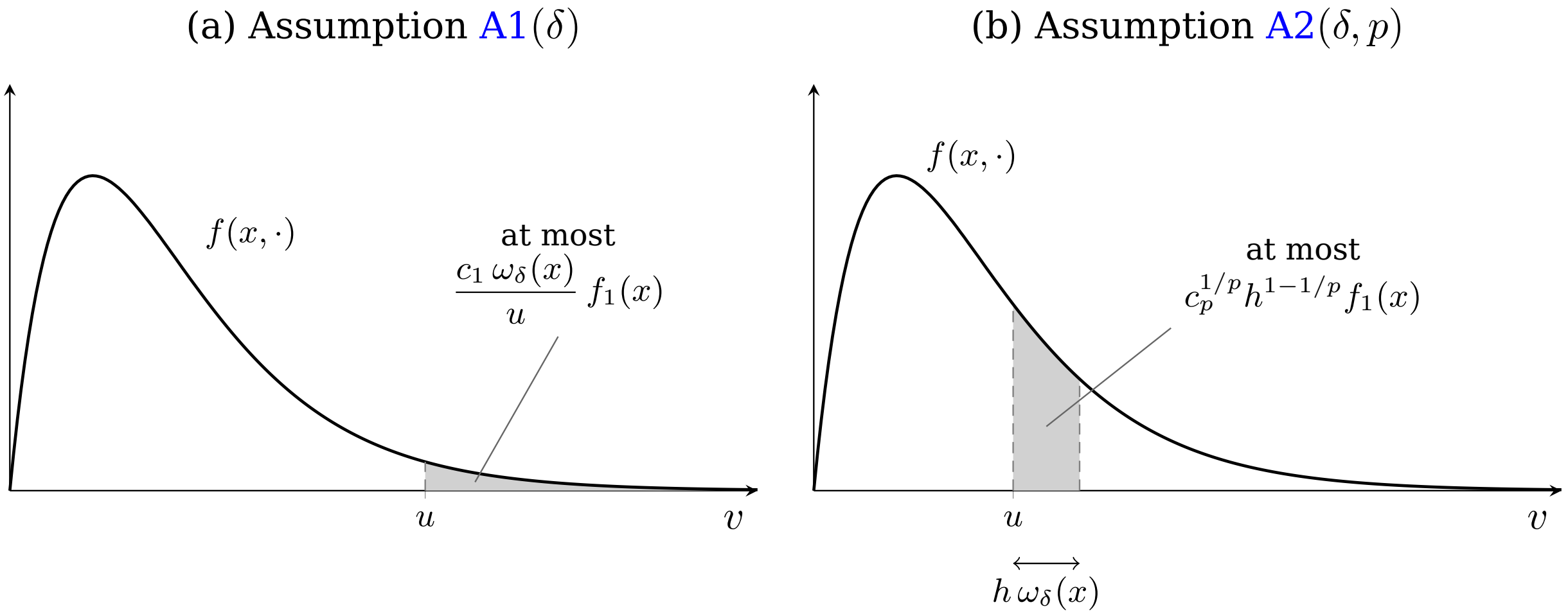

Assumption~\Atwo[p]{} controls how much of the contribution can be realized within a short time interval. For $u\geq0$ and $h>0$, the part of the contribution realized between the lags $u$ and $u+h\omega_\delta(x)$ is $z\int_u^{u+h\omega_\delta(x)} f(x,v)\,dv$. As a fraction of the total contribution, it satisfies
\begin{align*}
	\frac{1}{f_1(x)}\int_u^{u+h\omega_\delta(x)} f(x,v)\,dv
	&\leq \frac{(h\omega_\delta(x))^{1-1/p}}{f_1(x)}
	\left(\int_0^\infty f(x,v)^p\,dv\right)^{1/p}\\
	&\leq \frac{(h\omega_\delta(x))^{1-1/p}}{f_1(x)}
	\left(c_p\,\A_\delta(x)^{p-1}f_1(x)\right)^{1/p}
	= c_p^{1/p}h^{1-1/p}.
\end{align*}
The first inequality is H\"older's inequality with exponents $p$ and $p/(p-1)$ on an interval of length $h\omega_\delta(x)$, the second is Assumption~\Atwo[p]{}, and the equality uses $\omega_\delta(x)\A_\delta(x)=f_1(x)$. Since $p>1$, the right-hand side tends to zero as $h\downarrow0$, uniformly in $x$ and $u$. Thus, in a time interval that is short compared to $\omega_\delta(x)$, only a small fraction of the contribution is realized, wherever the interval is placed. Assumption~\Atwo[p]{} holds for every $p\in(1,2]$ if $f(x,v)\leq c\,\A_\delta(x)$ for all $x$ and $v\geq0$, since then $f^p\leq(c\,\A_\delta(x))^{p-1}f$. That is, it holds if the height of the kernel is at most of order $\A_\delta(x)$, but it also allows unbounded kernels. The two bounds are illustrated in Figure~\ref{fig:bounds}.

\medskip

Some of the limit theorems also require the kernels with large time scales to have a common asymptotic shape. For $x \in V$, define
\begin{equation} \label{eq:psix:def}
	\psi_x(v) \coloneqq
	\begin{cases}
		\dfrac{f_2(x,\omega_\delta(x)v)}{f_1(x)}, & v \geq 0,\\[2mm]
		1, & v<0.
	\end{cases}
\end{equation}
For $v\geq0$, $\psi_x(v)$ is the fraction of the total contribution of a jump that remains to be realized after the lag $\omega_\delta(x)v$. Since $f(x,\cdot)$ is nonnegative and integrable, we have, for $v\geq0$,
\begin{equation*}
	\psi_x(v) = 1-\frac{1}{\A_\delta(x)}\int_0^v f(x,\omega_\delta(x)u)\,du.
\end{equation*}
Hence, $\psi_x$ is nonincreasing and locally absolutely continuous on $\R$, takes values in $[0,1]$, and satisfies $\psi_x(0)=1$ and $\lim_{v\to\infty}\psi_x(v)=0$. Note also that $\{\omega_\delta>r\}=\{f_1>r^{1+\delta}\}$, so that Markov's inequality and $f_1\in L^1(\pi)$ give $\pi(\{\omega_\delta>r\})<\infty$ for every $r>0$.

\begin{nassumption}{$(\delta)$}\label{assum-psi}
	It holds that $\pi(\{\omega_\delta>r\})>0$ for all sufficiently large $r$, and there exists a nonincreasing function $\psi:\R\to[0,1]$, with $\psi(v)=1$ for $v\leq 0$ and $\lim_{v\to\infty}\psi(v)=0$, such that, for every $a>0$,
	\begin{equation} \label{eq:psi}
		\frac{1}{\pi(\{\omega_\delta>r\})}
		\int_{\{\omega_\delta>r\}}\int_0^a
		|\psi_x(v)-\psi(v)| \,dv\,\pi(dx)\to 0,
		\quad \text{ as } r\to\infty.
	\end{equation}
\end{nassumption}

Assumption~\Athree{} is needed to identify the limiting kernel in the limits with dependent increments. It concerns only those $x$ for which the time scale $\omega_\delta(x)$ is large since the average in \eqref{eq:psi} is taken over the set $\{\omega_\delta>r\}$, and $r\to\infty$. For these $x$, when time is measured in units of $\omega_\delta(x)$, the fraction of the contribution that is still to be realized is required to be close to a function $\psi$ that does not depend on $x$, in $L^1$ on bounded intervals. This is required only on average over $x$, with weights given by $\pi$, so the functions $\psi_x$ for individual $x$ may differ from $\psi$.

\begin{remark}\label{rem:psi-check}
	The three assumptions on the kernel can be checked through the functions $\psi_x$ alone. We have $\int_0^\infty vf(x,v)\,dv=\int_0^\infty f_2(x,u)\,du$ by Tonelli's theorem, and $\psi_x'(v)=-f(x,\omega_\delta(x)v)/\A_\delta(x)$ for almost every $v>0$. The substitution $v=\omega_\delta(x)u$ and $\omega_\delta(x)\A_\delta(x)=f_1(x)$ therefore give
	\begin{equation*}
		\begin{aligned}
			\int_0^\infty vf(x,v)\,dv&=\omega_\delta(x)f_1(x)\int_0^\infty \psi_x(v)\,dv,\\
			\int_0^\infty f(x,v)^p\,dv&=\A_\delta(x)^{p-1}f_1(x)\int_0^\infty |\psi_x'(v)|^p\,dv.
		\end{aligned}
	\end{equation*}
	Hence, Assumption~\Aone{} holds if and only if $\int_0^\infty\psi_x(v)\,dv\leq c_1$, and Assumption~\Atwo[p]{} if and only if $\int_0^\infty|\psi_x'(v)|^p\,dv\leq c_p$, for $\pi$-almost every $x$. In particular, suppose that $\psi_x=\psi$ does not depend on $x$ and that $\pi(\{\omega_\delta>r\})>0$ for all sufficiently large $r$. Then Assumption~\Athree{} holds, Assumption~\Aone{} is equivalent to $\int_0^\infty\psi(v)\,dv<\infty$, and Assumption~\Atwo[p]{} is equivalent to $\int_0^\infty|\psi'(v)|^p\,dv<\infty$.
\end{remark}

\subsection{The measure $\pi$}\label{subsec:measure-pi}

We introduce the image measure of $\pi$ under the mapping $x \mapsto f_1(x)$ and denote it by $\widetilde{\pi}=\pi\circ f_1^{-1}$, that is,
\begin{equation*}
	\widetilde{\pi}(B) = \pi \left( \{x\in V: f_1(x)\in B\} \right), \quad B \in \mathcal{B}(\R).
\end{equation*}
The next assumption specifies that the tail of $\widetilde{\pi}$ is regularly varying.

\begin{nassumption}{$(\alpha)$}\label{assum-pitilde}
	For $\alpha>0$ and a slowly varying function $\ell$, it holds that
	\begin{equation}\label{eq:pi_tilde:regvar}
		\widetilde{\pi}((r,\infty)) \sim \ell(r) r^{-1-\alpha}, \quad r \to \infty.
	\end{equation}
\end{nassumption}

Assumption~\Afour{} states that the $\pi$-measure of the set of those $x$ whose kernel has total mass larger than $r$ decays like $r^{-1-\alpha}$, up to a slowly varying factor. The same assumption can be expressed in terms of the time scales. Since $f_1(x)=\omega_\delta(x)^{1+\delta}$, we have $\{\omega_\delta>r\}=\{f_1>r^{1+\delta}\}$. Hence, with
\begin{equation}\label{eq:alphaomega:def}
	\alpha_\delta \coloneqq (1+\alpha)(1+\delta)-1,
\end{equation}
Assumption~\Afour{} gives
\begin{equation}\label{eq:omega:tail}
	\pi(\{\omega_\delta>r\})
	= \widetilde{\pi}((r^{1+\delta},\infty))
	\sim \ell(r^{1+\delta})r^{-1-\alpha_\delta},
	\quad r \to \infty,
\end{equation}
and the function $r \mapsto \ell(r^{1+\delta})$ is slowly varying. Thus, the $\pi$-measure of the set of those $x$ whose kernel has time scale larger than $r$ decays like $r^{-1-\alpha_\delta}$, and $\alpha_\delta=\alpha$ for $\delta=0$. In particular, $\pi(\{\omega_\delta>r\})>0$ for all sufficiently large $r$, as required in Assumption~\Athree{}.

The parameter $\alpha$ governs the dependence of $X$, since a jump whose contribution is spread over a long period affects observations far apart in time. To see this, suppose that $X$ is square integrable with $\Var(L)>0$, and let $\gamma_X(h)=\Cov(X(0),X(h))$ denote its autocovariance function. By the covariance formula \eqref{eq:cov} in Lemma~\ref{lemma:moments:X} and Tonelli's theorem,
\begin{equation*}
	\int_0^{\infty} \gamma_X(h)\,dh = \Var(L) \int_V \int_0^{\infty} f(x,u)f_2(x,u)\,du\,\pi(dx) = \frac{\Var(L)}{2} \int_V f_1(x)^2\,\pi(dx).
\end{equation*}
Thus, the autocovariance function is integrable if and only if $\int_V f_1(x)^2\,\pi(dx)<\infty$. Under Assumption~\Afour{}, the finiteness of this moment is determined by the tail of $\widetilde{\pi}$. Indeed,
\begin{equation*}
	\int_V f_1(x)^2\,\pi(dx) = 2 \int_0^{\infty} r \widetilde{\pi}((r,\infty))\,dr.
\end{equation*}
The integral over $(0,1)$ is finite since $f_1\in L^1(\pi)$. At infinity, $r \widetilde{\pi}((r,\infty)) \sim r^{-\alpha} \ell(r)$. Hence, the moment is finite for $\alpha>1$ and infinite for $\alpha\in(0,1)$, giving short-range and long-range dependence, respectively. The case $\alpha=1$ depends on $\ell$. Under the assumptions of Proposition~\ref{prop:int-variance}, the autocovariance function, if eventually monotone, is regularly varying at infinity with index $2\delta-\alpha_\delta$, which equals $-\alpha$ for $\delta=0$. 

\subsection{The L\'evy seed}

The next assumption is the classical condition of regularly varying and balanced tails, which characterizes the domain of attraction of a stable law. Under this assumption, the L\'evy seed has infinite variance, and the limit of the integrated process may be determined by its large jumps.

\begin{nassumption}{$(\gamma)$ (Domain of attraction)}\label{assum-stable}
	For $\gamma \in (0,2)$, constants $c_\infty^+,c_\infty^- \geq 0$ with $c_\infty^++c_\infty^->0$, and a slowly varying function $k$, it holds that
	\begin{equation}\label{eq:tails:regvar}
		P(L > x) \sim c_\infty^+\, k(x) x^{-\gamma} \quad \text{and} \quad P(L \leq -x) \sim c_\infty^-\, k(x) x^{-\gamma}, \quad x \to \infty.
	\end{equation}
	If $\gamma=1$, we assume additionally that $L$ is symmetric and that $k(x)\to k_0\in(0,\infty)$ as $x\to\infty$. If $\gamma>1$, we assume that $\E L=0$.
\end{nassumption}

This assumption implies that $L$ belongs to the domain of attraction of a $\gamma$-stable law $\mS_\gamma(\sigma,\rho,0)$ \cite[Theorem 2.6.1]{ibragimov1971}, where
\begin{equation}\label{eq:sigmarho}
	\sigma = \begin{cases}
		\left( \frac{\Gamma(2-\gamma)}{1-\gamma}(c_\infty^++c_\infty^-) \cos \left(\frac{\pi\gamma}{2}\right) \right)^{1/\gamma}, & \gamma \neq 1,\\[3mm]
		\frac{\pi}{2}(c_\infty^++c_\infty^-), & \gamma = 1,
	\end{cases}
	\quad \rho = \frac{c_\infty^+-c_\infty^-}{c_\infty^++c_\infty^-}.
\end{equation}
Condition \eqref{eq:tails:regvar} is equivalent to the same tail behavior of the L\'evy measure $\lambda$ at infinity, that is, $\lambda((x,\infty)) \sim c_\infty^+ k(x) x^{-\gamma}$ and $\lambda((-\infty,-x]) \sim c_\infty^- k(x) x^{-\gamma}$ as $x\to\infty$ \cite{embrechts1979subexponentiality}. Thus, Assumption \Afive{} concerns only the behavior of $\lambda$ at infinity.

The limiting behavior of $X^*$ also depends on the behavior of $\lambda$ near the origin. In some of the results it enters only through the Blumenthal--Getoor index of $\lambda$ \cite{blumenthal-getoor}, defined by
\begin{equation*}
	\beta_{BG} \coloneqq \inf \left\{ q \geq 0: \int_{|z|\leq 1} |z|^q \, \lambda(dz) < \infty \right\} \in [0,2].
\end{equation*}
For the stable limit with dependent increments, we assume that $\lambda$ follows a power law near the origin.

\begin{nassumption}{$(\beta)$}\label{assum-levym}
	For $\beta\in(0,2)$ and constants $c_0^+,c_0^-\geq0$ with $c_0^+ + c_0^->0$, it holds that
	\begin{equation*}
		\lambda([z,\infty)) \sim c_0^+z^{-\beta} \quad \text{and} \quad \lambda((-\infty,-z]) \sim c_0^-z^{-\beta}, \quad z \to 0.
	\end{equation*}
\end{nassumption}

Under this assumption $\beta_{BG}=\beta$. It does not restrict the behavior of large jumps and can also hold when $L$ has finite variance.

\section{Main results}\label{sec:main}

Throughout this section, $X$ satisfies the standing assumption of Section~\ref{sec:MMA}, and all limits are understood in the sense of convergence of finite-dimensional distributions. The results are organized according to the type of the limiting process and are summarized in Table~\ref{tab:summary} at the end of the section. Behind them is the decomposition of $X^*$ into three independent components, corresponding to the large jumps, the compensated small jumps and the Gaussian part of $\Lambda$ (see Section~\ref{subsec:decomposition}). Each component has its own normalization, and the limit of $X^*$ is determined by the components with the largest one.

For $\beta>0$, put
\begin{equation}\label{eq:Hbeta}
	H_\beta \coloneqq 1+\delta-\frac{\alpha_\delta}{\beta},
\end{equation}
where $\alpha_\delta$ is given by \eqref{eq:alphaomega:def}. This expression coincides with \eqref{eq:intro:H}. We have $H_\beta<1$ if and only if $\delta\beta<\alpha_\delta$. For $\beta=2$, we have
\begin{equation}\label{eq:H2}
	H_2=\frac{1}{2}+\frac{(1+\delta)(1-\alpha)}{2},
\end{equation}
so that $H_2\in(1/2,1)$ if $\alpha\in(0,1)$ and $2\delta<\alpha_\delta$. For $\alpha\in(0,1)$ and $\beta\in(1+\alpha,2)$, we have
\begin{equation}\label{eq:H:order}
	\frac{1}{1+\alpha}=H_{1+\alpha}<H_\beta<H_2.
\end{equation}

\begin{remark}
	In all the limit theorems below in which $L$ has a finite mean, we assume $\E L=0$ to avoid centering. This is not a restriction: in general the results apply to the centered process
	\begin{equation*}
		X^*(t)-t\,\E L\int_V f_1(x)\,\pi(dx),
	\end{equation*}
	which is the integrated process corresponding to the L\'evy basis $\Lambda-(\E L)(\pi\times\Leb)$, with L\'evy seed $L-\E L$.
	
	Recall also that, for $r>0$, we have $\E|L|^r<\infty$ if and only if $\int_{|z|>1}|z|^r\,\lambda(dz)<\infty$; see \cite[Theorem~25.3]{Sato}.
\end{remark}

\subsection{Brownian motion limit}

We start with the case in which both the L\'evy seed and the total mass $f_1$ have a finite second moment. In this case the limit is Brownian motion under the classical normalization.

\begin{theorem}\label{thm:BMcase}
	Suppose that $\int_{V} f_1(x)^2 \,\pi(dx) < \infty$. Suppose also that the L\'evy seed satisfies $\Var(L)<\infty$ and $\E L=0$.
	Then, as $T \to \infty$,
	\begin{equation*}
		\left\{ \frac{1}{T^{1/2}} X^*(Tt) \right\} \fdd \left\{\widetilde{\sigma} B(t) \right\},
	\end{equation*}
	where $\{ B(t)\}$ is standard Brownian motion and $\widetilde{\sigma}^2 = \Var(L) \int_{V} f_1(x)^2 \,\pi(dx)$.
\end{theorem}

If $X$ is square integrable, the condition $\int_V f_1(x)^2\,\pi(dx)<\infty$ ensures that its autocovariance function is integrable, and under Assumption~\Afour{} it holds for $\alpha>1$ (see Section~\ref{subsec:measure-pi}).

\subsection{Fractional Brownian motion limit}

If $\int_V f_1(x)^2\,\pi(dx)=\infty$, Theorem~\ref{thm:BMcase} does not apply. Under Assumption~\Afour{} this is the case for $\alpha\in(0,1)$, when $X$ exhibits long-range dependence. The integrated process then grows faster than $T^{1/2}$, and the limit depends on the L\'evy seed. We first consider the case in which $L$ has a Gaussian part, where the limit is fractional Brownian motion.

The variance of the limit depends on the kernel through the function $\psi$ from Assumption~\Athree{}. To express it, let $\psi\colon \R\to[0,1]$ be a nonincreasing function such that $\psi(v)=1$ for $v\leq0$ and $\psi(v) \to 0$ as $v \to \infty$. For $t\geq0$, $y>0$ and $w\in\R$, define
\begin{equation}\label{eq:Gt:def}
	G_t(y,w) \coloneqq y \left( \psi\left(\frac{-w}{y}\right) - \psi\left(\frac{t-w}{y}\right) \right).
\end{equation}
Moreover, let
\begin{equation}\label{eq:nuomega}
	\nu_\delta(dy)\coloneqq(1+\alpha_\delta)y^{-2-\alpha_\delta}\,dy, \quad y>0,
\end{equation}
which arises as the limit of the rescaled distribution of the time scales (see Lemma~\ref{lemma:pitilde}), and
\begin{equation}\label{eq:cpsi}
	c_\psi \coloneqq \int_0^{\infty}\int_{\R} y^{2\delta}G_1(y,w)^2\,dw\,\nu_\delta(dy).
\end{equation}

\begin{theorem}\label{thm:fBMcase}
	Suppose that Assumptions~\Atwo[2]{}, \Athree{} and \Afour{} hold with $\alpha\in(0,1)$ and $2\delta<\alpha_\delta$. Suppose also that the L\'evy seed satisfies $b>0$, $\E L=0$ and $\E|L|^r<\infty$ for some $r>1/H_2$.
	Then, as $T\to\infty$,
	\begin{equation*}
		\left\{ \frac{1}{T^{H_2}\ell(T^{1+\delta})^{1/2}} X^*(Tt) \right\} \fdd \left\{\widetilde{\sigma}_\psi B_{H_2}(t)\right\},
	\end{equation*}
	where $\{B_{H_2}(t)\}$ is standard fractional Brownian motion with Hurst index $H_2\in(1/2,1)$ given by \eqref{eq:H2}, and $\widetilde{\sigma}_\psi^2=b\,c_\psi$ with $c_\psi\in(0,\infty)$ given by \eqref{eq:cpsi} with $\psi$ from Assumption~\Athree{}.
\end{theorem}

The moment condition in Theorem~\ref{thm:fBMcase} holds if $\Var(L) < \infty$, and also under Assumption~\Afive{} with $\gamma > 1/H_2$. If $\gamma H_2 < 1$, Theorem~\ref{thm:gamma-stable}(ii) gives a $\gamma$-stable limit under the normalization stated there, provided its remaining assumptions hold.

If $\Var(L)<\infty$, then $\Var(X^*(T))\sim \Var(L)c_\psi T^{2H_2}\ell(T^{1+\delta})$ as $T\to\infty$ by Proposition~\ref{prop:int-variance}, so the normalization in Theorem~\ref{thm:fBMcase} is of the same order as the standard deviation of $X^*(T)$. The variance $b\,c_\psi$ of the limiting process at time $1$ is smaller than $\Var(L)c_\psi$ by $c_\psi \int_\R z^2 \,\lambda(dz)$. This is the limiting variance of the sum of the normalized jump components at time $1$, although this sum converges to zero in probability. Hence, when $L$ has jumps, the second moments of the normalized process do not converge to those of the limit. For integrated supOU processes, the moments of higher order grow faster than the normalization in the limit theorem suggests, a property referred to as intermittency; see \cite{GLST2019,grahovac2019,GLT21}, and \cite{grahovac2018trawl} for trawl processes. We expect that the same holds in the present setting.

\subsection{$(1+\alpha)$-stable L\'evy limit}

We now turn to the case $b=0$, still with $\alpha\in(0,1)$. If the L\'evy seed has a finite moment of order greater than $1+\alpha$ and its small jumps satisfy $\beta_{BG}<1+\alpha$, the limit is determined by the tail of $\widetilde{\pi}$. It is a stable L\'evy process whose index $1+\alpha$ comes from the measure $\pi$ and not from the L\'evy seed.

\begin{theorem}\label{thm:1+alpha-stable}
	Suppose that Assumptions~\Aone{} and \Afour{} hold with $\alpha \in (0,1)$. Suppose also that the L\'evy seed satisfies $b=0$, $\lambda\not\equiv0$, $\beta_{BG}<1+\alpha$, $\E L=0$ and $\E|L|^r<\infty$ for some $r>1+\alpha$.
	Then, as $T \to \infty$,
	\begin{equation*}
		\left\{ \frac{1}{T^{1/(1+\alpha)}\ell^{\#}(T)^{1/(1+\alpha)}} X^*(Tt) \right\} \fdd \left\{ S_{1+\alpha}(t) \right\},
	\end{equation*}
	where $\ell^{\#}$ is the de Bruijn conjugate of the function $x \mapsto 1/\ell(x^{1/(1+\alpha)})$, and the limit $\{S_{1+\alpha}\}$ is a $(1+\alpha)$-stable L\'evy process such that $S_{1+\alpha}(1) \overset{d}{=} \mS_{1+\alpha}(\widetilde{\sigma}_\alpha,\widetilde{\rho}_\alpha,0)$ with
	\begin{equation}\label{eq:sigma-alpha}
		\widetilde{\sigma}_\alpha = \left( -\frac{\Gamma(1-\alpha)}{\alpha} (c_\alpha^+ + c_\alpha^-)
		\cos\left( \frac{\pi(1+\alpha)}{2} \right) \right)^{1/(1+\alpha)}, \quad
		\widetilde{\rho}_\alpha = \frac{c_\alpha^+ - c_\alpha^-}{c_\alpha^+ + c_\alpha^-},
	\end{equation}
	where
	\begin{equation*}
		c_\alpha^+ \coloneqq \int_{(0,\infty)} z^{1+\alpha} \,\lambda(dz), \quad
		c_\alpha^- \coloneqq \int_{(-\infty,0)} |z|^{1+\alpha} \,\lambda(dz).
	\end{equation*}
\end{theorem}

In this regime, jumps of all sizes contribute to the limit, since $c_\alpha^+$ and $c_\alpha^-$ are integrals of $|z|^{1+\alpha}$ with respect to the whole L\'evy measure. These integrals are finite by the assumptions on the L\'evy seed. The condition $\beta_{BG}<1+\alpha$ controls the small jumps and the moment condition the large ones. The moment condition holds if $\Var(L)<\infty$, and also under Assumption~\Afive{} with $\gamma>1+\alpha$. The exponent $\delta$ enters Theorem~\ref{thm:1+alpha-stable} only through Assumption~\Aone{} and does not affect the limit.

\subsection{$\gamma$-stable L\'evy limit}

We now consider a L\'evy seed with regularly varying tails of index $\gamma\in(0,2)$, as in Assumption~\Afive{}. For a L\'evy process with such a seed, the classical normalization is of order $T^{1/\gamma}$ and the limit is a $\gamma$-stable L\'evy process. The next theorem shows that the same holds for $X^*$ in four cases. In cases (i)--(iv), the normalization $T^{1/\gamma}$ is of higher order than the normalization in Theorems~\ref{thm:BMcase}, \ref{thm:fBMcase}, \ref{thm:1+alpha-stable} and~\ref{thm:beta-stable}, respectively, and the limit is determined by the large jumps of $L$.

\begin{theorem}\label{thm:gamma-stable}
	Suppose that Assumption~\Afive{} holds with $\gamma \in (0,2)$ and that, for some $\varepsilon > 0$,
	\begin{equation}\label{eq:X1*:assump}
		\int_V \left( f_1(x)^{\gamma-\varepsilon} \vee f_1(x)^{\gamma+\varepsilon} \right)\, \pi(dx) < \infty.
	\end{equation}
	Assume also that one of the following conditions holds:
	\begin{enumerate}[(i)]
		\item $\int_V f_1(x)^2 \,\pi(dx) < \infty$.
		\item Assumptions~\Atwo[2]{} and \Afour{} hold with $\alpha \in (0,1)$ and $2\delta < \alpha_\delta$, and $\gamma H_2 < 1$.
		\item Assumptions~\Aone{} and \Afour{} hold with $\alpha \in (0,1)$, $b = 0$ and $\beta_{BG} < 1+\alpha$.
		\item Assumptions~\Atwo{}, \Afour{} and \Asix{} hold with $\alpha \in (0,1)$ and $\beta \in (1+\alpha,2)$ satisfying $\delta\beta < \alpha_\delta$, $b = 0$ and $\gamma H_\beta < 1$.
	\end{enumerate}
	Then, as $T \to \infty$,
	\begin{equation*}
		\left\{ \frac{1}{T^{1/\gamma} k^{\#}(T)^{1/\gamma}} X^*(Tt) \right\}
		\fdd \left\{ S_\gamma(t) \right\},
	\end{equation*}
	where $k^{\#}$ is the de Bruijn conjugate of the function $x \mapsto 1/k(x^{1/\gamma})$. The limit $\{S_{\gamma}\}$ is a $\gamma$-stable L\'evy process such that $S_\gamma(1) \overset{d}{=} \mS_\gamma(\widetilde{\sigma}_{1,\gamma}, \rho, 0)$, with
	\begin{equation*}
		\widetilde{\sigma}_{1,\gamma}
		= \sigma \left( \int_V f_1(x)^\gamma \,\pi(dx) \right)^{1/\gamma},
	\end{equation*}
	where $\sigma$ and $\rho$ are given by \eqref{eq:sigmarho}.
\end{theorem}

Condition \eqref{eq:X1*:assump} consists of two parts. On $\{f_1>1\}$, it requires that $f_1$ has a finite moment of order greater than $\gamma$. This holds in case (i) since $\gamma<2$. It also holds in cases (ii) and (iv), since under Assumption~\Afour{} the moments of $f_1$ of every order less than $1+\alpha$ are finite, and $\gamma<1/H_2<1+\alpha$ and $\gamma<1/H_\beta<1+\alpha$, respectively, by \eqref{eq:H:order}. In case (iii), it holds if and only if $\gamma<1+\alpha$. On $\{f_1\leq1\}$, the condition requires the integrability of $f_1^{\gamma-\varepsilon}$. This holds if $\gamma>1$, since $f_1\in L^1(\pi)$, and also if $\pi(V)<\infty$. Otherwise, it has to be checked separately.

\subsection{$\beta$-stable limit with dependent increments}\label{subsec:beta-stable}

We finally consider the case $b=0$ and $\alpha\in(0,1)$ in which the small jumps of $L$ are too active for Theorem~\ref{thm:1+alpha-stable} to apply. We assume the power law of Assumption~\Asix{} with $\beta>1+\alpha$, so that $\beta_{BG}=\beta>1+\alpha$. The small jumps then determine the limit. It is a $\beta$-stable process but, unlike the limits in the previous two subsections, it has dependent increments.

We first introduce the limiting process. Let $\alpha\in(0,1)$, $\delta \geq 0$ and $\beta \in (1+\alpha,2)$ be such that $\delta\beta<\alpha_\delta$, and let $\sigma_0 > 0$ and $\rho_0 \in [-1,1]$. Let $\Lambda_{\alpha,\beta}$ be a L\'evy basis on $(0,\infty)\times\R$ such that
\begin{equation*}
	C\left( \zeta ; \, \Lambda_{\alpha,\beta}(A) \right) = (\nu_\delta \times \Leb)(A)\, \kappa_{\mS_\beta(\sigma_0,\rho_0,0)}(\zeta)
\end{equation*}
for every $\zeta \in \R$ and every Borel set $A$ of finite $(\nu_\delta \times \Leb)$-measure, where $\nu_\delta$ is given by \eqref{eq:nuomega}. Whenever the integral is well defined, let
\begin{equation}\label{eq:Zalphabeta}
	Z_{\alpha,\beta}(t) \coloneqq \int_{(0,\infty)\times\R} y^\delta G_t(y,w) \,\Lambda_{\alpha,\beta}(dy,dw), \quad t \geq 0.
\end{equation}
Moreover, let
\begin{equation*}
	c_{\psi,\beta} \coloneqq \int_0^\infty \int_\R y^{\delta\beta} G_1(y,w)^\beta \,dw\,\nu_\delta(dy),
\end{equation*}
which for $\beta=2$ is the constant $c_\psi$ in \eqref{eq:cpsi}.

\begin{proposition}\label{prop:Zbeta}
	Suppose that the function $\psi$ in \eqref{eq:Gt:def} is locally absolutely continuous on $\R$ and satisfies
	\begin{equation}\label{eq:psi-derivative}
		\int_0^{\infty} |\psi'(v)|^\beta\,dv < \infty.
	\end{equation}
	Then $c_{\psi,\beta}\in(0,\infty)$ and the stochastic integral in \eqref{eq:Zalphabeta} is well defined for every $t \geq 0$. The process $\{Z_{\alpha,\beta}(t)\}$ has $\beta$-stable finite-dimensional distributions with
	\begin{equation*}
		Z_{\alpha,\beta}(1) \overset{d}{=} \mS_\beta\left( \sigma_0\, c_{\psi,\beta}^{1/\beta}, \rho_0,0 \right).
	\end{equation*}
	It is self-similar with index $H_\beta$ given by \eqref{eq:Hbeta}, and its increments are stationary but not independent.
\end{proposition}

For $\rho_0=0$, a change of variables shows that $Z_{\alpha,\beta}$ is a dilated fractional stable motion in the sense of \cite[Definition~1.1 and Lemma~2.1]{pipiras2004dilated}, with the kernel $F=-\psi$ and the self-similarity index $H_\beta$. These processes form one of the classes in the decomposition of symmetric stable self-similar mixed moving averages with stationary increments obtained in \cite{pipiras2002structure}.

Under Assumptions~\Atwo{} and~\Athree{}, the function $\psi$ satisfies the conditions of Proposition~\ref{prop:Zbeta} by Lemma~\ref{lemma:psi:Gt}(i), so $Z_{\alpha,\beta}$ is well defined in the following theorem.

\begin{theorem}\label{thm:beta-stable}
	Suppose that Assumptions~\Atwo{}, \Athree{}, \Afour{} and \Asix{} hold with $\alpha\in(0,1)$ and $\beta\in(1+\alpha,2)$ satisfying $\delta\beta<\alpha_\delta$. Suppose also that the L\'evy seed satisfies $b=0$, $\E L=0$ and $\E|L|^r<\infty$ for some $r>1/H_\beta$.
	Then, as $T \to \infty$,
	\begin{equation*}
		\left\{ \frac{1}{T^{H_\beta}\ell(T^{1+\delta})^{1/\beta}} X^*(Tt) \right\}
		\fdd \left\{ Z_{\alpha,\beta}(t) \right\},
	\end{equation*}
	where $H_\beta \in (1/(1+\alpha),1)$ is given by \eqref{eq:Hbeta}. The process $Z_{\alpha,\beta}$ is defined in \eqref{eq:Zalphabeta} with $\psi$ from Assumption~\Athree{} and with
	\begin{equation}\label{eq:X2beta:parameters}
		\sigma_0 = \left( \frac{\Gamma(2-\beta)}{1-\beta}(c_0^+ + c_0^-)
		\cos\left( \frac{\pi\beta}{2} \right) \right)^{1/\beta},
		\quad
		\rho_0 = \frac{c_0^+ - c_0^-}{c_0^+ + c_0^-},
	\end{equation}
	where $c_0^+$ and $c_0^-$ are the constants from Assumption~\Asix{}.
\end{theorem}

The moment condition in Theorem~\ref{thm:beta-stable} holds if $\Var(L) < \infty$ or if Assumption~\Afive{} holds with $\gamma > 1/H_\beta$. If Assumption~\Afive{} holds with $\gamma H_\beta < 1$ and the remaining assumptions of Theorem~\ref{thm:gamma-stable}(iv) hold, then that theorem gives a $\gamma$-stable L\'evy limit under its normalization.

\subsection{Summary}\label{subsec:summary}

Table~\ref{tab:summary} summarizes the main results. To state the conditions on the L\'evy seed in a compact form, let
\begin{equation*}
	r^* \coloneqq \sup\left\{ r\geq0 : \E|L|^r<\infty \right\}
\end{equation*}
denote the critical moment of the L\'evy seed, so that $r^*=\gamma$ under Assumption~\Afive{}. Each row of the table corresponds to one regime of the measure $\pi$ and of the L\'evy seed near the origin. In each regime there are two limits. If the tails of $L$ are light enough, $r^*>1/H$, the limit is self-similar with index $H$ and the normalization is $T^H$, up to a slowly varying factor. If the tails are heavy, in the sense that Assumption~\Afive{} holds with $\gamma<1/H$, the limit is a $\gamma$-stable L\'evy process with normalization $T^{1/\gamma}$, up to a slowly varying factor.

\begin{table}[H]
	\centering
	\small
	\setlength{\tabcolsep}{3.5pt}
	\renewcommand{\arraystretch}{1.25}
	\begin{tabular}{llllll}
		\toprule
		\multicolumn{3}{c}{Assumptions} & & \multicolumn{2}{c}{Limit} \\
		\cmidrule(r){1-3}\cmidrule(l){5-6}
		$\pi$ & L\'evy seed & Kernel & $H$ & $r^*>1/H$ & \Afive{}, $\gamma<1/H$ \\
		\midrule
		\multirow{2}{*}{$\int_V f_1^2\,d\pi<\infty$} & & & \multirow{2}{*}{$1/2$} & Brownian motion$^{\dagger}$ & $\gamma$-stable L\'evy \\
		& & & & (Thm.~\ref{thm:BMcase}) & (Thm.~\ref{thm:gamma-stable}(i)) \\
		\grayrule
		\multirow{2}{*}{\Afour{}, $\alpha\in(0,1)$} & \multirow{2}{*}{$b>0^{\,\ddagger}$} & \Atwo[2]{}, \Athree{}$^{\ddagger}$, & \multirow{2}{*}{$H_2$} & fractional BM & $\gamma$-stable L\'evy \\
		& & $2\delta<\alpha_\delta$ & & (Thm.~\ref{thm:fBMcase}) & (Thm.~\ref{thm:gamma-stable}(ii)) \\
		\grayrule
		\multirow{2}{*}{\Afour{}, $\alpha\in(0,1)$} & $b=0$, & \multirow{2}{*}{\Aone{}} & \multirow{2}{*}{$\frac{1}{1+\alpha}$} & $(1+\alpha)$-stable L\'evy & $\gamma$-stable L\'evy \\
		& $\beta_{BG}<1+\alpha$ & & & (Thm.~\ref{thm:1+alpha-stable}) & (Thm.~\ref{thm:gamma-stable}(iii)) \\
		\grayrule
		\multirow{2}{*}{\Afour{}, $\alpha\in(0,1)$} & $b=0$, \Asix{}, & \Atwo{}, \Athree{}$^{\ddagger}$, & \multirow{2}{*}{$H_\beta$} & $\beta$-stable $Z_{\alpha,\beta}$ & $\gamma$-stable L\'evy \\
		& $\beta>1+\alpha$ & $\delta\beta<\alpha_\delta$ & & (Thm.~\ref{thm:beta-stable}) & (Thm.~\ref{thm:gamma-stable}(iv)) \\
		\bottomrule
	\end{tabular}
	\caption{Summary of the main results. $^{\dagger}$\,Under $\Var(L)<\infty$ instead of $r^*>2$. $^{\ddagger}$\,Not needed for the $\gamma$-stable limit. The $\gamma$-stable limits also require condition \eqref{eq:X1*:assump}.}
	\label{tab:summary}
\end{table}

\section{Examples}\label{sec:examples}

Each example is presented in the same way. We first introduce the kernel $f$ and give the functions $f_1$ and $f_2$. Under \textit{Standing assumption}, we verify that $f$ is $\Lambda$-integrable and that the stochastic Fubini theorem applies, either because $\E|X(1)|<\infty$ or because \eqref{eq:fubini1}--\eqref{eq:fubini3b} hold. Under \textit{Kernel assumptions}, we choose the exponent $\delta$, compute the functions $\psi_x$ and verify Assumptions~\Aone{}, \Atwo[p]{} and~\Athree{} by means of Remark~\ref{rem:psi-check}. We also express Assumption~\Afour{} in terms of the measure $\pi$. The requirement in Assumption~\Athree{} that $\pi(\{\omega_\delta>r\})>0$ for all sufficiently large $r$ holds under Assumption~\Afour{}, and we do not repeat it in the examples. Under \textit{Discussion}, we collect what is specific to the example, such as the restrictions on the parameters in the limit theorems and the relation to known results.

For the supOU, trawl and supfOU processes, the stochastic Fubini conditions are taken from \cite[Section~4]{grahovac2026marcinkiewicz}. For the supCAR processes, we verify them directly, using Lemma~\ref{lemma:standing} in Section~\ref{subsec:prelim}.

When the L\'evy seed has infinite mean, we use the following bound. If Assumption~\Afive{} holds with $\gamma\leq1$ and $\varepsilon\in(0,\gamma)$, then
\begin{equation}\label{eq:large-jumps-bound}
	\int_{|z|>1}(1\wedge |z|y)\,\lambda(dz)
	\leq y^{\gamma-\varepsilon} \int_{|z|>1}|z|^{\gamma-\varepsilon} \,\lambda(dz)<\infty, \quad y \geq 0,
\end{equation}
since $1\wedge w\leq w^{\gamma-\varepsilon}$ for $w\geq0$. In particular, condition \eqref{eq:fubini2} follows from \eqref{eq:X1*:assump}.

\subsection{SupOU process}

Suppose that $V=(0,\infty)$ and
\begin{equation*}
	f(x,v) = e^{-xv}\1(v\geq0).
\end{equation*}
Then the process defined in \eqref{eq:mma:def} is the supOU process \cite{barndorff1998invGaussian,barndorff2000supOU}. We have
\begin{equation*}
	f_1(x) = x^{-1} \quad \text{and} \quad f_2(x,u) = x^{-1}e^{-xu}.
\end{equation*}

\smallskip\noindent\textit{Standing assumption.} The supOU process is well defined if and only if $m_{-1}(\pi)<\infty$ and $\int_{|z|>1}\log|z|\,\lambda(dz)<\infty$; see \cite{barndorff2000supOU,barndorff2011multivariate}. Conditions \eqref{eq:fubini1}, \eqref{eq:fubini3a} and \eqref{eq:fubini3b} are verified in \cite[Section~4.1]{grahovac2026marcinkiewicz}. The condition $f\in L^1(\pi\times\Leb)$ of the standing assumption is equivalent to $m_{-1}(\pi)<\infty$. Since $f\leq1$ and $f\in L^1(\pi\times\Leb)$, we have $f\in L^2(\pi\times\Leb)$. If $\E|L|<\infty$, Lemma~\ref{lemma:moments:X} with $r=1$ then gives $\E|X(1)|<\infty$, and the stochastic Fubini theorem applies. If Assumption~\Afive{} holds with $\gamma\leq1$ and \eqref{eq:X1*:assump} holds for some $\varepsilon\in(0,\gamma)$, condition \eqref{eq:fubini2} follows from \eqref{eq:large-jumps-bound}. Thus, all the stochastic Fubini conditions hold in this case as well.

\smallskip\noindent\textit{Kernel assumptions.} We take $\delta=0$, so that
\begin{equation*}
	\omega_\delta(x) = f_1(x) = x^{-1} \quad \text{and} \quad \A_\delta(x) = 1.
\end{equation*}
For every $x>0$ and $v\geq0$,
\begin{equation*}
	\psi_x(v) = \frac{f_2(x,\omega_\delta(x)v)}{f_1(x)} = e^{-v},
\end{equation*}
so $\psi_x=\psi$ does not depend on $x$, where $\psi(v)=e^{-v}$ for $v>0$ and $\psi(v)=1$ for $v\leq0$. Hence, Assumption~\Athree{} holds. By Remark~\ref{rem:psi-check}, Assumption~\Aone{} holds with $c_1=\int_0^\infty\psi(v)\,dv=1$, and Assumption~\Atwo[p]{} holds for every $p\in(1,2]$ with $c_p=\int_0^\infty|\psi'(v)|^p\,dv=1/p$. Since $\widetilde{\pi}((r,\infty))=\pi((0,r^{-1}))$, Assumption~\Afour{} is equivalent to
\begin{equation*}
	\pi((0,\eta)) \sim \eta^{1+\alpha}\ell(\eta^{-1}), \quad \eta\downarrow0.
\end{equation*}

\smallskip\noindent\textit{Discussion.} Limit theorems for integrated supOU processes were obtained in \cite{grahovac2019} in the finite variance case and in \cite{grahovac2020} in the infinite variance case. There the process is parametrized by a probability measure $\pi_0$, which corresponds to $\pi(dx)=x\,\pi_0(dx)$ in the present setting, and Assumption~\Afour{} becomes regular variation of $\pi_0$ at zero with index $\alpha$. In contrast to these papers, we do not require $\pi_0$ to have a monotone density near zero. With the normalization of \cite[Theorem~3.3]{grahovac2019}, Theorem~\ref{thm:beta-stable} gives the same $\beta$-stable limit, with the control measure in that theorem corrected to $\alpha\xi^{\alpha-\beta}\,d\xi\,ds$, as in (5.40) of its proof.

Our results also show that \cite[Theorem~1(I)]{grahovac2020} needs a correction. That theorem states a $\gamma$-stable L\'evy limit whenever $b=0$ and $\gamma<1+\alpha$. If Assumption~\Asix{} holds with $\beta>1+\alpha$, this is true only for $\gamma<\beta/(\beta-\alpha)$, while for $\beta/(\beta-\alpha)<\gamma<1+\alpha$ Theorem~\ref{thm:beta-stable} applies and the limit is $Z_{\alpha,\beta}$. Indeed, $H_\beta=1-\alpha/\beta$ here, and $T^{H_\beta}$ is of higher order than $T^{1/\gamma}$ in this range. The same correction applies to the scaling function in \cite[Theorem~3.1(a)]{GLT21}.

\subsection{Trawl process}

Suppose that $h\colon [0,\infty)\to(0,h(0)]$ is an integrable, nonincreasing, and continuous function with $h(0)<\infty$. Let $V=(0,h(0)]$, $\pi\equiv\Leb$ and
\begin{equation*}
	f(x,v) = \1(v\geq0,\,0<x\leq h(v)).
\end{equation*}
Then \eqref{eq:mma:def} defines the monotonic trawl process, see \cite[Chapter~8]{barndorff2018ambit}. The set
\begin{equation*}
	A_t \coloneqq \{(x,s)\colon s\leq t,\,0<x\leq h(t-s)\}
\end{equation*}
is commonly referred to as the trawl set, while the function $h$ is called the trawl function. Trawl processes were first introduced in \cite{barndorff2011statID} as a class of stationary infinitely divisible stochastic processes. A similar structure was considered in \cite{wolpert2005fou}, where such processes were referred to as upstairs representations. We have
\begin{equation*}
	f_1(x) = h^{\leftarrow}(x-) \quad \text{and} \quad f_2(x,u) = (h^{\leftarrow}(x-)-u)\1(h^{\leftarrow}(x-)>u),
\end{equation*}
for $u\geq0$, where $h^{\leftarrow}(x-)\coloneqq\sup\{v\geq0\colon h(v)\geq x\}$.

\smallskip\noindent\textit{Standing assumption.} The kernel formulas and the verification of the stochastic Fubini conditions are given in \cite[Section~4.2]{grahovac2026marcinkiewicz}. Here $X(t)=\Lambda(A_t)$, and $f$ is $\Lambda$-integrable. Moreover, $f\in L^1(\pi\times\Leb)\cap L^2(\pi\times\Leb)$, so $\E|L|<\infty$ implies $\E|X(1)|<\infty$ by Lemma~\ref{lemma:moments:X} with $r=1$.

\smallskip\noindent\textit{Kernel assumptions.} We take $\delta=0$, so that, for $x\in V$ with $f_1(x)>0$,
\begin{equation*}
	\omega_\delta(x) = f_1(x) \quad \text{and} \quad \A_\delta(x) = 1.
\end{equation*}
For every such $x$ and every $v\geq0$,
\begin{equation*}
	\psi_x(v) = \frac{f_2(x,\omega_\delta(x)v)}{f_1(x)} = (1-v)^+,
\end{equation*}
so $\psi_x=\psi$ does not depend on $x$, where $\psi(v)=(1-v)^+$ for $v>0$ and $\psi(v)=1$ for $v\leq0$. Moreover,
\begin{equation*}
	\pi(\{\omega_\delta>r\}) = \widetilde{\pi}((r,\infty)) = h(r) \in (0,\infty), \quad r>0.
\end{equation*}
Hence, Assumption A3($\delta$) holds. For every $p\in(1,2]$, we have $c_1=\int_0^\infty \psi(v)\,dv=1/2$ and $c_p=\int_0^\infty |\psi'(v)|^p\,dv=1$. By Remark~3.1, Assumptions A1($\delta$) and A2($\delta,p$) therefore hold. Assumption A4($\alpha$) is equivalent to
\begin{equation*}
	h(r) \sim \ell(r)r^{-1-\alpha}, \quad r\to\infty.
\end{equation*}

\smallskip\noindent\textit{Discussion.} For the trawl kernel, the function in \eqref{eq:Gt:def} is $G_t(y,w)=\Leb([w,w+y]\cap[0,t])$. Hence $Z_{\alpha,\beta}$ is, up to a constant and the skewness of the stable random measure, the Telecom process $Z_{\gamma,\delta}$ of \cite[Definition~2.6.27]{pipiras2017long} with $\gamma=1+\alpha$ and $\delta=\beta$, which arises as a limit of workload processes in models of network traffic \cite{kaj2008convergence}. For symmetric L\'evy bases, the limit $Z_{\alpha,\beta}$ was obtained in \cite[Theorem~2.2]{talarczyk2020}. It coincides, up to a constant, with the process (1.10) there. Theorem~\ref{thm:beta-stable} extends this result to non-symmetric L\'evy bases and requires weaker conditions on the trawl function and on the moments of the L\'evy seed, while \cite{talarczyk2020} also establishes convergence in law in the space of continuous functions. Limit theorems for partial sums of discretized trawl processes are obtained in \cite{pakkanen2021}.

\subsection{SupfOU processes}

Suppose that $V=(0,\infty)$. Fractional L\'evy-driven Ornstein--Uhlenbeck (fOU) processes are defined in \cite{wolpert2005fou}. Following \cite[Section~4.3]{grahovac2026marcinkiewicz}, we consider a superposition of fOU processes, which we call a supfOU process. For $\kappa>0$, its kernel is given by
\begin{equation*}
	f(x,v) = \frac{1}{\Gamma(\kappa)} (xv)^{\kappa-1} e^{-xv}, \quad v>0,
\end{equation*}
with $f(x,v)=0$ for $v\leq0$. For $\kappa=1$, this gives the supOU process. We have
\begin{equation*}
	f_1(x) = x^{-1} \quad
	\text{and} \quad
	f_2(x,u) = x^{-1} \frac{\Gamma_{\kappa}(xu)}{\Gamma(\kappa)},
\end{equation*}
where $\Gamma_{\kappa}(x)\coloneqq \int_x^{\infty} y^{\kappa-1} e^{-y}\,dy$ is the upper incomplete gamma function.

\smallskip\noindent\textit{Standing assumption.} We use the kernel properties and the existence and stochastic Fubini results in \cite[Section~4.3]{grahovac2026marcinkiewicz}. The condition $f\in L^1(\pi\times\Leb)$ of the standing assumption is equivalent to $m_{-1}(\pi)<\infty$. If $b>0$, the Gaussian integrability condition additionally requires $\kappa>1/2$. Under the existence conditions, \eqref{eq:fubini1}, \eqref{eq:fubini3a} and \eqref{eq:fubini3b} hold by the results cited above. If $\E|L|<\infty$, this also yields $\E|X(1)|<\infty$. Indeed, the contribution from $|z|>1$ to $\int_{|y|>1}|y|\,\nu_{X(1)}(dy)$ is bounded by
\begin{equation*}
	m_{-1}(\pi)\int_{|z|>1}|z|\,\lambda(dz)<\infty,
\end{equation*}
while the contribution from $|z|\leq1$ is finite by \eqref{eq:fubini1}. Hence $\E|X(1)|<\infty$ by \cite[Theorem~25.3]{Sato}, and the stochastic Fubini theorem applies.
If Assumption~\Afive{} holds with $\gamma\leq1$ and \eqref{eq:X1*:assump} holds for some $\varepsilon\in(0,\gamma)$, condition \eqref{eq:fubini2} follows from \eqref{eq:large-jumps-bound}. Together with the preceding results, this verifies all the stochastic Fubini conditions.

\smallskip\noindent\textit{Kernel assumptions.} We take $\delta=0$, so that
\begin{equation*}
	\omega_\delta(x) = f_1(x) = x^{-1} \quad \text{and} \quad \A_\delta(x) = 1.
\end{equation*}
For every $x>0$ and $v\geq0$,
\begin{equation*}
	\psi_x(v)=\frac{f_2(x,\omega_\delta(x)v)}{f_1(x)}
	=\frac{\Gamma_{\kappa}(v)}{\Gamma(\kappa)},
\end{equation*}
so $\psi_x=\psi$ does not depend on $x$, where $\psi(v)=\Gamma_\kappa(v)/\Gamma(\kappa)$ for $v>0$ and $\psi(v)=1$ for $v\leq0$. Hence, Assumption~\Athree{} holds for every $\kappa>0$. We have $\int_0^\infty\psi(v)\,dv=\kappa$ and, since $\psi'(v)=-v^{\kappa-1}e^{-v}/\Gamma(\kappa)$ for $v>0$,
\begin{equation*}
	\int_0^\infty |\psi'(v)|^p\,dv
	=\frac{\Gamma(p(\kappa-1)+1)}
	{p^{p(\kappa-1)+1}\Gamma(\kappa)^p}
\end{equation*}
if $\kappa>1-1/p$, while the integral is infinite otherwise. By Remark~\ref{rem:psi-check}, Assumption~\Aone{} holds with $c_1=\kappa$, and Assumption~\Atwo[p]{} holds for a fixed $p\in(1,2]$ if and only if $\kappa>1-1/p$. In particular, Assumption~\Atwo[2]{} holds if and only if $\kappa>1/2$. Since $f_1(x)=x^{-1}$ as for the supOU process, Assumption~\Afour{} takes the same form as there.

\smallskip\noindent\textit{Discussion.} The parameter $\kappa$ enters the limit theorems only through Assumption~\Atwo[p]{}, which holds if and only if $\kappa>1-1/p$. For $\kappa>1/2$ it holds for every $p\in(1,2]$, and all the results apply as for the supOU process, with the function $\psi$ given above. For $\kappa\leq1/2$, the kernel has a singularity at the origin which is not square integrable. Then Assumption~\Atwo[2]{} fails, so Theorem~\ref{thm:fBMcase} and case (ii) of Theorem~\ref{thm:gamma-stable} do not apply. Theorem~\ref{thm:beta-stable} and case (iv) of Theorem~\ref{thm:gamma-stable} still apply if $\kappa>1-1/\beta$, and Theorem~\ref{thm:1+alpha-stable} and case (iii) of Theorem~\ref{thm:gamma-stable}, which do not use Assumption~\Atwo[p]{}, apply for every $\kappa>0$.

\subsection{SupCAR(2)-I}

Suppose that $V=(0,\infty)$. The supCAR(2)-I process, introduced in \cite[Definition~3]{grahovac2026superpositions}, is given by the kernel
\begin{equation*}
	f(x,v) = v e^{-xv/2} \1(v>0).
\end{equation*}
We have
\begin{equation*}
	f_1(x) = \frac{4}{x^2}, \quad f_2(x,u) = \frac{4}{x^2} \left(1+\frac{xu}{2}\right) e^{-xu/2}.
\end{equation*}

\smallskip\noindent\textit{Standing assumption.} For every $q\in[1,2]$, a change of variables gives
\begin{equation*}
	\int_V\int_0^\infty f(x,v)^q\,dv\,\pi(dx)
	= \Gamma(q+1)\left(\frac{2}{q}\right)^{q+1}m_{-(q+1)}(\pi),
\end{equation*}
so that $f\in L^q(\pi\times\Leb)$ if and only if $m_{-(q+1)}(\pi)<\infty$. In particular, the condition $f\in L^1(\pi\times\Leb)$ of the standing assumption is equivalent to $m_{-2}(\pi)<\infty$.

In \cite[Theorem~2]{grahovac2026superpositions}, the process is shown to exist under $m_{-3}(\pi)<\infty$, that is, $f\in L^2(\pi\times\Leb)$, and a logarithmic moment condition on the L\'evy seed. The condition $m_{-3}(\pi)<\infty$ fails under Assumption~\Afour{} for $\alpha<1/2$. We therefore verify $\Lambda$-integrability and the stochastic Fubini conditions by Lemma~\ref{lemma:standing}, which for $b=0$ does not require $f\in L^2(\pi\times\Leb)$, but imposes a stronger condition on the L\'evy seed.

If $\E|L|<\infty$, Lemma~\ref{lemma:standing}(i) shows that $f$ is $\Lambda$-integrable and $\E|X(1)|<\infty$, provided that $m_{-(q+1)}(\pi)<\infty$ for some $q\in[1,2]$ satisfying $\int_{|z|\leq1}|z|^q\,\lambda(dz)<\infty$, and $m_{-3}(\pi)<\infty$ if $b>0$. The stochastic Fubini theorem then applies.

If Assumption~\Afive{} holds with $\gamma\leq1$, suppose again that $m_{-(q+1)}(\pi)<\infty$ for some $q\in[1,2]$ satisfying $\int_{|z|\leq1}|z|^q\,\lambda(dz)<\infty$, and $m_{-3}(\pi)<\infty$ if $b>0$. Suppose also that \eqref{eq:X1*:assump} holds for some $\varepsilon\in(0,\gamma)$. Since $ue^{-u}\leq e^{-u/2}$ for $u\geq0$, we have $f(x,s)\leq g(x,s)$, where
\begin{equation*}
	g(x,s)=\frac{2}{x}e^{-xs/4}, \quad s\geq0.
\end{equation*}
The function $g(x,\cdot)$ is nonincreasing, so \eqref{eq:fubini3a} holds. Moreover,
\begin{align*}
	\int_V\int_0^\infty g(x,s)^{\gamma-\varepsilon}\,ds\,\pi(dx)
	&= \frac{2}{\gamma-\varepsilon}\int_V f_1(x)^{(1+\gamma-\varepsilon)/2}\,\pi(dx)\\
	&\leq \frac{2}{\gamma-\varepsilon}\left(
	\int_{\{f_1>1\}}f_1(x)\,\pi(dx)
	+\int_{\{f_1\leq1\}}f_1(x)^{\gamma-\varepsilon}\,\pi(dx)\right)<\infty,
\end{align*}
since $\gamma-\varepsilon<(1+\gamma-\varepsilon)/2<1$. The last two integrals are finite by $m_{-2}(\pi)<\infty$ and \eqref{eq:X1*:assump}. Thus, Lemma~\ref{lemma:standing}(ii) gives both the $\Lambda$-integrability of $f$ and conditions \eqref{eq:fubini1}--\eqref{eq:fubini3b}.

\smallskip\noindent\textit{Kernel assumptions.} For every $x>0$ and $v>0$,
\begin{equation*}
	f(x,2v/x) = \frac{2}{x} v e^{-v}.
\end{equation*}
Thus, rescaling time by $2/x$ gives the function $ve^{-v}$ with amplitude $2/x$ for every $x$, so the amplitude equals the time scale. We take $\delta=1$, so that
\begin{equation*}
	\omega_\delta(x) = f_1(x)^{1/2} = \frac{2}{x}, \quad \A_\delta(x) = \omega_\delta(x) = \frac{2}{x}.
\end{equation*}

For every $x>0$ and $v\geq0$,
\begin{equation*}
	\psi_x(v) = \frac{f_2(x,\omega_\delta(x)v)}{f_1(x)} = (1+v)e^{-v},
\end{equation*}
so $\psi_x=\psi$ does not depend on $x$, where $\psi(v)=(1+v)e^{-v}$ for $v>0$ and $\psi(v)=1$ for $v\leq0$. Hence, Assumption~\Athree{} holds. Since $\psi'(v)=-ve^{-v}$ for $v>0$, Remark~\ref{rem:psi-check} shows that Assumption~\Aone{} holds with $c_1=\int_0^\infty\psi(v)\,dv=2$, and Assumption~\Atwo[p]{} holds for every $p\in(1,2]$ with $c_p=\int_0^\infty|\psi'(v)|^p\,dv=\Gamma(p+1)/p^{p+1}$.

Since $\widetilde{\pi}((r,\infty))=\pi((0,2r^{-1/2}))$, Assumption~\Afour{} is equivalent to
\begin{equation*}
	\pi((0,\eta)) \sim \left(\frac{\eta}{2}\right)^{2+2\alpha} \ell(4/\eta^2), \quad \eta\downarrow0.
\end{equation*}

\smallskip\noindent\textit{Discussion.} Under Assumption~\Afour{}, the moment $m_{-(q+1)}(\pi)$ is finite for $q<1+2\alpha$ and infinite for $q>1+2\alpha$. Hence, for $b=0$, an exponent $q$ as required in Lemma~\ref{lemma:standing} exists whenever $\beta_{BG}<1+2\alpha$. This is the case in Theorem~\ref{thm:1+alpha-stable}, where $\beta_{BG}<1+\alpha$, and in Theorem~\ref{thm:beta-stable}, where $\beta_{BG}=\beta<1+2\alpha$, as well as in cases (iii) and (iv) of Theorem~\ref{thm:gamma-stable}. For $b>0$ we need $m_{-3}(\pi)<\infty$. If $\alpha<1/2$, this fails, so $f\notin L^2(\pi\times\Leb)$ and $f$ is not $\Lambda$-integrable. In Theorem~\ref{thm:BMcase}, whose condition on $\pi$ is $m_{-4}(\pi)<\infty$, we may take $q=2$, since $m_{-3}(\pi)\leq m_{-2}(\pi)+m_{-4}(\pi)$.

Compared with the previous examples, the exponent $\delta=1$ changes the admissible ranges of the parameters. Since $\alpha_\delta=1+2\alpha$, the restriction $\delta\beta<\alpha_\delta$ in the definition of $Z_{\alpha,\beta}$ and in Theorem~\ref{thm:beta-stable} becomes $\beta<1+2\alpha$, so that $1+\alpha<\beta<\min\{2,1+2\alpha\}$, and $H_\beta=2-(1+2\alpha)/\beta$. In Theorem~\ref{thm:fBMcase}, the restriction $2\delta<\alpha_\delta$ becomes $\alpha>1/2$, and the fractional Brownian motion limit has Hurst index $H_2=3/2-\alpha$.

\subsection{SupCAR(2)-II}

Suppose that $V=(0,\infty)\times(0,1)$. The supCAR(2)-II process, introduced in \cite[Definition~4]{grahovac2026superpositions}, is given by the kernel
\begin{equation*}
	f(\varrho,\theta,v) = \frac{e^{-\varrho\theta v}-e^{-\varrho v}}{\varrho(1-\theta)} \1(v>0).
\end{equation*}
We have
\begin{equation*}
	f_1(\varrho,\theta) = \frac{1}{\varrho^2\theta}, \quad f_2(\varrho,\theta,u) = \frac{e^{-\varrho\theta u}-\theta e^{-\varrho u}}{\varrho^2\theta(1-\theta)},
\end{equation*}
and
\begin{equation}\label{eq:supcar2:integrals}
	\begin{aligned}
		\int_0^{\infty} v f(\varrho,\theta,v)\,dv &= \frac{1+\theta}{\varrho\theta} f_1(\varrho,\theta),\\
		\int_0^{\infty} f(\varrho,\theta,v)^2\,dv &= \frac{1}{2\varrho(1+\theta)} f_1(\varrho,\theta).
	\end{aligned}
\end{equation}
By H\"older's inequality, for $p\in(1,2]$,
\begin{equation}\label{eq:supcar2:holder}
	\int_0^{\infty} f(\varrho,\theta,v)^p\,dv \leq f_1(\varrho,\theta)^{2-p}\left(\int_0^{\infty} f(\varrho,\theta,v)^2\,dv\right)^{p-1}
	= \frac{f_1(\varrho,\theta)}{(2\varrho(1+\theta))^{p-1}}.
\end{equation}

In \cite[Theorem~3]{grahovac2026superpositions}, the process is shown to exist under a logarithmic moment condition on the L\'evy seed and three integrability conditions on $\pi$. One of them is $\int_V(\varrho^3\theta)^{-1}\,\pi(d\varrho,d\theta)<\infty$, which by \eqref{eq:supcar2:integrals} is equivalent to $f\in L^2(\pi\times\Leb)$. As for the supCAR(2)-I process, this condition may fail under Assumption~\Afour{}, and we verify $\Lambda$-integrability and the stochastic Fubini conditions by Lemma~\ref{lemma:standing}. The condition involving $|\log(1-\theta)|/\varrho$ in \cite[Definition~4]{grahovac2026superpositions} is not needed, since the bound $f\leq1/(\varrho(1-\theta))$ used in the proof of \cite[Theorem~3]{grahovac2026superpositions} can be replaced by $f\leq1/\varrho$.

Rescaling time by $1/(\varrho\theta)$ gives
\begin{equation*}
	f\left(\varrho,\theta,\frac{v}{\varrho\theta}\right) = \frac{1}{\varrho}\frac{e^{-v}-e^{-v/\theta}}{1-\theta}, \quad v>0.
\end{equation*}
On this time scale, the kernel has amplitude $1/\varrho$, and its shape depends only on $\theta$. When both parameters vary, the choice of $\delta$ and the existence of a common limiting function $\psi$ depend on the joint behavior of $\varrho$ and $\theta$. We consider two cases in which one of the parameters is fixed.

\medskip
\noindent\emph{(a) $\varrho=\varrho_0>0$ is fixed.}
Let $\pi$ be the product of the point mass at $\varrho_0$ and a measure $\pi_\theta$ on $(0,1)$.

\smallskip\noindent\textit{Standing assumption.} The condition $f\in L^1(\pi\times\Leb)$ of the standing assumption is equivalent to $\int_0^1\theta^{-1}\,\pi_\theta(d\theta)<\infty$. By \eqref{eq:supcar2:integrals} and \eqref{eq:supcar2:holder}, for every $q\in[1,2]$,
\begin{equation*}
	\int_0^1\int_0^\infty f(\varrho_0,\theta,v)^q\,dv\,\pi_\theta(d\theta)
	\leq \frac{(2\varrho_0)^{1-q}}{\varrho_0^2}\int_0^1\theta^{-1}\,\pi_\theta(d\theta)<\infty.
\end{equation*}
In particular, $f\in L^2(\pi\times\Leb)$. Hence, if $\E|L|<\infty$, Lemma~\ref{lemma:standing}(i) applies with $q=2$, giving the $\Lambda$-integrability of $f$ and $\E|X(1)|<\infty$. The stochastic Fubini theorem then applies.

If Assumption~\Afive{} holds with $\gamma\leq1$, condition \eqref{eq:fubini1} follows from $f\in L^2(\pi\times\Leb)$, and \eqref{eq:fubini2} holds since $\pi_\theta$ is finite, which follows from $\int_0^1\theta^{-1}\,\pi_\theta(d\theta)<\infty$. For $s\geq0$, we have
\begin{align*}
	f(\varrho_0,\theta,s)
	&= \int_0^s e^{-\varrho_0\theta(s-u)}e^{-\varrho_0u}\,du\\
	&\leq e^{-\varrho_0\theta s/2}\int_0^\infty e^{-\varrho_0(1-\theta/2)u}\,du\\
	&= \frac{e^{-\varrho_0\theta s/2}}{\varrho_0(1-\theta/2)}
	\leq \frac{2}{\varrho_0}e^{-\varrho_0\theta s/2}.
\end{align*}
Thus, $f(\varrho_0,\theta,s)\leq g(\theta,s)$, where
\begin{equation*}
	g(\theta,s)=\frac{2}{\varrho_0}e^{-\varrho_0\theta s/2}, \quad s \geq 0.
\end{equation*}
The function $g(\theta,\cdot)$ is nonincreasing, so \eqref{eq:fubini3a} holds. For any $\varepsilon\in(0,\gamma)$, we obtain
\begin{equation*}
	\int_0^1\int_0^\infty g(\theta,s)^{\gamma-\varepsilon}\,ds\,\pi_\theta(d\theta)
	= \frac{2(2/\varrho_0)^{\gamma-\varepsilon}}{(\gamma-\varepsilon)\varrho_0}
	\int_0^1\theta^{-1}\,\pi_\theta(d\theta)<\infty.
\end{equation*}
Thus, as in the proof of Lemma~\ref{lemma:standing}(ii), we obtain \eqref{eq:fubini3b} and the $\Lambda$-integrability of $f$.

\smallskip\noindent\textit{Kernel assumptions.} The amplitude $1/\varrho_0$ is constant, and the time scale $1/(\varrho_0\theta)$ is proportional to $f_1(\varrho_0,\theta)$. We take $\delta=0$, so that
\begin{equation*}
	\omega_\delta(\varrho_0,\theta) = f_1(\varrho_0,\theta) = \frac{1}{\varrho_0^2\theta}, \quad \A_\delta(\varrho_0,\theta) = 1.
\end{equation*}
By \eqref{eq:supcar2:integrals} and \eqref{eq:supcar2:holder}, Assumptions~\Aone{} and~\Atwo[p]{} hold for every $p\in(1,2]$ with $c_1=2\varrho_0$ and $c_p=(2\varrho_0)^{1-p}$.

For $v\geq0$, we have
\begin{equation*}
	\psi_{(\varrho_0,\theta)}(v) = \frac{f_2(\varrho_0,\theta,\omega_\delta(\varrho_0,\theta)v)}{f_1(\varrho_0,\theta)}
	= \frac{e^{-v/\varrho_0}-\theta e^{-v/(\varrho_0\theta)}}{1-\theta}.
\end{equation*}
In this case $\psi_{(\varrho_0,\theta)}$ depends on $\theta$, but it tends to $e^{-v/\varrho_0}$ as $\theta\downarrow0$. Define $\psi(v)=e^{-v/\varrho_0}$ for $v>0$ and $\psi(v)=1$ for $v\leq0$. For every $a>0$, we have
\begin{equation*}
	\int_0^a |\psi_{(\varrho_0,\theta)}(v)-\psi(v)|\,dv \leq \frac{\theta}{1-\theta} \int_0^{\infty} \left(e^{-v/\varrho_0}-e^{-v/(\varrho_0\theta)}\right)\,dv = \varrho_0\theta.
\end{equation*}
Since $\omega_\delta(\varrho_0,\theta)>r$ implies $\theta<1/(\varrho_0^2r)$, the normalized average in \eqref{eq:psi} is bounded by $1/(\varrho_0r)$ whenever its denominator is positive. Thus, Assumption~\Athree{} holds.

Since $\widetilde{\pi}((r,\infty))=\pi_\theta((0,1/(\varrho_0^2r)))$ for all sufficiently large $r$, Assumption~\Afour{} is equivalent to
\begin{equation*}
	\pi_\theta((0,\eta)) \sim (\varrho_0^2\eta)^{1+\alpha} \ell(1/(\varrho_0^2\eta)), \quad \eta\downarrow0.
\end{equation*}

\medskip
\noindent\emph{(b) $\theta=\theta_0\in(0,1)$ is fixed.}
Let $\pi$ be the product of a measure $\pi_\varrho$ on $(0,\infty)$ and the point mass at $\theta_0$.

\smallskip\noindent\textit{Standing assumption.} For every $q\in[1,2]$, a change of variables gives
\begin{equation*}
	\int_V\int_0^\infty f(\varrho,\theta_0,v)^q\,dv\,\pi(d\varrho,d\theta)
	= c_{q,\theta_0}m_{-(q+1)}(\pi_\varrho),
\end{equation*}
where $c_{q,\theta_0}\in(0,\infty)$, so that $f\in L^q(\pi\times\Leb)$ if and only if $m_{-(q+1)}(\pi_\varrho)<\infty$. In particular, the condition $f\in L^1(\pi\times\Leb)$ of the standing assumption is equivalent to $m_{-2}(\pi_\varrho)<\infty$, and $f\in L^2(\pi\times\Leb)$ is equivalent to $m_{-3}(\pi_\varrho)<\infty$, which fails under Assumption~\Afour{} for $\alpha<1/2$.

If $\E|L|<\infty$, Lemma~\ref{lemma:standing}(i) shows that $f$ is $\Lambda$-integrable and $\E|X(1)|<\infty$, provided that $m_{-(q+1)}(\pi_\varrho)<\infty$ for some $q\in[1,2]$ satisfying $\int_{|z|\leq1}|z|^q\,\lambda(dz)<\infty$, and $m_{-3}(\pi_\varrho)<\infty$ if $b>0$. The stochastic Fubini theorem then applies.

If Assumption~\Afive{} holds with $\gamma\leq1$, suppose again that $m_{-(q+1)}(\pi_\varrho)<\infty$ for some $q\in[1,2]$ satisfying $\int_{|z|\leq1}|z|^q\,\lambda(dz)<\infty$, and $m_{-3}(\pi_\varrho)<\infty$ if $b>0$. Suppose also that \eqref{eq:X1*:assump} holds for some $\varepsilon\in(0,\gamma)$. We have $f(\varrho,\theta_0,s)\leq g(\varrho,s)$, where
\begin{equation*}
	g(\varrho,s)=\frac{e^{-\varrho\theta_0s}}{\varrho(1-\theta_0)}, \quad s\geq0.
\end{equation*}
The function $g(\varrho,\cdot)$ is nonincreasing, so \eqref{eq:fubini3a} holds. Moreover,
\begin{equation*}
	\int_0^\infty\int_0^\infty g(\varrho,s)^{\gamma-\varepsilon}\,ds\,\pi_\varrho(d\varrho)
	= \frac{m_{-(1+\gamma-\varepsilon)}(\pi_\varrho)}
	{(\gamma-\varepsilon)\theta_0(1-\theta_0)^{\gamma-\varepsilon}}<\infty.
\end{equation*}
Indeed, $m_{-(1+\gamma-\varepsilon)}(\pi_\varrho)\leq m_{-2}(\pi_\varrho)+m_{-2(\gamma-\varepsilon)}(\pi_\varrho)$, and the last moment is finite by \eqref{eq:X1*:assump}. Thus, Lemma~\ref{lemma:standing}(ii) gives both the $\Lambda$-integrability of $f$ and conditions \eqref{eq:fubini1}--\eqref{eq:fubini3b}.

\smallskip\noindent\textit{Kernel assumptions.} Both the time scale $1/(\varrho\theta_0)$ and the amplitude $1/\varrho$ are proportional to $\varrho^{-1}$. We take $\delta=1$, so that
\begin{equation*}
	\omega_\delta(\varrho,\theta_0) = f_1(\varrho,\theta_0)^{1/2} = \frac{1}{\varrho\sqrt{\theta_0}}, \quad \A_\delta(\varrho,\theta_0) = \omega_\delta(\varrho,\theta_0).
\end{equation*}
By \eqref{eq:supcar2:integrals} and \eqref{eq:supcar2:holder}, Assumptions~\Aone{} and~\Atwo[p]{} hold for every $p\in(1,2]$ with $c_1=(1+\theta_0)/\sqrt{\theta_0}$ and $c_p=\bigl(\sqrt{\theta_0}/(2(1+\theta_0))\bigr)^{p-1}$.

For $v\geq0$, we have
\begin{equation*}
	\psi_{(\varrho,\theta_0)}(v) = \frac{f_2(\varrho,\theta_0,\omega_\delta(\varrho,\theta_0)v)}{f_1(\varrho,\theta_0)}
	= \frac{e^{-\sqrt{\theta_0}\,v}-\theta_0e^{-v/\sqrt{\theta_0}}}{1-\theta_0},
\end{equation*}
which does not depend on $\varrho$. Thus, Assumption~\Athree{} holds, with $\psi$ given by the last expression for $v\geq0$ and by $\psi(v)=1$ for $v<0$.

Since $\widetilde{\pi}((r,\infty))=\pi_\varrho((0,1/\sqrt{\theta_0r}))$, Assumption~\Afour{} is equivalent to
\begin{equation*}
	\pi_\varrho((0,\eta)) \sim (\sqrt{\theta_0}\,\eta)^{2+2\alpha} \ell(1/(\theta_0\eta^2)), \quad \eta\downarrow0.
\end{equation*}

\smallskip\noindent\textit{Discussion.} In case (a), we have $\delta=0$ and $f\in L^2(\pi\times\Leb)$, so no restrictions arise beyond those of the limit theorems, and the limits are of the same form as for the supOU process, with $\psi(v)=e^{-v/\varrho_0}$. Case (b) is analogous to the supCAR(2)-I process. Under Assumption~\Afour{}, the moment $m_{-(q+1)}(\pi_\varrho)$ is finite for $q<1+2\alpha$ and infinite for $q>1+2\alpha$, and the discussion of the exponent $q$ given there applies with $\pi$ replaced by $\pi_\varrho$. In particular, if $b>0$ and $\alpha<1/2$, then $f\notin L^2(\pi\times\Leb)$ and $f$ is not $\Lambda$-integrable. Since $\delta=1$, the restrictions on the parameters are also the same as there: $1+\alpha<\beta<\min\{2,1+2\alpha\}$ in Theorem~\ref{thm:beta-stable}, and $\alpha>1/2$ in Theorem~\ref{thm:fBMcase}, where the fractional Brownian motion limit has Hurst index $3/2-\alpha$.

\subsection{Moving average processes}

If $V$ is a one-point space and $\pi(V)=1$, then $\Lambda$ is generated by the increments of a two-sided L\'evy process $\{L(t)\}$ with $L(1)\overset{d}{=}L$. In this case, \eqref{eq:mma:def} reduces to
\begin{equation*}
	X(t) = \int_{\R} f(t-s)\,L(ds).
\end{equation*}
The function $f_1$ reduces to the constant $I_f\coloneqq \int_0^{\infty} f(v)\,dv\in(0,\infty)$, while $f_2(u)=\int_u^{\infty} f(v)\,dv$ for $u\geq0$.

\smallskip\noindent\textit{Standing assumption.} Suppose that $f$ is nonnegative and causal, and that $f\in L^1(\Leb)\cap L^q(\Leb)$ for some $q\in[1,2]$ satisfying $\int_{|z|\leq1}|z|^q\,\lambda(dz)<\infty$, with $f\in L^2(\Leb)$ if $b>0$. If $\E|L|<\infty$, then $f$ is $\Lambda$-integrable and $\E|X(1)|<\infty$ by Lemma~\ref{lemma:standing}(i). If Assumption~\Afive{} holds with $\gamma\leq1$, condition \eqref{eq:X1*:assump} holds for every $\varepsilon\in(0,\gamma)$, since $f_1$ is constant. In this case, Lemma~\ref{lemma:standing}(ii) applies with $g=f$, provided that $f$ is nonincreasing on $(0,\infty)$ and
\begin{equation*}
	\int_0^\infty f(s)^{\gamma-\varepsilon}\,ds<\infty
\end{equation*}
for some $\varepsilon\in(0,\gamma)$. This condition does not follow from $f\in L^1(\Leb)$.

\smallskip\noindent\textit{Kernel assumptions.} Since $\widetilde{\pi}$ is the point mass at $I_f$, its tail vanishes for $r\geq I_f$. Moreover, $\pi(\{\omega_\delta>r\})=0$ for $r\geq I_f^{1/(1+\delta)}$. Hence, neither Assumption~\Athree{} nor Assumption~\Afour{} holds. Theorems~\ref{thm:fBMcase}, \ref{thm:1+alpha-stable} and~\ref{thm:beta-stable} do not apply.

\smallskip\noindent\textit{Discussion.} Since $\int_V f_1(x)^2\,\pi(dx)=I_f^2<\infty$, Theorem~\ref{thm:BMcase} applies whenever $\Var(L)<\infty$ and $\E L=0$, with $\widetilde{\sigma}^2=\Var(L)I_f^2$. Under Assumption~\Afive{}, condition \eqref{eq:X1*:assump} holds since $f_1$ is constant, and Theorem~\ref{thm:gamma-stable}(i) gives a $\gamma$-stable L\'evy limit with scale parameter $\sigma I_f$ and skewness parameter $\rho$, where $\sigma$ and $\rho$ are given by \eqref{eq:sigmarho}.

Thus, only two limits arise: Brownian motion if $L$ has finite variance, and a $\gamma$-stable L\'evy process if $L$ has regularly varying tails. The same holds in the discrete setting, where partial sums of moving averages with summable coefficients converge to Brownian motion in the finite variance case and, for innovations with regularly varying tails, to a stable L\'evy process (see \cite{davis1985limit,avram1992weak}).

\section{Proofs}\label{sec:proofs}

\subsection{Preliminary results}\label{subsec:prelim}

We begin with criteria for the standing assumption of Section~\ref{sec:MMA}, which are used in Section~\ref{sec:examples}. The first one applies when the L\'evy seed has a finite mean, and the second one when its tails are regularly varying with index $\gamma\leq1$.

\begin{lemma}\label{lemma:standing}
	Let $f$ be a nonnegative causal kernel such that $f\in L^1(\pi\times\Leb)\cap L^q(\pi\times\Leb)$ for some $q\in[1,2]$ with $\int_{|z|\leq1}|z|^q\,\lambda(dz)<\infty$, and $f\in L^2(\pi\times\Leb)$ if $b>0$.
	\begin{enumerate}[(i)]
		\item If $\E|L|<\infty$, then $f$ is $\Lambda$-integrable and $\E|X(1)|<\infty$.
		\item Suppose that Assumption~\Afive{} holds with $\gamma\leq1$ and that \eqref{eq:X1*:assump} holds for some $\varepsilon\in(0,\gamma)$. If there exists a measurable function $g\colon V\times\R\to[0,\infty)$ satisfying \eqref{eq:fubini3a} such that $f\leq g$ on $V\times(0,\infty)$ and
		\begin{equation*}
			\int_V \int_0^\infty g(x,s)^{\gamma-\varepsilon} \,ds\,\pi(dx)<\infty,
		\end{equation*}
		then $f$ is $\Lambda$-integrable and \eqref{eq:fubini1}--\eqref{eq:fubini3b} hold.
	\end{enumerate}
	In both cases, the standing assumption holds.
\end{lemma}

The condition $\int_{|z|\leq1}|z|^q\,\lambda(dz)<\infty$ holds for $q=2$, and for every $q\in[1,2]$ with $q>\beta_{BG}$.

\begin{proof}
	Write $f=f(x,s)$. For $|z|\leq1$, we have $|\tau(zf)-f\tau(z)|=|z|f\,\1(|z|f>1)\leq|z|^qf^q$ and $1\wedge|zf|^2\leq|z|^qf^q$, since $1\leq q\leq2$. For $|z|>1$, we have $|\tau(zf)-f\tau(z)|=|z|f\,\1(|z|f\leq1)\leq1\wedge|z|f$ and $1\wedge|zf|^2\leq1\wedge|z|f$. Since $f\in L^1(\pi\times\Leb)\cap L^q(\pi\times\Leb)$, the first and third conditions in \eqref{eq:rajros:gen} therefore hold if
	\begin{equation}\label{eq:standing:large}
		\int_V\int_0^\infty\int_{|z|>1}\left(1\wedge|z|f(x,s)\right)\,\lambda(dz)\,ds\,\pi(dx)<\infty.
	\end{equation}
	The second condition holds since $f\in L^2(\pi\times\Leb)$ if $b>0$. The bound for $|z|\leq1$ also gives \eqref{eq:fubini1}.
	
	\textup{(i)}\enspace If $\E|L|<\infty$, then $\int_{|z|>1}|z|\,\lambda(dz)<\infty$, and \eqref{eq:standing:large} follows from $1\wedge|z|f\leq|z|f$ and $f\in L^1(\pi\times\Leb)$. Hence $f$ is $\Lambda$-integrable. Moreover,
	\begin{equation*}
		\int_\R |zf|\1(|zf|>1)\,\lambda(dz)
		\leq \left(\int_{|z|>1}|z|\,\lambda(dz)\right)f
		+\left(\int_{|z|\leq1}|z|^q\,\lambda(dz)\right)f^q.
	\end{equation*}
	By \cite[Theorem~2.7]{rajput1989spectral}, the integral of the left-hand side over $V\times\R$ is $\int_{|y|>1}|y|\nu_{X(1)}(dy)$, where $\nu_{X(1)}$ denotes the L\'evy measure of $X(1)$. Hence $\E|X(1)|<\infty$ by \cite[Theorem~25.3]{Sato}.
	
	\textup{(ii)}\enspace We apply \eqref{eq:large-jumps-bound}. Taking $y=g(x,s)$ gives \eqref{eq:fubini3b}, taking $y=f_1(x)$ and using \eqref{eq:X1*:assump} gives \eqref{eq:fubini2}, and taking $y=f(x,s)\leq g(x,s)$ gives \eqref{eq:standing:large}.
\end{proof}

We next give moment formulas for $X$ and $X^*$.

\begin{lemma}\label{lemma:moments:X}
	Let $X$ be the causal MMA process defined in \eqref{eq:mma:def}. For $r>0$, suppose that
	\begin{equation*}
		\int_{|z|>1} |z|^r \, \lambda(dz) < \infty,
	\end{equation*}
	and that $f\in L^r(\pi\times\Leb)$ if $r \geq 2$, whereas $f\in L^r(\pi\times\Leb) \cap L^2(\pi\times\Leb)$ if $0<r<2$. Then $\E|X(t)|^r < \infty$ for every $t \in \R$.
	
	In particular, if $\int_{|z|>1} z^2 \, \lambda(dz) < \infty$ and $f\in L^2(\pi\times\Leb)$, then $X$ is square integrable and, for $t\in\R$ and $h\geq0$,
	\begin{align}
		\E(X(t)) &= \E L \int_V f_1(x) \, \pi(dx), \notag \\
		\Var(X(t)) &= \Var(L) \int_V \int_0^{\infty} f(x,v)^2 \, dv \, \pi(dx), \notag \\
		\gamma_X(h) &= \Cov(X(0),X(h)) = \Var(L) \int_V \int_0^{\infty} f(x,v) f(x,v+h) \, dv \, \pi(dx). \label{eq:cov}
	\end{align}
\end{lemma}

\begin{proof}
	We follow the proof of \cite[Proposition~2.1]{curato2019}. The same estimates apply when $\pi$ is $\sigma$-finite. Let $\nu_{X(t)}$ denote the L\'evy measure of $X(t)$. Using the formula in \cite[Theorem~2.7]{rajput1989spectral} and changing variables to $u=t-s$, we obtain by causality of $f$ that
	\begin{equation*}
		\int_{|y|>1} |y|^r \,\nu_{X(t)}(dy)
		= \int_V \int_0^{\infty} \int_\R |f(x,u)z|^r \1(|f(x,u)z|>1) \,\lambda(dz)\,du\,\pi(dx).
	\end{equation*}
	The contribution from $\{|z|>1\}$ is finite because $\int_{|z|>1}|z|^r\,\lambda(dz)<\infty$ and $f \in L^r(\pi\times\Leb)$. On $\{|z|\leq 1\}$, the integrand is bounded by $f(x,u)^r z^2$ if $r\geq 2$, since $|z|^r\leq z^2$, and by $f(x,u)^2 z^2$ if $0<r<2$, since $|y|^r\1(|y|>1)\leq y^2$ for every $y\in\R$. This contribution is also finite by the assumptions on $f$ and the finiteness of $\int_{|z|\leq 1}z^2\,\lambda(dz)$. Hence $\E|X(t)|^r<\infty$ by \cite[Corollary~25.8]{Sato}.
	
	Assume now that $\int_{|z|>1}z^2\,\lambda(dz)<\infty$ and $f\in L^2(\pi\times\Leb)$. Then $\E L^2<\infty$ by \cite[Corollary 25.8]{Sato}, so $\kappa_L$ is twice continuously differentiable with $\kappa_L'(0)=i\E L$ and $\kappa_L''(0)=-\Var(L)$. By \cite[Proposition 2.6]{rajput1989spectral}, the cumulant function of the finite-dimensional distributions of the MMA process is given by
	\begin{equation*}
		\kappa_{\left(X(t_1), \dots, X(t_m)\right)}(\zeta_1, \dots \zeta_m) = \int_V \int_{\R} \kappa_{L} \left( \sum_{j=1}^m \zeta_j f(x, t_j-s) \right) \, ds \, \pi(dx),
	\end{equation*}
	where $t_1 \leq \cdots \leq t_m$. The L\'evy--Khintchine formula gives $|\kappa_L''(\zeta)| \leq \Var(L)$ and $|\kappa_L'(\zeta)| \leq |\E L| + \Var(L) |\zeta|$. These bounds justify differentiation under the integral by dominated convergence, since $f \in L^1(\pi \times \Leb) \cap L^2(\pi \times \Leb)$.
	
	By causality, $f(x,t_j-s)=0$ for $s>t_j$. For $m=1$ and $t_1=t$, we get
	\begin{align*}
		\kappa_{X(t)}'(0) &= \kappa_{L}'(0) \int_V \int_{-\infty}^{t} f(x, t-s) \, ds \, \pi(dx) \\
		&= \kappa_{L}'(0) \int_V \int_{0}^{\infty} f(x,v) \, dv \, \pi(dx) \\
		&= \kappa_{L}'(0) \int_V f_1(x) \, \pi(dx).
	\end{align*}
	Hence,
	\begin{align*}
		\E(X(t))=-i\kappa_{X(t)}'(0)=\E L \int_V f_1(x) \, \pi(dx).
	\end{align*}
	For $m=2$, it follows that
	\begin{equation*}
		\frac{\partial^2 \kappa_{\left(X(t_1), X(t_2)\right)}}{\partial \zeta_1 \partial \zeta_2}(0,0) = \kappa_L''(0) \int_V \int_{-\infty}^{t_1}  f(x,t_1-s) f(x, t_2-s) \, ds \, \pi(dx).
	\end{equation*}
	Thus, the autocovariance function is given by
	\begin{align*}
		\Cov(X(t_1),X(t_2)) &= - \frac{\partial^2 \kappa_{\left(X(t_1), X(t_2)\right)}}{\partial \zeta_1 \partial \zeta_2}(0,0) \\
		&= \Var(L) \int_V \int_{-\infty}^{t_1} f(x,t_1-s) f(x, t_2-s) \, ds \, \pi(dx).
	\end{align*}
	Taking $t_1 = 0$ and $t_2 = h \geq 0$, we obtain
	\begin{align*}
		\Cov(X(0),X(h)) &= \Var(L) \int_V \int_{-\infty}^0 f(x,-s) f(x,h-s) \, ds \, \pi(dx) \\
		&= \Var(L) \int_V \int_0^{\infty} f(x,v) f(x,v+h) \, dv \, \pi(dx).
	\end{align*}
	In particular,
	\begin{equation*}
		\Var(X(t))=\Var(L) \int_V \int_{0}^{\infty} f^2(x,v) \, dv \, \pi(dx).
	\end{equation*}
\end{proof}

\begin{lemma}\label{lemma:moments:X*}
	Let $r > 0$ and suppose that the conditions of Lemma \ref{lemma:moments:X} hold. If $0<r<1$, assume additionally that $F_1\in L^r(\pi\times\Leb)$. Then $\E |X^*(t)|^r < \infty$ for every $t \geq 0$.
	
	In particular, if the conditions of Lemma \ref{lemma:moments:X} hold with $r=2$, then $X^*$ is square integrable and
	\begin{align}
		\E(X^*(t)) &= t \, \E L \int_V f_1(x) \, \pi(dx), \notag \\
		\Var(X^*(t)) &= \Var(L) \int_V \int_{-\infty}^t F_t(x,s)^2 \, ds \, \pi(dx). \label{eq:var:X*}
	\end{align}
	Under the same conditions, for $0 \leq t_1 \leq t_2$,
	\begin{equation*}
		\Cov(X^*(t_1),X^*(t_2)) = \Var(L) \int_V \int_{-\infty}^{t_1} F_{t_1}(x,s) F_{t_2}(x,s) \, ds \, \pi(dx).
	\end{equation*}
\end{lemma}

\begin{proof}
	The case $t=0$ is trivial, since $X^*(0)=0$. Hence, let $t>0$ and recall that
	\begin{equation*}
		X^*(t)=\int_{V \times \R} F_t(x,s) \, \Lambda(dx,ds).
	\end{equation*}
	Since $X^*(t)=\int_0^t X(u)\,du$, Jensen's inequality, Tonelli's theorem and stationarity give the following bound for $r \geq 1$
	\begin{equation*}
		\E|X^*(t)|^r \leq t^{r-1} \int_0^t \E |X(u)|^r \, du = t^r\,\E |X(0)|^r,
	\end{equation*}
	which is finite by Lemma \ref{lemma:moments:X}.
	
	If $0<r<1$, let $n=\lceil t \rceil$. Since $f \geq 0$ and $t \leq n$, we obtain
	\begin{align*}
		F_t(x,s) &\leq \sum_{j=0}^{n-1} \int_j^{j+1}f(x,u-s) \, du \\
		& = \sum_{j=0}^{n-1} \int_0^1 f(x,v-(s-j)) \,dv \\
		& = \sum_{j=0}^{n-1} F_1(x,s-j).
	\end{align*}
	By subadditivity of the map $a\mapsto a^r$ on $[0,\infty)$,
	\begin{align*}
		\int_V\int_{\R}F_t(x,s)^r\,ds\,\pi(dx) &\leq\sum_{j=0}^{n-1}\int_V\int_{\R}F_1(x,s-j)^r\,ds\,\pi(dx)\\
		&=n\int_V\int_{\R}F_1(x,s)^r\,ds\,\pi(dx)<\infty.
	\end{align*}
	Moreover, Jensen's inequality and Tonelli's theorem yield
	\begin{equation*}
		\int_V \int_{\R} F_t(x,s)^2 \, ds \,\pi(dx) \leq t^2 \int_V \int_0^{\infty} f(x,u)^2 \,du \,\pi(dx) < \infty.
	\end{equation*}
	Thus, $F_t \in L^r(\pi\times\Leb) \cap L^2(\pi\times\Leb)$. Applying the same argument as in the proof of Lemma~\ref{lemma:moments:X} to $F_t$, we obtain $\E |X^*(t)|^r < \infty$.
	
	Assume now that the conditions of Lemma~\ref{lemma:moments:X} hold with $r = 2$. By Tonelli's theorem and causality,
	\begin{equation*}
		\int_{-\infty}^t F_t(x,s)\,ds = \int_0^t \int_{-\infty}^u f(x,u-s)\,ds\,du=t f_1(x).
	\end{equation*}
	Since $f_1 \in L^1(\pi)$ and the preceding $L^2$ bound also applies here, we have $F_t \in L^1(\pi \times \Leb) \cap L^2(\pi \times \Leb)$. Following the same steps as in the proof of Lemma~\ref{lemma:moments:X}, we obtain, for $0 \leq t_1 \leq \cdots \leq t_m$,
	\begin{align*}
		\kappa_{\left(X^*(t_1), \dots, X^*(t_m)\right)}(\zeta_1, \dots, \zeta_m) &= \int_V \int_{\R} \kappa_{L} \left( \sum_{j=1}^m \zeta_j F_{t_j}(x,s) \right) \, ds \, \pi(dx), \\
		\kappa_{X^*(t)}'(0) &= \kappa_{L}'(0) \int_V \int_{-\infty}^{t} F_{t}(x,s) \, ds \, \pi(dx), \\
		\frac{\partial^2 \kappa_{\left(X^*(t_1), X^*(t_2)\right)}}{\partial \zeta_1 \partial \zeta_2}(0,0) &= \kappa_L''(0) \int_V \int_{-\infty}^{t_1}  F_{t_1}(x,s) F_{t_2}(x,s) \, ds \, \pi(dx).
	\end{align*}
	The expectation, variance, and covariance follow directly from the preceding equalities together with
	\begin{align*}
		\E(X^*(t)) &= -i\kappa_{X^*(t)}'(0), \\
		\Cov(X^*(t_1),X^*(t_2)) &= - \frac{\partial^2 \kappa_{\left(X^*(t_1), X^*(t_2)\right)}}{\partial \zeta_1 \partial \zeta_2}(0,0).
	\end{align*}
	Taking $t_1=t_2=t$ gives the variance formula.
\end{proof}

The next lemma collects the consequences of Assumption~\Afour{} used in the proofs.

\begin{lemma}\label{lemma:pitilde}
	Suppose that Assumption~\Afour{} holds.
	\begin{enumerate}[(i)]
		\item As $r\to\infty$,
		\begin{equation}\label{assum-vague}
			\frac{\widetilde{\pi}(r\cdot)}{r^{-1-\alpha}\ell(r)} \overset{v}{\to} \nu,
		\end{equation}
		where $\nu$ is the measure on $(0,\infty)$ given by $\nu(dy)=(1+\alpha)y^{-2-\alpha}\,dy$.
		\item Let $\pi_\delta=\pi\circ\omega_\delta^{-1}$ be the image measure of $\pi$ under the mapping $x\mapsto\omega_\delta(x)$. As $r\to\infty$,
		\begin{equation}\label{eq:omega:vague}
			\frac{\pi_\delta(r\cdot)}
			{r^{-1-\alpha_\delta}\ell(r^{1+\delta})}
			\overset{v}{\to} \nu_\delta,
		\end{equation}
		where $\nu_\delta$ is given by \eqref{eq:nuomega}.
		\item It holds that
		\begin{equation}\label{eq:f1-moments-alpha}
			\int_V f_1(x)^q \,\pi(dx)<\infty,
			\quad 1\leq q<1+\alpha,
		\end{equation}
		and, for $u\geq0$ and $v\geq1$ with $v+u/(1+\delta)<1+\alpha$,
		\begin{equation}\label{eq:omega:moments}
			\int_V \omega_\delta(x)^u f_1(x)^v \,\pi(dx)
			= \int_V f_1(x)^{v+u/(1+\delta)} \,\pi(dx)<\infty.
		\end{equation}
	\end{enumerate}
\end{lemma}

\begin{proof}
	\textup{(i)}\enspace By the theory of regularly varying measures \cite[Section 6.1.4]{resnick2007heavy}, Assumption \Afour{} is equivalent to the vague convergence \eqref{assum-vague}, where $\nu$ is a Radon measure on $\R \setminus\{0\}$ satisfying $\nu(cB) = c^{-1-\alpha} \nu(B)$, $c>0$. Since $\widetilde{\pi}$ is concentrated on $[0,\infty)$, the measure $\nu$ is concentrated on $(0,\infty)$, and $\nu((r,\infty))=r^{-1-\alpha}$, that is, $\nu(dy)=(1+\alpha)y^{-2-\alpha}\,dy$.
	
	\textup{(ii)}\enspace By \eqref{eq:omega:tail}, $\pi_\delta((r,\infty))=\pi(\{\omega_\delta>r\})\sim\ell(r^{1+\delta})r^{-1-\alpha_\delta}$, and the function $r\mapsto\ell(r^{1+\delta})$ is slowly varying. The claim follows as in (i).
	
	\textup{(iii)}\enspace For $q \geq 1$, Tonelli's theorem gives
	\begin{equation*}
		\int_V f_1(x)^q \,\pi(dx)
		= q\int_0^\infty r^{q-1}\widetilde{\pi}((r,\infty))\,dr.
	\end{equation*}
	For $q=1$ this is finite since $f_1\in L^1(\pi)$. For $q>1$, the integral over $(0,1)$ is finite since $\widetilde{\pi}((r,\infty))\leq r^{-1}\int_V f_1\,d\pi$. By \eqref{eq:pi_tilde:regvar}, the integrand is regularly varying at infinity with index $q-2-\alpha$, so the integral over $(1,\infty)$ is finite whenever $q<1+\alpha$. This proves \eqref{eq:f1-moments-alpha}, and \eqref{eq:omega:moments} follows since $\omega_\delta(x)=f_1(x)^{1/(1+\delta)}$.
\end{proof}

\subsection{Convergence of the rescaled kernels}\label{subsec:kernels}

This subsection contains two deterministic lemmas on the kernel $f$ and the measure $\pi$, together with a first application, Proposition~\ref{prop:int-variance}. The lemmas are used both for the small-jump component and for the Gaussian component. Recall that $G_t$ is given by \eqref{eq:Gt:def}. Lemma~\ref{lemma:psi:Gt} gives the regularity of the function $\psi$ from Assumption~\Athree{} and the integrability of the kernel $y^\delta G_t(y,w)$, which defines the process $Z_{\alpha,\beta}$ in Proposition~\ref{prop:Zbeta}. Lemma~\ref{lemma:bothcases} gives the convergence of the rescaled integrals of the kernels $F_t$. It is applied with $\beta\in(1+\alpha,2)$ to identify the limit of the small-jump component, and with $\beta=2$ to obtain the asymptotic behavior of the variance.

\begin{lemma}\label{lemma:psi:Gt}
	Let $\beta\in(1,2]$.
	\begin{enumerate}[(i)]
		\item If Assumptions~\Atwo{} and \Athree{} hold, then the function $\psi$ from Assumption \Athree{} is locally absolutely continuous on $\R$ and satisfies \eqref{eq:psi-derivative}.
		\item Let $\alpha>0$ and $\delta\geq0$. If $1+\alpha<\beta$, $\delta\beta<\alpha_\delta$ and $\psi$ is locally absolutely continuous on $\R$ and satisfies \eqref{eq:psi-derivative}, then
		\begin{equation*}
			\int_0^{\infty} \int_{\R} y^{\delta\beta} G_t(y,w)^\beta\,dw\,\nu_\delta(dy) < \infty, \quad t\geq0.
		\end{equation*}
	\end{enumerate}
\end{lemma}

\begin{proof}
	\textup{(i)}\enspace By Assumption~\Atwo{} and the substitution $u=\omega_\delta(x)v$, for $\pi$-almost every $x$,
	\begin{equation}\label{eq:X2beta:kernel-bound}
		\int_0^\infty \left(\frac{f(x,\omega_\delta(x)v)}{\mathcal A_\delta(x)}\right)^{\beta}\,dv = \frac{1}{\mathcal A_\delta(x)^\beta\,\omega_\delta(x)}\int_0^\infty f(x,u)^\beta\,du\leq c_\beta .
	\end{equation}
	By \eqref{eq:psix:def} and $f_1(x)=\omega_\delta(x)\mathcal A_\delta(x)$, we have $-\psi_x'(v)=f(x,\omega_\delta(x)v)/\mathcal A_\delta(x)$ for almost every $v>0$.
	
	We first show that the function $\psi$ in Assumption \Athree{} admits the representation
	\begin{equation*}
		\psi(v) = 1-\int_0^v\phi(u)\,du,\quad v\geq0,
	\end{equation*}
	for some $\phi\in L^\beta(0,\infty)$ satisfying
	\begin{equation*}
		\int_0^\infty|\phi(v)|^\beta\,dv\leq c_\beta.
	\end{equation*}
	This representation will imply that $\psi$ is locally absolutely continuous on $[0,\infty)$, with $\psi'=-\phi$ almost everywhere, and satisfies the required derivative bound. Since $\psi(v)=1$ for $v<0$, local absolute continuity will also hold on $\R$.
	
	For all sufficiently large $r$, we have $0<\pi(\{\omega_\delta>r\})<\infty$. For such $r$, define
	\begin{equation*}
		\phi_r(v) \coloneqq \frac1{\pi(\{\omega_\delta>r\})} \int_{\{\omega_\delta>r\}}\frac{f(x,\omega_\delta(x)v)}{\mathcal A_\delta(x)}\,\pi(dx), \quad v>0.
	\end{equation*}
	Since $\1(\omega_\delta(x)>r)\pi(dx)/\pi(\{\omega_\delta>r\})$ is a probability measure, Jensen's inequality gives
	\begin{equation*}
		\phi_r(v)^\beta \leq \frac{1}{\pi(\{\omega_\delta>r\})} \int_{\{\omega_\delta>r\}}\left(\frac{f(x,\omega_\delta(x)v)}{\mathcal A_\delta(x)}\right)^{\beta}\,\pi(dx).
	\end{equation*}
	Integrating, applying Tonelli's theorem and \eqref{eq:X2beta:kernel-bound}, we obtain
	\begin{equation*}
		\int_0^\infty\phi_r(v)^\beta\,dv \leq\frac1{\pi(\{\omega_\delta>r\})} \int_{\{\omega_\delta>r\}}\int_0^\infty
		\left(\frac{f(x,\omega_\delta(x)v)}{\mathcal A_\delta(x)}\right)^{\beta}\,dv\,\pi(dx)\leq c_\beta .
	\end{equation*}
	
	Thus, $\{\phi_r\}$ is bounded in $L^\beta(0,\infty)$. Since $\beta>1$, $\{\phi_r\}$ has a weakly convergent subsequence, hence there exist $r_n\to\infty$ and $\phi\in L^\beta(0,\infty)$ such that $\{\phi_{r_n}\}$ converges weakly in $L^\beta(0,\infty)$ to $\phi$. By the weak lower semicontinuity of the norm in $L^\beta(0,\infty)$ we have
	\begin{equation*}
		\int_0^\infty|\phi(v)|^\beta\,dv \leq \liminf_{n\to\infty}\int_0^\infty\phi_{r_n}(v)^\beta\,dv \leq c_\beta.
	\end{equation*}
	It remains to show that this $\phi$ satisfies $\psi(v)=1-\int_0^v\phi(u)\,du$.
	
	We now relate the integrals of $\phi_r$ to the function $\psi$ in Assumption \Athree{}. By Tonelli's theorem and the substitution $s=\omega_\delta(x)u$, for every $v\geq0$,
	\begin{align*}
		1-\int_0^v\phi_r(u)\,du &=1-\frac1{\pi(\{\omega_\delta>r\})} \int_{\{\omega_\delta>r\}}\frac{1}{\mathcal A_\delta(x)}\int_0^v f(x,\omega_\delta(x)u)\,du\,\pi(dx)\\
		&=1-\frac1{\pi(\{\omega_\delta>r\})} \int_{\{\omega_\delta>r\}}\frac1{f_1(x)} \int_0^{v\omega_\delta(x)}f(x,s)\,ds\,\pi(dx)\\
		&=1-\frac1{\pi(\{\omega_\delta>r\})} \int_{\{\omega_\delta>r\}} \frac{f_1(x)-f_2(x,v\omega_\delta(x))}{f_1(x)}\,\pi(dx)\\
		&=\frac1{\pi(\{\omega_\delta>r\})} \int_{\{\omega_\delta>r\}}\psi_x(v)\,\pi(dx).
	\end{align*}
	Moreover, for every $a>0$, we have by Assumption \Athree{} that
	\begin{equation}\label{eq:int-lemma-limit1}
		\begin{aligned}
			\int_0^a\left|1-\int_0^v\phi_r(u)\,du-\psi(v)\right|\,dv &= \int_0^a\left| \frac1{\pi(\{\omega_\delta>r\})} \int_{\{\omega_\delta>r\}}(\psi_x(v)-\psi(v))\,\pi(dx) \right|\,dv\\
			&\leq \frac1{\pi(\{\omega_\delta>r\})} \int_{\{\omega_\delta>r\}}\int_0^a |\psi_x(v)-\psi(v)|\,dv\,\pi(dx) \to 0
		\end{aligned}
	\end{equation}
	as $r\to\infty$. Weak convergence of $\phi_{r_n}$ to $\phi$ gives
	\begin{equation*}
		\int_0^v\phi_{r_n}(u)\,du \to \int_0^v\phi(u)\,du.
	\end{equation*}
	Combining this with the preceding estimate, Fatou's lemma and \eqref{eq:int-lemma-limit1} yield, for every $a>0$,
	\begin{align*}
		\int_0^a\left|1-\int_0^v\phi(u)\,du-\psi(v)\right|\,dv &= \int_0^a\lim_{n\to\infty} \left|1-\int_0^v\phi_{r_n}(u)\,du-\psi(v)\right|\,dv\\
		&\leq \liminf_{n\to\infty}\int_0^a \left|1-\int_0^v\phi_{r_n}(u)\,du-\psi(v)\right|\,dv = 0.
	\end{align*}
	Therefore,
	\begin{equation*}
		\psi(v)=1-\int_0^v\phi(u)\,du
	\end{equation*}
	for almost every $v>0$.
	Since $\phi\in L^\beta(0,\infty)$, it is integrable on every bounded interval. Thus, the right-hand side is locally absolutely continuous and, in particular, continuous. By using monotonicity and continuity, we can approximate any $v>0$ from below and above by points where the equality holds, showing that equality also holds for every $v>0$. The representation also holds at $v=0$ since $\psi(0)=1$. Consequently, $\psi$ is locally absolutely continuous on $[0,\infty)$, with $\psi'=-\phi$ almost everywhere. Since $\psi(v)=1$ for $v<0$, it is locally absolutely continuous on $\R$. Finally,
	\begin{equation*}
		\int_0^\infty|\psi'(v)|^\beta\,dv = \int_0^\infty|\phi(v)|^\beta\,dv \leq c_\beta.
	\end{equation*}
	
	\textup{(ii)}\enspace Since $\psi$ is nonincreasing, takes values in $[0,1]$ and satisfies $\psi(0)=1$, we have $\psi(v)=1$ for $v\leq0$. Put $\phi=-\psi'$ almost everywhere on $\R$. Then $\phi\geq0$ and $\phi=0$ almost everywhere on $(-\infty,0)$. Local absolute continuity and the boundary values of $\psi$ imply that
	\begin{equation*}
		\int_\R\phi(u)\,du=1,\quad \psi(v)=\int_v^\infty\phi(u)\,du,\quad v\in\R.
	\end{equation*}
	Moreover, \eqref{eq:psi-derivative} gives
	\begin{equation*}
		\int_\R\phi(u)^\beta\,du = \int_0^\infty|\psi'(u)|^\beta\,du<\infty.
	\end{equation*}
	Consequently, \eqref{eq:Gt:def} can be written as
	\begin{equation}\label{eq:G:phi}
		G_t(y,w) = y\int_{-w/y}^{(t-w)/y}\phi(u)\,du = \int_0^t\phi\left(\frac{v-w}{y}\right)\,dv.
	\end{equation}
	In particular, $0\leq G_t(y,w)\leq y$.
	
	We first verify that $y^{\delta}G_t\in L^\beta(\nu_\delta\times\Leb)$. Since $G_0\equiv0$, it suffices to consider $t>0$. By Tonelli's theorem
	and a change of variables,
	\begin{align*}
		\int_\R G_t(y,w)\,dw &=\int_0^t\int_\R\phi\left(\frac{v-w}{y}\right)\,dw\,dv = y\int_0^t\int_\R\phi(u)\,du\,dv = ty.
	\end{align*}
	Using $G_t\leq y$, we obtain
	\begin{equation*}
		\int_\R G_t(y,w)^\beta\,dw
		\leq y^{\beta-1}\int_\R G_t(y,w)\,dw
		=ty^\beta.
	\end{equation*}
	On the other hand, Jensen's inequality applied to \eqref{eq:G:phi} gives
	\begin{align*}
		\int_\R G_t(y,w)^\beta\,dw &\leq t^{\beta-1}\int_0^t\int_\R \phi\left(\frac{v-w}{y}\right)^\beta\,dw\,dv\\
		&=t^\beta y\int_\R\phi(u)^\beta\,du\\
		&=t^\beta y\int_0^\infty|\psi'(u)|^\beta\,du.
	\end{align*}
	Applying the first bound for $0<y\leq1$ and the second for $y>1$,
	we conclude that
	\begin{align*}
		&\int_0^\infty\int_\R y^{\delta\beta}G_t(y,w)^\beta\,dw\,\nu_\delta(dy)\notag \\
		&\quad \leq(1+\alpha_\delta)\,t\int_0^1y^{(1+\delta)\beta-2-\alpha_\delta}\,dy + (1+\alpha_\delta)\,t^\beta
		\left(\int_0^\infty|\psi'(u)|^\beta\,du\right) \int_1^\infty y^{\delta\beta-1-\alpha_\delta}\,dy\notag\\
		&\quad =(1+\alpha_\delta)\left(\frac{t}{(1+\delta)(\beta-1-\alpha)} + \frac{t^\beta}{\alpha_\delta-\delta\beta}\int_0^\infty|\psi'(u)|^\beta\,du \right)<\infty,
	\end{align*}
	because $(1+\delta)\beta-1-\alpha_\delta=(1+\delta)(\beta-1-\alpha)>0$ and $\alpha_\delta-\delta\beta>0$.
\end{proof}

\begin{lemma}\label{lemma:bothcases}
	Suppose that Assumptions~\Atwo{}, \Athree{} and~\Afour{} hold with $\alpha\in(0,1)$ and $\beta\in(1+\alpha,2]$ satisfying $\delta\beta<\alpha_\delta$. Let $\Psi_T:\R\to\mathbb{C}$, $T>0$, and $\kappa:\R\to\mathbb{C}$ be functions such that each $\Psi_T$ is Borel measurable,
	\begin{align}
		|\Psi_T(u)| &\leq c|u|^{\beta}, \quad u \in \R, \ T>0, \label{eq:key:bound}\\
		\sup_{|u|\leq K} \left| \Psi_T(u) - \kappa(u) \right| &\to 0 \quad \text{ as } T\to\infty, \text{ for every } K>0, \label{eq:key:unif}
	\end{align}
	and $\kappa$ is Lipschitz continuous on bounded intervals. Let $0 \leq t_1<\cdots<t_m$ and $\zeta_1,\dots,\zeta_m \in \R$, and put
	\begin{equation}\label{e:proof:vT}
		v_T(x,w) := \frac{1}{T^{1+\delta}} \sum_{j=1}^m \zeta_j F_{Tt_j}(x,Tw), \quad H(y,w):=\sum_{j=1}^m\zeta_j\, y^{\delta}G_{t_j}(y,w),
	\end{equation}
	where $G_t$ is defined in \eqref{eq:Gt:def} using the function $\psi$ from Assumption \Athree{}. Then
	\begin{equation}\label{eq:key:limit}
		\frac{T^{1+\alpha_\delta}}{\ell(T^{1+\delta})} \int_V \int_{\R} \Psi_T(v_T(x,w))\, dw \, \pi(dx) \to \int_0^\infty\int_{\R} \kappa(H(y,w))\,dw \,\nu_\delta(dy), \quad \text{ as } T\to\infty,
	\end{equation}
	and the right-hand side is finite.
\end{lemma}

\begin{proof}
	By Lemma~\ref{lemma:psi:Gt}(i), $\psi$ is locally absolutely continuous on $\R$. By Lemma~\ref{lemma:psi:Gt}(ii), $y^\delta G_t(y,w)$ belongs to $L^\beta(\nu_\delta\times\Leb)$ for every $t\geq0$.
	Put
	\begin{equation*}
		C_T := \frac{T^{1+\alpha_\delta}}{\ell(T^{1+\delta})} \int_V \int_{\R} \Psi_T(v_T(x,w))\, dw \, \pi(dx).
	\end{equation*}
	Throughout the proof we write $y_x:=\omega_\delta(x)/T$, so that $f_1(x)/T^{1+\delta}=y_x^{1+\delta}$, and we use $T^{1+\alpha_\delta}=(T^{1+\delta})^{1+\alpha}$.
	For fixed $x$, the change of variables $u=Tv$ gives
	\begin{equation*}
		\frac{F_{Tt_j}(x,Tw)}{T^{1+\delta}} = T^{-\delta} \int_0^{t_j}f(x,T(v-w))\,dv.
	\end{equation*}
	Since $f$ is nonnegative and causal,
	\begin{equation*}
		0\leq\frac{F_{Tt_j}(x,Tw)}{T^{1+\delta}} \leq \frac{1}{T^{1+\delta}} \int_{\R}f(x,s)\,ds = \frac{f_1(x)}{T^{1+\delta}},
	\end{equation*}
	and hence
	\begin{equation*}
		\sup_{w\in\R}\frac{F_{Tt_j}(x,Tw)}{T^{1+\delta}}\longrightarrow0,
		\quad T\to\infty.
	\end{equation*}
	However, this convergence at fixed $x$ does not determine the limit of $C_T$, since the integral is multiplied by the growing factor $T^{1+\alpha_\delta}/\ell(T^{1+\delta})$.

	\medskip
	
	Fix $0<\varepsilon<1<M<\infty$ and $R>t_m$. By causality, $v_T(x,w)=0$ for $w>t_m$, and \eqref{eq:Gt:def} gives $H(y,w)=0$ there. By \eqref{eq:key:bound} and \eqref{eq:key:unif}, $\Psi_T(0)=\kappa(0)=0$. We partition $V\times(-\infty,t_m]$ into
	\begin{align*}
		D_{0,T}&:=\{x:\varepsilon\leq \omega_\delta(x)/T\leq M\}\times[-R,t_m],\\
		D_{1,T}&:=\{x:\omega_\delta(x)/T<\varepsilon\}\times(-\infty,t_m],\\
		D_{2,T}&:=\{x:\omega_\delta(x)/T>M\}\times(-\infty,t_m],\\
		D_{3,T}&:=\{x:\varepsilon\leq \omega_\delta(x)/T\leq M\}\times(-\infty,-R).
	\end{align*}
	The first region gives the limiting contribution. The remaining regions correspond to small values of $\omega_\delta(x)/T$, large values of $\omega_\delta(x)/T$, and the distant past, respectively. For a measurable set $D\subseteq V\times\R$, put
	\begin{equation*}
		I_T(D):=\frac{T^{1+\alpha_\delta}}{\ell(T^{1+\delta})}
		\int_D\Psi_T(v_T(x,w))\,dw\,\pi(dx)
	\end{equation*}
	and
	\begin{equation*}
		J_T(D):=\frac{T^{1+\alpha_\delta}}{\ell(T^{1+\delta})}
		\int_D|\Psi_T(v_T(x,w))|\,dw\,\pi(dx).
	\end{equation*}
	Then $|I_T(D)|\leq J_T(D)$ and
	\begin{equation*}
		C_T=\sum_{k=0}^3 I_T(D_{k,T}).
	\end{equation*}
	Recall $H$ from \eqref{e:proof:vT}. Since $\psi$ is nonincreasing and takes values in $[0,1]$, we have $0\leq G_t(y,w)\leq y$ and hence $0\leq y^\delta G_t(y,w)\leq y^{1+\delta}$. We shall prove that, for fixed $\varepsilon$, $M$, and $R$,
	\begin{equation}\label{eq:D0:limit}
		I_T(D_{0,T}) \to \int_\varepsilon^M\int_{-R}^{t_m} \kappa(H(y,w))\, dw\,\nu_\delta(dy), \quad \text{ as } T\to\infty,
	\end{equation}
	and that
	\begin{align}
		\lim_{\varepsilon\downarrow 0}\limsup_{T\to\infty} J_T(D_{1,T})&=0,\label{eq:D1:small}\\
		\lim_{M\to\infty}\limsup_{T\to\infty} J_T(D_{2,T})&=0,\label{eq:D2:small}\\
		\lim_{R\to\infty}\limsup_{T\to\infty} J_T(D_{3,T})&=0,\label{eq:D3:small}
	\end{align}
	where $\varepsilon$ and $M$ are fixed in \eqref{eq:D3:small}. Together with
	\begin{equation*}
		\int_0^\infty\int_{\R}|H(y,w)|^\beta \, dw\, \nu_\delta(dy)<\infty,
	\end{equation*}
	these estimates imply the desired convergence. Indeed, by \eqref{eq:key:bound} and \eqref{eq:key:unif}, $|\kappa(u)|\leq c|u|^\beta$ for all $u\in\R$, so $|\kappa(H)|\leq c|H|^\beta$ and dominated convergence applies to the truncated limiting integrals. Letting first $T\to\infty$, then $R\to\infty$ for fixed $\varepsilon$ and $M$, and finally $\varepsilon\downarrow0$ and $M\to\infty$, we obtain
	\begin{equation*}
		C_T \to \int_0^\infty\int_{\R} \kappa(H(y,w))\,dw\, \nu_\delta(dy).
	\end{equation*}
	
	\medskip
	
	We start with the main part \eqref{eq:D0:limit}. Recall $\psi_x$ from \eqref{eq:psix:def}. Split $I_T(D_{0,T})$ as $I_T(D_{0,T}) = I^{(1)} + I^{(2)}$, where
	\begin{align*}
		I^{(1)} &= \frac{T^{1+\alpha_\delta}}{\ell(T^{1+\delta})} \int_{\{\varepsilon T\leq \omega_\delta\leq MT\}}\int_{-R}^{t_m} \kappa \left(H\left(y_x,w\right)\right) \,dw\,\pi(dx)\\
		I^{(2)} &= \frac{T^{1+\alpha_\delta}}{\ell(T^{1+\delta})} \int_{\{\varepsilon T\leq \omega_\delta\leq MT\}}\int_{-R}^{t_m} \left(\Psi_T(v_T(x,w)) -\kappa \left(H\left(y_x,w\right)\right) \right)\,dw\,\pi(dx).
	\end{align*}
	
	We first show that $|I^{(2)}|\to 0$. The definition of $F_t$ gives for every $j=1,\dots,m$,
	\begin{equation}\label{eq:F}
		\begin{aligned}
			\frac{1}{T^{1+\delta}} F_{Tt_j}(x,Tw) &=
			\begin{cases}
				\frac{f_1(x)}{T^{1+\delta}} \left(\psi_x \left(\frac{-w}{y_x}\right) -\psi_x \left(\frac{t_j-w}{y_x}\right)\right), & w \leq 0,\\
				\frac{f_1(x)}{T^{1+\delta}} \left(1-\psi_x \left(\frac{t_j-w}{y_x}\right)\right), & 0 < w \leq t_j,\\
				0, & w > t_j.
			\end{cases}\\
			&=y_x^{1+\delta}\left( \psi_x\left(\frac{-w}{y_x}\right) - \psi_x\left(\frac{t_j-w}{y_x}\right)\right),
		\end{aligned}
	\end{equation}
	while, by \eqref{eq:Gt:def},
	\begin{equation*}
		y_x^{\delta}G_{t_j}(y_x,w) = y_x^{1+\delta}\left( \psi\left(\frac{-w}{y_x}\right) - \psi\left(\frac{t_j-w}{y_x}\right)\right).
	\end{equation*}
	For $\varepsilon \leq y_x \leq M$, changes of variables yield
	\begin{align*}
		&\int_{-R}^{t_m} \left|\frac{F_{Tt_j}(x,Tw)}{T^{1+\delta}} - y_x^{\delta}G_{t_j}\left(y_x,w\right)\right|\,dw\\
		&\quad\leq y_x^{1+\delta}\int_{-R}^{t_m} \left|\psi_x\left(\frac{-w}{y_x}\right)-\psi\left(\frac{-w}{y_x}\right)\right|\,dw
		+ y_x^{1+\delta}\int_{-R}^{t_m} \left|\psi_x\left(\frac{t_j-w}{y_x}\right) - \psi\left(\frac{t_j-w}{y_x}\right)\right|\,dw\\
		&\quad= y_x^{2+\delta} \int_0^{R/y_x}|\psi_x(v)-\psi(v)|\,dv
		+ y_x^{2+\delta} \int_0^{(R+t_j)/y_x}|\psi_x(v)-\psi(v)|\,dv\\
		&\quad\leq 2M^{2+\delta}\int_0^{(R+t_m)/\varepsilon} |\psi_x(v)-\psi(v)|\,dv,
	\end{align*}
	where we used that $\psi_x$ and $\psi$ agree on $(-\infty,0)$. Consequently,
	\begin{equation*}
		\int_{-R}^{t_m} \left|v_T(x,w)-H\left(y_x, w\right)\right|\,dw \leq 2M^{2+\delta}\left(\sum_{j=1}^m|\zeta_j|\right)
		\int_0^{(R+t_m)/\varepsilon} |\psi_x(v)-\psi(v)|\,dv.
	\end{equation*}
	
	Put $a=(R+t_m)/\varepsilon$. Since $\{\varepsilon T\leq \omega_\delta\leq MT\}\subseteq\{\omega_\delta>\varepsilon T/2\}$,
	\begin{align*}
		&\frac{T^{1+\alpha_\delta}}{\ell(T^{1+\delta})} \int_{\{\varepsilon T\leq \omega_\delta\leq MT\}}\int_0^a |\psi_x(v)-\psi(v)|\,dv\,\pi(dx)\\
		&\quad\leq \frac{T^{1+\alpha_\delta}}{\ell(T^{1+\delta})} \pi(\{\omega_\delta>\varepsilon T/2\}) \frac{\displaystyle
			\int_{\{\omega_\delta>\varepsilon T/2\}}\int_0^a |\psi_x(v)-\psi(v)|\,dv\,\pi(dx)} {\pi(\{\omega_\delta>\varepsilon T/2\})}
		\to 0.
	\end{align*}
	Indeed, \eqref{eq:omega:tail} gives
	\begin{equation*}
		\frac{T^{1+\alpha_\delta}}{\ell(T^{1+\delta})} \pi(\{\omega_\delta>\varepsilon T/2\}) \longrightarrow(\varepsilon/2)^{-1-\alpha_\delta},
	\end{equation*}
	while the second factor tends to zero by Assumption \Athree{}. Therefore,
	\begin{equation}\label{eq:D0:kernel-error}
		\frac{T^{1+\alpha_\delta}}{\ell(T^{1+\delta})} \int_{\{\varepsilon T\leq \omega_\delta\leq MT\}}\int_{-R}^{t_m} \left|v_T(x,w)-H\left(y_x,w\right)\right| \,dw\,\pi(dx)\to 0.
	\end{equation}
	
	Let $K:=M^{1+\delta}\sum_{j=1}^m|\zeta_j|$. By \eqref{eq:F} and $0\leq y^\delta G_t(y,w)\leq y^{1+\delta}$, both $v_T(x,w)$ and $H(y_x,w)$ are bounded in absolute value by $K$ on $D_{0,T}$. By assumption, $\kappa$ is Lipschitz continuous on bounded intervals, so that
	\begin{equation*}
		|\kappa(u) - \kappa(v)| \leq c_K|u-v|, \quad |u|,|v|\leq K.
	\end{equation*}
	By the triangle inequality,
	\begin{align*}
		&\left|\Psi_T(v_T(x,w)) - \kappa \left(H\left( y_x, w\right)\right)\right|\\
		&\quad\leq \left|\Psi_T(v_T(x,w)) - \kappa(v_T(x,w))\right| + \left|\kappa(v_T(x,w)) - \kappa \left(H\left(y_x, w\right)\right)\right|\\
		&\quad\leq \sup_{|u|\leq K} \left|\Psi_T(u)-\kappa(u)\right| + c_K\left|v_T(x,w)-H\left(y_x,w\right)\right|,
	\end{align*}
	where $c_K$ is independent of $T$, $x$, and $w$. For the first term, integration yields
	\begin{align*}
		&\frac{T^{1+\alpha_\delta}}{\ell(T^{1+\delta})} \int_{\{\varepsilon T\leq \omega_\delta\leq MT\}}\int_{-R}^{t_m} \left|\Psi_T(v_T(x,w)) - \kappa(v_T(x,w))\right| \,dw\,\pi(dx)\\
		&\quad\leq (R+t_m)\frac{T^{1+\alpha_\delta}}{\ell(T^{1+\delta})} \pi\{\varepsilon T\leq \omega_\delta\leq MT\} \sup_{|u|\leq K} \left|\Psi_T(u)-\kappa(u)\right| \to 0,
	\end{align*}
	which follows by \eqref{eq:key:unif} and \eqref{eq:omega:vague} from
	\begin{equation}\label{eq:D0:mass}
		\frac{T^{1+\alpha_\delta}}{\ell(T^{1+\delta})} \pi\{\varepsilon T\leq \omega_\delta\leq MT\} \to \nu_\delta([\varepsilon,M])<\infty,
	\end{equation}
	since $\nu_\delta$ has no atoms. Together with \eqref{eq:D0:kernel-error}, this implies that $|I^{(2)}|\to 0$.
	
	We now consider $I^{(1)}$. Using the image measure $\pi_\delta=\pi\circ \omega_\delta^{-1}$ and then rescaling $r=Ty$, we obtain
	\begin{align*}
		I^{(1)} &= \frac{T^{1+\alpha_\delta}}{\ell(T^{1+\delta})} \int_{\{\varepsilon T\leq \omega_\delta\leq MT\}}\int_{-R}^{t_m} \kappa \left(H\left(\omega_\delta(x)/T,w\right)\right) \,dw\,\pi(dx)\\
		&=\frac{T^{1+\alpha_\delta}}{\ell(T^{1+\delta})} \int_{[\varepsilon T,MT]}\int_{-R}^{t_m} \kappa \left(H\left(r/T,w\right)\right) \,dw\,\pi_\delta(dr)\\
		&=\frac{T^{1+\alpha_\delta}}{\ell(T^{1+\delta})} \int_{[\varepsilon,M]}\int_{-R}^{t_m} \kappa(H(y,w)) \,dw\,\pi_\delta(T\,dy).
	\end{align*}
	To apply the vague convergence from \eqref{eq:omega:vague}, we first show that
	\begin{equation*}
		y\mapsto\int_{-R}^{t_m} \kappa(H(y,w))\,dw
	\end{equation*}
	is continuous on $[\varepsilon,M]$. Let $y_n\to y$ with $y_n,y\in[\varepsilon,M]$. By Lemma~\ref{lemma:psi:Gt}(i), $\psi$ is continuous on $\R$. Therefore, for every $w\in\R$,
	\begin{equation*}
		G_{t_j}(y_n,w)\to G_{t_j}(y,w),\quad j=1,\dots,m, \quad H(y_n,w)\to H(y,w).
	\end{equation*}
	Moreover,
	\begin{equation*}
		|H(y_n,w)| \leq\sum_{j=1}^m|\zeta_j|\,y_n^{\delta}G_{t_j}(y_n,w) \leq M^{1+\delta}\sum_{j=1}^m|\zeta_j|=K.
	\end{equation*}
	The function $\kappa$ is continuous, being Lipschitz continuous on bounded intervals, and by \eqref{eq:key:bound} and \eqref{eq:key:unif} it satisfies $|\kappa(u)|\leq c|u|^\beta$, so that
	\begin{equation*}
		|\kappa(H(y_n,w))| \leq cK^\beta.
	\end{equation*}
	Since $[-R,t_m]$ has finite length, dominated convergence gives
	\begin{equation*}
		\int_{-R}^{t_m} \kappa(H(y_n,w))\,dw \to \int_{-R}^{t_m} \kappa(H(y,w))\,dw.
	\end{equation*}
	After extension by zero outside $[\varepsilon,M]$, this function is bounded and compactly supported in $(0,\infty)$, with possible discontinuities only at $\varepsilon$ and $M$. Since $\nu_\delta$ has no atoms at these points, \eqref{eq:omega:vague} yields
	\begin{equation*}
		I^{(1)}\to \int_\varepsilon^M\int_{-R}^{t_m} \kappa(H(y,w)) \,dw\,\nu_\delta(dy).
	\end{equation*}
	Together with $|I^{(2)}|\to0$, this proves \eqref{eq:D0:limit}.
	
	\medskip
	
	We next prove \eqref{eq:D1:small}. By Tonelli's theorem,
	\begin{equation*}
		\int_{\R}\frac{F_{Tt_j}(x,Tw)}{T^{1+\delta}}\,dw = T^{-\delta}\int_0^{t_j}\int_{\R} f(x,T(v-w))\,dw\, dv =\frac{t_jf_1(x)}{T^{1+\delta}}.
	\end{equation*}
	Since $0\leq F_{Tt_j}(x,Tw)/T^{1+\delta}\leq f_1(x)/T^{1+\delta}$ and $\beta>1$,
	\begin{equation*}
		\int_{\R}\left(\frac{F_{Tt_j}(x,Tw)}{T^{1+\delta}}\right)^\beta\,dw \leq \left(\frac{f_1(x)}{T^{1+\delta}}\right)^{\beta-1} \int_{\R}\frac{F_{Tt_j}(x,Tw)}{T^{1+\delta}}\,dw = t_j\left(\frac{f_1(x)}{T^{1+\delta}}\right)^\beta.
	\end{equation*}
	Using \eqref{eq:key:bound} and the inequality
	\begin{equation}\label{eq:vbeta-bound}
		|v_T(x,w)|^\beta \leq m^{\beta-1}\sum_{j=1}^m|\zeta_j|^\beta \left(\frac{F_{Tt_j}(x,Tw)}{T^{1+\delta}}\right)^\beta,
	\end{equation}
	and recalling that $\{\omega_\delta<\varepsilon T\}=\{f_1<(\varepsilon T)^{1+\delta}\}$, we obtain
	\begin{align*}
		J_T(D_{1,T}) &\leq c \frac{T^{1+\alpha_\delta}}{\ell(T^{1+\delta})} \sum_{j=1}^m|\zeta_j|^\beta \int_{\{\omega_\delta<\varepsilon T\}}\int_{\R}
		\left(\frac{F_{Tt_j}(x,Tw)}{T^{1+\delta}}\right)^\beta \,dw\, \pi(dx)\\
		&\leq c\,\frac{T^{1+\alpha_\delta}}{\ell(T^{1+\delta})}\,T^{-(1+\delta)\beta} \int_{\{f_1<(\varepsilon T)^{1+\delta}\}}f_1(x)^\beta\,\pi(dx).
	\end{align*}
	By Tonelli's theorem, for every $r>0$,
	\begin{align*}
		\int_{\{f_1<r\}}f_1(x)^\beta\,\pi(dx) & \leq\int_V(f_1(x)\wedge r)^\beta\,\pi(dx)\\
		&=\beta\int_V\int_0^r u^{\beta-1}\1(u<f_1(x))\,du\,\pi(dx)\\
		&=\beta\int_0^r u^{\beta-1}\widetilde{\pi}((u,\infty))\,du.
	\end{align*}
	Note that these integrals are finite because $(f_1(x)\wedge r)^\beta\leq r^{\beta-1}f_1(x)$ and $f_1\in L^1(\pi)$. By Assumption \Afour{} and Karamata's theorem,
	\begin{equation*}
		\beta\int_0^r u^{\beta-1}\widetilde{\pi}((u,\infty))\,du \sim \frac{\beta}{\beta-1-\alpha} r^{\beta-1-\alpha}\ell(r), \quad \text{ as } r\to\infty,
	\end{equation*}
	since $\beta>1+\alpha$.
	Consequently, taking $r=(\varepsilon T)^{1+\delta}$ and using $T^{1+\alpha_\delta}=(T^{1+\delta})^{1+\alpha}$, for fixed $\varepsilon>0$ and sufficiently large $T$,
	\begin{equation*}
		J_T(D_{1,T}) \leq c\,\frac{(T^{1+\delta})^{1+\alpha-\beta}\,(\varepsilon T)^{(1+\delta)(\beta-1-\alpha)}\,\ell\big((\varepsilon T)^{1+\delta}\big)}{\ell(T^{1+\delta})}
		= c\,\varepsilon^{(1+\delta)(\beta-1-\alpha)}\, \frac{\ell\big((\varepsilon T)^{1+\delta}\big)}{\ell(T^{1+\delta})}.
	\end{equation*}
	For each fixed $\varepsilon>0$, slow variation yields $\ell((\varepsilon T)^{1+\delta})/\ell(T^{1+\delta})\to1$. Hence,
	\begin{equation*}
		\limsup_{T\to\infty}J_T(D_{1,T}) \leq c\,\varepsilon^{(1+\delta)(\beta-1-\alpha)}.
	\end{equation*}
	Letting $\varepsilon\downarrow0$ proves \eqref{eq:D1:small}, since $\beta>1+\alpha$.

	\medskip
	
	For \eqref{eq:D2:small}, by Jensen's inequality and Tonelli's theorem,
	\begin{align*}
		\int_{\R}\left(\frac{F_{Tt_j}(x,Tw)}{T^{1+\delta}}\right)^\beta\,dw &=T^{-\delta\beta}\int_{\R}\left(\int_0^{t_j}f(x,T(v-w))\,dv\right)^\beta\,dw\\
		&\leq T^{-\delta\beta}\, t_j^{\beta-1}\int_0^{t_j}\int_{\R} f(x,T(v-w))^\beta\,dw\,dv\\
		&=T^{-1-\delta\beta}\,t_j^\beta\int_0^\infty f(x,u)^\beta\,du\\
		&\leq c_\beta\, t_j^\beta\,T^{-1-\delta\beta}\,\mathcal A_\delta(x)^{\beta-1}f_1(x)
		= c_\beta\, t_j^\beta \left(\frac{\omega_\delta(x)}{T}\right)^{1+\delta\beta},
	\end{align*}
	where we used Assumption~\Atwo{} and $\mathcal A_\delta^{\beta-1}f_1=\omega_\delta^{\delta(\beta-1)}\omega_\delta^{1+\delta}=\omega_\delta^{1+\delta\beta}$. Put $q:=1+\delta\beta$. Since $\delta\beta<\alpha_\delta$, we have $q<1+\alpha_\delta$. Using \eqref{eq:key:bound} and \eqref{eq:vbeta-bound}, we conclude that
	\begin{equation*}
		J_T(D_{2,T}) \leq c\frac{T^{1+\alpha_\delta}}{\ell(T^{1+\delta})}\, T^{-q} \int_{\{\omega_\delta>MT\}}\omega_\delta(x)^{q}\,\pi(dx).
	\end{equation*}
	For $r>0$, Tonelli's theorem gives
	\begin{align*}
		\int_{\{\omega_\delta>r\}}\omega_\delta(x)^q\,\pi(dx) & = r^q\pi(\{\omega_\delta>r\}) + q\int_V\int_r^\infty u^{q-1}\1(u<\omega_\delta(x))\,du\,\pi(dx)\\
		&=r^q\pi(\{\omega_\delta>r\}) + q\int_r^\infty u^{q-1}\pi(\{\omega_\delta>u\})\,du.
	\end{align*}
	By \eqref{eq:omega:tail}, the integrand $u^{q-1}\pi(\{\omega_\delta>u\})$ is regularly varying with index
	$q-2-\alpha_\delta<-1$. Karamata's theorem therefore yields
	\begin{equation*}
		q\int_r^\infty u^{q-1}\pi(\{\omega_\delta>u\})\,du \sim \frac{q}{1+\alpha_\delta-q}\,r^{q-1-\alpha_\delta}\ell(r^{1+\delta}), \quad \text{ as } r\to\infty.
	\end{equation*}
	Since $r^q\pi(\{\omega_\delta>r\}) \sim r^{q-1-\alpha_\delta} \ell(r^{1+\delta})$, we conclude
	\begin{equation*}
		\int_{\{\omega_\delta>r\}}\omega_\delta(x)^q\,\pi(dx) \sim \frac{1+\alpha_\delta}{1+\alpha_\delta-q}\,r^{q-1-\alpha_\delta}\ell(r^{1+\delta}), \quad \text{ as } r\to\infty.
	\end{equation*}
	Taking $r=MT$, for each fixed $M>1$ we obtain
	\begin{align*}
		\frac{T^{1+\alpha_\delta}}{\ell(T^{1+\delta})}\, T^{-q} \int_{\{\omega_\delta>MT\}}\omega_\delta(x)^q\,\pi(dx) &\sim \frac{1+\alpha_\delta}{1+\alpha_\delta-q}\,M^{q-1-\alpha_\delta} \frac{\ell((MT)^{1+\delta})}{\ell(T^{1+\delta})} \\
		&\to \frac{1+\alpha_\delta}{1+\alpha_\delta-q}\,M^{\delta\beta-\alpha_\delta}.
	\end{align*}
	Thus,
	\begin{equation*}
		\limsup_{T\to\infty}J_T(D_{2,T})\leq cM^{\delta\beta-\alpha_\delta},
	\end{equation*}
	and letting $M\to\infty$ proves \eqref{eq:D2:small}, since $\delta\beta<\alpha_\delta$.
	
	\medskip
	
	Finally, we consider \eqref{eq:D3:small}. By Tonelli's theorem,
	\begin{align*}
		\int_{-\infty}^{-R}\frac{F_{Tt_j}(x,Tw)}{T^{1+\delta}}\,dw
		&=T^{-\delta}\int_0^{t_j}\int_{-\infty}^{-R}f(x,T(v-w))\,dw\,dv\\
		&=\frac1{T^{1+\delta}} \int_0^{t_j}\int_{T(v+R)}^\infty f(x,u)\,du\,dv\\
		&=\frac1{T^{1+\delta}} \int_0^{t_j}f_2(x,T(v+R))\,dv\\
		&\leq\frac{t_j}{T^{1+\delta}}f_2(x,TR),
	\end{align*}
	where the last inequality follows because $f_2(x,\cdot)$ is nonincreasing. Since $\beta>1$ and $0\leq F_{Tt_j}(x,Tw)/T^{1+\delta}\leq f_1(x)/T^{1+\delta}$,
	\begin{align*}
		\int_{-\infty}^{-R} \left(\frac{F_{Tt_j}(x,Tw)}{T^{1+\delta}}\right)^\beta\,dw & \leq\left(\frac{f_1(x)}{T^{1+\delta}}\right)^{\beta-1}
		\int_{-\infty}^{-R}\frac{F_{Tt_j}(x,Tw)}{T^{1+\delta}}\,dw\\
		&\leq t_j\left(\frac{f_1(x)}{T^{1+\delta}}\right)^\beta \frac{f_2(x,TR)}{f_1(x)}.
	\end{align*}
	Using \eqref{eq:key:bound} and \eqref{eq:vbeta-bound} we obtain
	\begin{equation}\label{eq:X2*:proof:JD3}
		J_T(D_{3,T}) \leq c\frac{T^{1+\alpha_\delta}}{\ell(T^{1+\delta})} \int_{\{\varepsilon T\leq \omega_\delta\leq MT\}} \left(\frac{f_1(x)}{T^{1+\delta}}\right)^\beta \frac{f_2(x,TR)}{f_1(x)}\,\pi(dx).
	\end{equation}
	
	On $\{\varepsilon T\leq \omega_\delta\leq MT\}$, we have $TR/\omega_\delta(x)\geq R/M$ and $f_1(x)/T^{1+\delta}=y_x^{1+\delta}\leq M^{1+\delta}$. By monotonicity,
	\begin{align*}
		\frac{f_2(x,TR)}{f_1(x)} &=\psi_x\left(\frac{TR}{\omega_\delta(x)}\right)     \leq\psi_x\left(\frac RM\right) \leq\frac{2M}{R} \int_{R/(2M)}^{R/M}\psi_x(v)\,dv\\
		&\leq\frac{2M}{R}\int_{R/(2M)}^{R/M}\psi(v)\,dv + \frac{2M}{R}\int_0^{R/M}|\psi_x(v)-\psi(v)|\,dv\\
		&\leq\psi\left(\frac{R}{2M}\right) + \frac{2M}{R}\int_0^{R/M}|\psi_x(v)-\psi(v)|\,dv.
	\end{align*}
	Here we used that $\psi_x(v)\geq\psi_x(R/M)$ and $\psi(v)\leq\psi(R/(2M))$ for $v\in[R/(2M),R/M]$. Using $\{\varepsilon T\leq \omega_\delta\leq MT\}\subseteq\{\omega_\delta>\varepsilon T/2\}$, we conclude from \eqref{eq:X2*:proof:JD3} that
	\begin{align*}
		J_T(D_{3,T}) & \leq cM^{\beta(1+\delta)}\psi\left(\frac{R}{2M}\right) \frac{T^{1+\alpha_\delta}}{\ell(T^{1+\delta})} \pi\{\varepsilon T\leq \omega_\delta\leq MT\}\\
		&\quad + cM^{\beta(1+\delta)}\frac{2M}{R}\frac{T^{1+\alpha_\delta}}{\ell(T^{1+\delta})} \int_{\{\omega_\delta>\varepsilon T/2\}}\int_0^{R/M} |\psi_x(v)-\psi(v)|\,dv\,\pi(dx).
	\end{align*}
	For each fixed $R$, the second term converges to zero. Indeed,
	\begin{align*}
		&\frac{T^{1+\alpha_\delta}}{\ell(T^{1+\delta})} \int_{\{\omega_\delta>\varepsilon T/2\}}\int_0^{R/M}
		|\psi_x(v)-\psi(v)|\,dv\,\pi(dx)\\
		&\quad = \frac{T^{1+\alpha_\delta}}{\ell(T^{1+\delta})} \pi(\{\omega_\delta>\varepsilon T/2\}) \frac{\displaystyle \int_{\{\omega_\delta>\varepsilon T/2\}}\int_0^{R/M} |\psi_x(v)-\psi(v)|\,dv\,\pi(dx)} {\pi(\{\omega_\delta>\varepsilon T/2\})} \to 0.
	\end{align*}
	The first factor converges to $(\varepsilon/2)^{-1-\alpha_\delta}$ by \eqref{eq:omega:tail}, while the second converges to zero by Assumption \Athree{}, applied with $r=\varepsilon T/2$ and $a=R/M$.
	
	Moreover, by \eqref{eq:D0:mass},
	\begin{equation*}
		\limsup_{T\to\infty}J_T(D_{3,T}) \leq cM^{\beta(1+\delta)}\nu_\delta([\varepsilon,M]) \psi\left(\frac{R}{2M}\right).
	\end{equation*}
	Letting $R\to\infty$ with $\varepsilon$ and $M$ fixed, and using $\psi(v)\to0$ as $v\to\infty$, proves \eqref{eq:D3:small}.
\end{proof}

As a first application of Lemma~\ref{lemma:bothcases}, we obtain the asymptotic behavior of the variance of $X^*$ and of the autocovariance function $\gamma_X$ of $X$ under long-range dependence. Recall that $H_2$ is given by \eqref{eq:H2} and $c_\psi$ by \eqref{eq:cpsi}.

\begin{proposition}\label{prop:int-variance}
	Suppose that $\Var(L)<\infty$, that Assumptions~\Atwo[2]{}, \Athree{} and \Afour{} hold with $\alpha\in(0,1)$ and $2\delta<\alpha_\delta$. Let $c_\psi$ be given by \eqref{eq:cpsi} with $\psi$ from Assumption~\Athree{}. Then $c_\psi\in(0,\infty)$, $X$ is square integrable and
	\begin{equation}\label{eq:int-variance-limit}
		\frac{\Var(X^*(T))}{T^{2H_2}\ell(T^{1+\delta})} \longrightarrow \Var(L)c_\psi, \quad T\to\infty.
	\end{equation}
	Moreover,
	\begin{equation}\label{eq:int-acov-limit}
		\frac{1}{t^{2H_2-1} \ell(t^{1+\delta})}\int_0^t \gamma_X(h) \,dh
		\longrightarrow H_2 \Var(L) c_\psi, \quad t \to \infty,
	\end{equation}
	and, if $\gamma_X$ is eventually monotone,
	\begin{equation}\label{eq:acov-decay}
		\frac{\gamma_X(h)}{h^{2H_2-2} \ell(h^{1+\delta})} \longrightarrow H_2(2H_2-1) \Var(L) c_\psi,
		\quad h \to \infty.
	\end{equation}
\end{proposition}

In particular, if $\Var(L)>0$, the integral of $\gamma_X$ diverges since $2H_2-1>0$. The function $\gamma_X$ is nonincreasing if $f(x,\cdot)$ is nonincreasing on $(0,\infty)$ for $\pi$-almost every $x$.

\begin{proof}[Proof of Proposition~\ref{prop:int-variance}]
	By Assumption~\Atwo[2]{},
	\begin{equation*}
		\int_V\int_0^\infty f(x,v)^2\,dv\,\pi(dx)
		\leq c_2\int_V \mathcal A_\delta(x)f_1(x)\,\pi(dx)
		= c_2\int_V f_1(x)^{1+\delta/(1+\delta)}\,\pi(dx).
	\end{equation*}
	The last integral is finite by \eqref{eq:omega:moments}, since $1+\delta/(1+\delta)<1+\alpha$ is equivalent to $2\delta<\alpha_\delta$. Since $\E L^2<\infty$, Lemmas~\ref{lemma:moments:X} and~\ref{lemma:moments:X*} with $r=2$ give square integrability of $X$ and $X^*$.
	
	By \eqref{eq:var:X*} and the change of variables $s=Tw$,
	\begin{equation*}
		\frac{\Var(X^*(T))}{T^{2+2\delta-\alpha_\delta}\ell(T^{1+\delta})}
		= \Var(L)\,\frac{T^{1+\alpha_\delta}}{\ell(T^{1+\delta})}
		\int_V\int_\R \left(\frac{F_T(x,Tw)}{T^{1+\delta}}\right)^2\,dw\,\pi(dx).
	\end{equation*}
	
	We apply Lemma~\ref{lemma:bothcases} with $\beta=2$, $m=1$, $\zeta_1=1$, $t_1=1$ and $\Psi_T(u)=\kappa(u)=u^2$. The conditions $1+\alpha<2$ and $2\delta<\alpha_\delta$ hold by assumption. The function $u\mapsto u^2$ satisfies \eqref{eq:key:bound} and \eqref{eq:key:unif} and is Lipschitz continuous on bounded intervals. By \eqref{eq:key:limit}, the factor multiplying $\Var(L)$ converges to $c_\psi<\infty$, which gives \eqref{eq:int-variance-limit}.
	
	It remains to show that $c_\psi>0$. Since $\psi$ is nonincreasing, for $0<w<1/2$ we have
	\begin{equation*}
		G_1(y,w)=y\left(1-\psi\left(\frac{1-w}{y}\right)\right)
		\geq y\left(1-\psi\left(\frac{1}{2y}\right)\right).
	\end{equation*}
	The lower bound is positive for all sufficiently small $y>0$ because $\psi(v)\to0$ as $v\to\infty$. Since $\nu_\delta$ has a positive density on $(0,\infty)$, $G_1$ is positive on a set of positive $(\nu_\delta\times\Leb)$-measure. Hence $c_\psi>0$.
	
	It remains to prove \eqref{eq:int-acov-limit} and \eqref{eq:acov-decay}. Both are trivial if $\Var(L)=0$, so suppose that $\Var(L)>0$. By stationarity and Fubini's theorem,
	\begin{equation*}
		\Var(X^*(t)) = \int_0^t \int_0^t \gamma_X(u-v) \,du\,dv
		= 2 \int_0^t (t-h) \gamma_X(h) \,dh, \quad t \geq 0.
	\end{equation*}
	Hence, the derivative of $t \mapsto \Var(X^*(t))$ is $2 \int_0^t \gamma_X(h) \,dh$, which is nondecreasing because $\gamma_X\geq0$ by \eqref{eq:cov}. By \eqref{eq:int-variance-limit}, the variance is regularly varying at infinity with index $2H_2$, so the monotone density theorem \cite[Theorem~1.7.2]{bingham1989regular} gives \eqref{eq:int-acov-limit}. If $\gamma_X$ is eventually monotone, a second application of the monotone density theorem to \eqref{eq:int-acov-limit} gives \eqref{eq:acov-decay}.
\end{proof}

\subsection{Basic decomposition} \label{subsec:decomposition}

We begin by recording the decomposition of the integrated MMA process induced by the L\'evy--It\^o  decomposition of its driving L\'evy basis. Let $\lambda_1(dz) = \1(|z|>1)\lambda(dz)$ and $\lambda_2(dz) = \1(|z|\leq 1) \lambda(dz)$, where $\lambda$ is the L\'evy measure of the L\'evy basis $\Lambda$. By the L\'evy--It\^o  decomposition (see \cite[Theorem 4.5]{pedersen2003} and \cite[Proposition 31]{barndorff2018ambit}) there exists a modification of $\Lambda$ admitting the representation
\begin{equation*}
	\Lambda = \Lambda_1 + \Lambda_2 + \Lambda_3,
\end{equation*}
where $\Lambda_1$, $\Lambda_2$, and $\Lambda_3$ are independent L\'evy bases with generating quadruples $(a,0,\lambda_1,\pi)$, $(0,0,\lambda_2,\pi)$, and $(0,b,0,\pi)$, respectively. We work with this modification. The cumulant functions of the corresponding L\'evy seeds $L_1$, $L_2$, and $L_3$ are given by
\begin{align}
	\kappa_{L_1}(\zeta) &= i\zeta a + \int_{|z|>1} (e^{i \zeta z}-1) \, \lambda(dz), \label{eq:decomposition1}\\
	\kappa_{L_2}(\zeta) &= \int_{|z|\leq 1} (e^{i \zeta z}-1 - i\zeta z) \, \lambda(dz), \label{eq:decomposition2}\\
	\kappa_{L_3}(\zeta) &= -\frac{\zeta^2}{2} b. \notag
\end{align}
The L\'evy bases $\Lambda_1$, $\Lambda_2$, and $\Lambda_3$ represent, respectively, the large-jump, compensated small-jump, and Gaussian parts of $\Lambda$. In particular, $L_1$ has a shifted compound Poisson distribution, while $L_3$ is Gaussian. The decomposition of $\Lambda$ induces
\begin{equation*}
	X(t)=X_1(t)+X_2(t)+X_3(t),
\end{equation*}
where
\begin{equation*}
	X_i(t)=\int_{V\times\R} f(x,t-s) \, \Lambda_i(dx,ds),
	\quad i=1,2,3.
\end{equation*}
Similarly,
\begin{equation*}
	X^*(t)=X_1^*(t)+X_2^*(t)+X_3^*(t),
\end{equation*}
where
\begin{equation*}
	X_i^*(t)=\int_{V\times\R} F_t(x,s) \, \Lambda_i(dx,ds),
	\quad i=1,2,3.
\end{equation*}
We refer to $X_1^*$, $X_2^*$, and $X_3^*$ as the large-jump, small-jump, and Gaussian components of $X^*$, respectively. These processes are independent because the corresponding L\'evy bases are independent.

We next verify that the stochastic integrals above are well defined. The second and third conditions in \eqref{eq:rajros:gen} for each $\Lambda_i$ follow directly from those for $\Lambda$. In the first condition, the term for $\Lambda_3$ is zero and the term for $\Lambda$ is the sum of those for $\Lambda_1$ and $\Lambda_2$. On $\{f(x,t-s)\leq1\}$ the term for $\Lambda_2$ vanishes, and on $\{f(x,t-s)>1\}$ the term for $\Lambda_1$ equals $af(x,t-s)$, which is integrable since $f\in L^1(\pi\times\Leb)$. Thus, on each of these sets, the remaining term is the difference of two integrable terms.

Each $X_i$ also satisfies the standing assumption of Section~\ref{sec:MMA}. If $\E|X(1)|<\infty$, then $\E|X_i(1)|<\infty$ by \cite[Theorem~25.3]{Sato}, since the L\'evy measures of $X_1(1)$, $X_2(1)$ and $X_3(1)$ sum to that of $X(1)$. If \eqref{eq:fubini1}--\eqref{eq:fubini3b} hold for $\Lambda$, they also hold for each $\Lambda_i$, since the kernel is the same and the L\'evy measure of each $\Lambda_i$ is dominated by $\lambda$. By \cite[Lemma~1.1]{grahovac2026marcinkiewiczSupp}, $F_t$ is $\Lambda_i$-integrable and $X_i^*(t)=\int_0^t X_i(u)\,du$ for $t\geq 0$ and $i=1,2,3$.

\subsection{Large-jump component}

\subsubsection{$\gamma$-stable limit}

\begin{lemma}\label{lemma:X1*:1}
	Suppose that Assumption~\Afive{} holds and that the moment condition \eqref{eq:X1*:assump} is satisfied for some $\varepsilon > 0$. Then, as $T \to \infty$,
	\begin{equation*}
		\left\{ \frac{1}{T^{1/\gamma} k^{\#}(T)^{1/\gamma}} X_1^*(Tt) \right\} \fdd \left\{ S_\gamma(t) \right\},
	\end{equation*}
	where $k^{\#}$ and $S_\gamma$ are defined as in Theorem~\ref{thm:gamma-stable}.
\end{lemma}

\begin{proof}
	Let $0=t_0<t_1<\cdots<t_m$, $\zeta_1,\dots,\zeta_m \in \R$ and $A_T=T^{1/\gamma} k^{\#}(T)^{1/\gamma}$. It suffices to show that
	\begin{equation*}
		\sum_{i=1}^m \zeta_i A_T^{-1} \left( X_1^*(Tt_{i}) - X_1^*(Tt_{i-1}) \right) \overset{d}{\to} \sum_{i=1}^m \zeta_i \left( S_{\gamma}(t_i) - S_{\gamma}(t_{i-1}) \right).
	\end{equation*}
	For each $i=1,\dots,m$ we have
	\begin{equation*}
		X_1^*(Tt_i) - X_1^*(Tt_{i-1}) = \int_{V \times \R} \left( F_{Tt_i}(x,s) - F_{Tt_{i-1}}(x,s)\right) \, \Lambda_1(dx,ds).
	\end{equation*}
	Splitting the integration domain at $s=Tt_{i-1}$ and using the causality of the kernel yields
	\begin{equation}\label{eq:delta12:X1*}
		X_1^*(Tt_i) - X_1^*(Tt_{i-1}) = \Delta X^*_{1,1}(Tt_i) + \Delta X^*_{1,2}(Tt_i),
	\end{equation}
	where
	\begin{align*}
		\Delta X^*_{1,1}(Tt_i) &\coloneqq \int_V \int_{-\infty}^{Tt_{i-1}} \left( F_{Tt_i}(x,s) - F_{Tt_{i-1}}(x,s)\right) \, \Lambda_1(dx,ds),\\
		\Delta X^*_{1,2}(Tt_i)&\coloneqq\int_V\int_{Tt_{i-1}}^{Tt_i} \left( F_{Tt_i}(x,s) - F_{Tt_{i-1}}(x,s)\right) \, \Lambda_1(dx,ds).
	\end{align*}
	The random variables $\Delta X^*_{1,2}(Tt_i)$, $i=1,\ldots,m$, are independent because the corresponding integration domains are disjoint. It is therefore enough to prove, for each $i=1,\ldots,m$, that
	\begin{align}
		A_T^{-1} \Delta X^*_{1,1}(Tt_i) &\overset{d}{\to} 0,\label{e:lemma:X1*toprove1}\\
		A_T^{-1} \Delta X^*_{1,2}(Tt_i) &\overset{d}{\to} \left( S_{\gamma}(t_i) - S_{\gamma}(t_{i-1}) \right).\label{e:lemma:X1*toprove2}
	\end{align}
	Indeed, \eqref{e:lemma:X1*toprove1} makes the finite sum of the first terms converge to zero in probability, while independence and \eqref{e:lemma:X1*toprove2} give the joint convergence of the second terms. The conclusion then follows from Slutsky's theorem. Moreover, by the definition of $F_t$,
	\begin{equation*}
		F_{Tt_i} (x, Tt_{i-1}+s) - F_{Tt_{i-1}} (x,Tt_{i-1}+s) = F_{T(t_i-t_{i-1})}(x,s).
	\end{equation*}
	Together with the translation invariance of $\Lambda_1$ in its time coordinate, this shows that the distributions of both terms in \eqref{eq:delta12:X1*} depend only on $t_i-t_{i-1}$. Therefore, it is enough to prove \eqref{e:lemma:X1*toprove1} and \eqref{e:lemma:X1*toprove2} for $t_{i-1}=0$ and $t_i=t>0$.
	
	Fix $\zeta\in\R$. The assertion is immediate for $\zeta=0$, so suppose that $\zeta\neq0$. By \eqref{eq:int-formula}
	\begin{equation*}
		C \left( \zeta ; \, A_T^{-1} \Delta X^*_{1,1}(Tt) \right) = \int_V \int_{-\infty}^{0} \kappa_{L_1} \left (\zeta A_T^{-1} F_{Tt}(x,s) \right ) \, ds \, \pi(dx).
	\end{equation*}
	Assumption~\Afive{} also holds with $L$ replaced by $L_1$, since $\lambda_1$ and $\lambda$ have the same tails, $\E L_1 = a + \int_{|z|>1} z\,\lambda(dz) = \E L$ if $\gamma>1$, and $L_1$ is symmetric if $L$ is. Hence, by \cite[Theorem~2.6.4]{ibragimov1971},
	\begin{equation}\label{eq:kappaL1}
		\kappa_{L_1}(\zeta) \sim k(1/|\zeta|)\,\kappa_{\mS_\gamma(\sigma,\rho,0)}(\zeta), \quad \zeta \to 0.
	\end{equation}
	Consequently, there exist $c>0$ and $\eta>0$ such that
	\begin{equation}\label{eq:kappaL1:small}
		|\kappa_{L_1}(\zeta)| \leq c k(1/|\zeta|) |\zeta|^{\gamma}, \quad 0<|\zeta| \leq \eta.
	\end{equation}
	
	\medskip
	
	We begin with \eqref{e:lemma:X1*toprove1} and first consider the case $\gamma > 1$. In this case, we may assume for $\varepsilon>0$ in the statement that $\varepsilon<\gamma-1$. We split the integral based on the argument of $\kappa_{L_1}$ as follows
	\begin{align*}
		C \left( \zeta ; \, A_T^{-1} \Delta X^*_{1,1}(Tt) \right) & = \int_V \int_{-\infty}^{0} \kappa_{L_1} \left (\zeta A_T^{-1} F_{Tt}(x,s) \right ) \1(\left |\zeta A_T^{-1} F_{Tt}(x,s) \right | \leq \eta) \, ds \, \pi(dx) \\
		& \quad + \int_V \int_{-\infty}^{0} \kappa_{L_1} \left (\zeta A_T^{-1} F_{Tt}(x,s) \right ) \1(\left |\zeta A_T^{-1} F_{Tt}(x,s) \right | > \eta) \, ds \, \pi(dx)\\
		& =: I_1 + I_2.
	\end{align*}
	For $\left |\zeta A_T^{-1} F_{Tt}(x,s) \right | \leq \eta$, we obtain from \eqref{eq:kappaL1:small}
	\begin{equation*}
		\left| \kappa_{L_1}\left( \zeta A_T^{-1}F_{Tt}(x,s) \right) \right| \leq c |\zeta|^\gamma A_T^{-\gamma} F_{Tt}(x,s)^\gamma k\left( A_T / (|\zeta|F_{Tt}(x,s))\right).
	\end{equation*}
	For $\varepsilon_0\in(0,\varepsilon)$, Potter's bounds \cite[Theorem~1.5.6]{bingham1989regular} give
	\begin{equation*}
		\frac{k\left( A_T / (|\zeta|F_{Tt}(x,s))\right)}{k(A_T)} \leq c \max\left\{ \left(|\zeta|F_{Tt}(x,s)\right)^{-\varepsilon_0}, \, \left( |\zeta|F_{Tt}(x,s)\right)^{\varepsilon_0} \right\}.
	\end{equation*}
	Consequently,
	\begin{align*}
		&\left| \kappa_{L_1} \left (\zeta A_T^{-1} F_{Tt}(x,s) \right ) \right| \1(\left |\zeta A_T^{-1} F_{Tt}(x,s) \right | \leq \eta) \\
		&\quad \leq c k(A_T) A_T^{-\gamma} \left( F_{Tt}(x,s)^{\gamma-\varepsilon_0} + F_{Tt}(x,s)^{\gamma+\varepsilon_0} \right).
	\end{align*}
	For $s\leq0$, we have $F_{Tt}(x,s)\leq f_1(x)$. Moreover, Tonelli's theorem gives
	\begin{equation}\label{eq:Ftof2int}
		\int_{-\infty}^0 F_{Tt}(x,s)\,ds = \int_0^{Tt}f_2(x,u)\,du.
	\end{equation}
	Since $\gamma-\varepsilon_0>1$, it follows that
	\begin{align*}
		\frac{1}{T} \int_{-\infty}^0 F_{Tt}(x,s)^{\gamma-\varepsilon_0}\,ds &\leq f_1(x)^{\gamma-\varepsilon_0-1} \frac{1}{T}\int_{-\infty}^0F_{Tt}(x,s) \, ds \\
		&= f_1(x)^{\gamma-\varepsilon_0-1}\frac{1}{T} \int_0^{Tt}f_2(x,u) \, du,
	\end{align*}
	and similarly,
	\begin{equation*}
		\frac{1}{T} \int_{-\infty}^0 F_{Tt}(x,s)^{\gamma+\varepsilon_0}\,ds \leq f_1(x)^{\gamma+\varepsilon_0-1} \frac{1}{T} \int_0^{Tt}f_2(x,u) \, du.
	\end{equation*}
	For $\pi$-almost every $x$, we have $f_2(x,u)\to 0$ as $u\to\infty$, and therefore, by Ces\`aro convergence,
	\begin{equation*}
		\frac{1}{T} \int_0^{Tt}f_2(x,u) \, du \to 0, \quad T\to\infty.
	\end{equation*}
	Furthermore, since $f_2(x,u)\leq f_1(x)$,
	\begin{align*}
		f_1(x)^{\gamma-\varepsilon_0-1}\frac{1}{T}\int_0^{Tt}f_2(x,u)\,du &\leq t f_1(x)^{\gamma-\varepsilon_0},\\
		f_1(x)^{\gamma+\varepsilon_0-1}\frac{1}{T}\int_0^{Tt}f_2(x,u)\,du &\leq t f_1(x)^{\gamma+\varepsilon_0}.
	\end{align*}
	Therefore, \eqref{eq:X1*:assump} and the dominated convergence theorem imply
	\begin{equation*}
		\frac{1}{T} \int_V\int_{-\infty}^0 \left(F_{Tt}(x,s)^{\gamma-\varepsilon_0}  + F_{Tt}(x,s)^{\gamma+\varepsilon_0}\right)\, ds\,\pi(dx) \to 0.
	\end{equation*}
	Since $k^\#$ is the de Bruijn conjugate of $1/k(x^{1/\gamma})$, we have $k^\#(T)/k(A_T)\to 1$ and therefore
	\begin{equation*}
		\frac{k(A_T)}{A_T^\gamma} = \frac{1}{T} \frac{k(A_T)}{k^\#(T)} \sim\frac{1}{T}.
	\end{equation*}
	We conclude that, as $T\to \infty$,
	\begin{equation*}
		|I_1|\leq  c k(A_T) A_T^{-\gamma} T \frac{1}{T} \int_V \int_{-\infty}^{0} \left( F_{Tt}(x,s)^{\gamma-\varepsilon_0} + F_{Tt}(x,s)^{\gamma+\varepsilon_0} \right) \, ds \, \pi(dx) \to 0.
	\end{equation*}
	
	We now consider $I_2$. By \eqref{eq:decomposition1} and the inequality $|e^{ivz}-1|\leq 2$,
	\begin{equation*}
		|\kappa_{L_1}(v)| \leq |a||v| + 2\lambda(\{|z|>1\}), \quad v\in\R.
	\end{equation*}
	Hence, $|\kappa_{L_1}(v)| \leq c_\eta|v|$ for $|v|>\eta$, where $c_\eta \coloneqq |a| + 2\lambda(\{|z|>1\})/\eta$. By using $F_{Tt}(x,s)\leq f_1(x)$, \eqref{eq:Ftof2int} and $f_2(x,u)\leq f_1(x)$, we get
	\begin{align*}
		|I_2| &\leq c_\eta |\zeta|A_T^{-1} \int_V\int_{-\infty}^0 F_{Tt}(x,s) \1\left(F_{Tt}(x,s)> \eta A_T/|\zeta|\right) \, ds\,\pi(dx)\\
		&\leq c_\eta |\zeta|A_T^{-1} \int_V\int_{-\infty}^0 F_{Tt}(x,s) \1\left(f_1(x) > \eta A_T/|\zeta|\right) \, ds\,\pi(dx)\\
		&= c_\eta |\zeta|A_T^{-1} \int_V\int_{0}^{Tt} f_2(x,u) \1\left(f_1(x) > \eta A_T/|\zeta|\right) \, du \, \pi(dx)\\
		&\leq c_\eta |\zeta|A_T^{-1} Tt \int_V f_1(x) \1\left(f_1(x) > \eta A_T/|\zeta|\right) \, \pi(dx).
	\end{align*}
	For sufficiently large $T$, we have $\eta A_T/|\zeta|>1$, which gives
	\begin{align*}
		|I_2| &\leq c_\eta |\zeta|A_T^{-1} Tt \int_V f_1(x)^{\gamma + \varepsilon} (\eta A_T/|\zeta|)^{1-\gamma-\varepsilon} \1\left(f_1(x) > \eta A_T/|\zeta|\right) \, \pi(dx)\\
		&\leq c t T A_T^{-\gamma-\varepsilon} \int_V f_1(x)^{\gamma + \varepsilon}  \1\left(f_1(x) > 1\right) \, \pi(dx).
	\end{align*}
	Since $T A_T^{-(\gamma+\varepsilon)} =T^{-\varepsilon/\gamma} k^\#(T)^{-(\gamma+\varepsilon)/\gamma} \to 0$, because $k^\#$ is slowly varying, we conclude that $|I_2| \to 0$. This completes the proof of \eqref{e:lemma:X1*toprove1} for $\gamma>1$.
	
	\medskip
	
	We next consider the case $\gamma \in (0,1)$. Since $|e^{iu}-1|\leq 2(1\wedge |u|)$, it follows from \eqref{eq:decomposition1} that
	\begin{equation*}
		|\kappa_{L_1}(\zeta)| \leq |a||\zeta| + 2 \int_{|z|>1} (1\wedge |\zeta z|) \,\lambda(dz).
	\end{equation*}
	Therefore,
	\begin{equation}\label{eq:gammaless:decomp}
		\begin{aligned}
			\left| C \left( \zeta ; \, A_T^{-1} \Delta X^*_{1,1}(Tt) \right) \right| &\leq |a||\zeta|A_T^{-1} \int_V \int_{-\infty}^{0} F_{Tt}(x,s) \, ds \,\pi(dx) \\
			&\quad + 2 \int_V \int_{-\infty}^{0} \int_{|z|>1} \left(1\wedge |\zeta||z| A_T^{-1} F_{Tt}(x,s) \right) \, \lambda(dz) \, ds \, \pi(dx).
		\end{aligned}
	\end{equation}
	By \eqref{eq:Ftof2int}
	\begin{equation*}
		\int_{-\infty}^{0} F_{Tt}(x,s) \, ds = \int_0^{Tt}f_2(x,u)\,du \leq Ttf_1(x).
	\end{equation*}
	Therefore,
	\begin{equation*}
		|a||\zeta|A_T^{-1} \int_V\int_{-\infty}^0 F_{Tt}(x,s)\,ds\,\pi(dx) \leq |a||\zeta|t\frac{T}{A_T} \int_Vf_1(x)\,\pi(dx).
	\end{equation*}
	Since $\gamma\in(0,1)$,
	\begin{equation*}
		\frac{T}{A_T} = T^{1-1/\gamma} k^{\#}(T)^{-1/\gamma} \to 0, \quad T \to \infty.
	\end{equation*}
	Moreover, $f\in L^1(\pi\times\Leb)$ and the causality of $f$ imply that $\int_Vf_1(x)\,\pi(dx)<\infty$. Thus, the first term in \eqref{eq:gammaless:decomp} converges to zero.
	
	For the second term, note that $\gamma<1$ implies that $\E |L|=\infty$. The L\'evy measure $\nu_{X(1)}$ of $X(1)$ is given by \cite[Theorem 2.7]{rajput1989spectral}
	\begin{equation*}
		\nu_{X(1)}(B) = \int_V \int_0^{\infty} \int_{\R} \1_B\left(f(x,u)z\right) \, \lambda(dz)\,du\,\pi(dx), \quad B \in \mathcal{B}(\R \setminus \{0\}).
	\end{equation*}
	Consequently, by Tonelli's theorem,
	\begin{equation*}
		\int_{|y|>1} |y| \,\nu_{X(1)}(dy) = \int_V \int_0^{\infty} \int_{\R} |f(x,u)z| \1\left(|f(x,u)z|>1\right)  \, \lambda(dz)\,du\,\pi(dx).
	\end{equation*}
	For every $(x,u)$ such that $f(x,u)>0$, we have
	\begin{equation*}
		\int_{\R} |f(x,u)z| \1\left(|f(x,u)z|>1\right) \, \lambda(dz) = f(x,u) \int_{|z|>1/f(x,u)} |z|\,\lambda(dz) = \infty.
	\end{equation*}
	Hence, $\int_{|y|>1} |y| \,\nu_{X(1)}(dy) = \infty$ and by \cite[Theorem 25.3]{Sato}, $\E|X(1)|=\infty$. Therefore, \eqref{eq:fubini3a} and \eqref{eq:fubini3b} are part of the standing assumptions. From \eqref{eq:fubini3a} we get
	\begin{equation*}
		1\wedge |\zeta| A_T^{-1} |z| F_{Tt}(x,s) \leq 1\wedge \left(|\zeta| |z| t \frac{T}{A_T} g(x,-s) \right),
	\end{equation*}
	and there exists $T_0$ such that $T/A_T \leq 1$ for all $T \geq T_0$. For $T\geq T_0$,
	\begin{equation*}
		1\wedge \left(|\zeta||z| t \frac{T}{A_T} g(x,-s)\right) \leq 1\wedge \left(|\zeta||z| t g(x,-s) \right) \leq (1 \vee |\zeta|t) (1\wedge |z| g(x,-s)),
	\end{equation*}
	which is integrable by \eqref{eq:fubini3b}. Hence, the dominated convergence theorem yields
	\begin{equation*}
		\int_V \int_{-\infty}^{0} \int_{|z|>1} \left(1 \wedge |\zeta| |z| A_T^{-1} F_{Tt}(x,s) \right) \, \lambda(dz) \, ds \,\pi(dx) \to 0.
	\end{equation*}
	
	\medskip
	
	Finally, if $\gamma=1$, then by Assumption \Afive{}, $L$ is symmetric and $k(x)\to k_0\in(0,\infty)$ as $x\to\infty$. Since $L$ is symmetric, we have $a=0$ and $\lambda$ is symmetric. Hence,
	\begin{equation*}
		\kappa_{L_1}(v)=\int_{|z|>1}(\cos(vz)-1)\,\lambda(dz),
	\end{equation*}
	and therefore
	\begin{equation}\label{eq:kappaL1-gamma1-bounded}
		|\kappa_{L_1}(v)|\leq2\lambda(\{|z|>1\}),\quad v\in\R.
	\end{equation}
	Moreover, \eqref{eq:kappaL1} becomes $\kappa_{L_1}(v)\sim-\sigma|v|k(1/|v|)$ as $v\to0$. Hence, there exist $\eta>0$ and $c>0$ such that
	\begin{equation*}
		|\kappa_{L_1}(v)|\leq c|v|,\quad |v|\leq\eta.
	\end{equation*}
	On the other hand, \eqref{eq:kappaL1-gamma1-bounded} implies that, for $|v|>\eta$,
	\begin{equation*}
		|\kappa_{L_1}(v)|
		\leq\frac{2\lambda(\{|z|>1\})}{\eta}|v|.
	\end{equation*}
	Combining the two estimates, we obtain
	\begin{equation*}
		|\kappa_{L_1}(v)|\leq c|v|,\quad v\in\R.
	\end{equation*}
	It follows then that
	\begin{align*}
		\left|C\left(\zeta;\,A_T^{-1}\Delta X_{1,1}^*(Tt)\right)\right| &\leq c|\zeta|A_T^{-1}\int_V\int_{-\infty}^0F_{Tt}(x,s)\,ds\,\pi(dx)\\
		&=c|\zeta|\frac{T}{A_T}\int_V\frac1T\int_0^{Tt}f_2(x,u)\,du\,\pi(dx).
	\end{align*}
	For $\pi$-almost every $x$, the continuous Ces\`aro theorem gives
	\begin{equation*}
		\frac1T\int_0^{Tt}f_2(x,u)\,du\to0.
	\end{equation*}
	Furthermore,
	\begin{equation*}
		\frac1T\int_0^{Tt}f_2(x,u)\,du\leq tf_1(x),
	\end{equation*}
	and $f_1\in L^1(\pi)$. The dominated convergence theorem therefore yields
	\begin{equation*}
		C\left(\zeta;\,A_T^{-1}\Delta X_{1,1}^*(Tt)\right)\to0,
	\end{equation*}
	which proves \eqref{e:lemma:X1*toprove1} for $\gamma=1$.
	
	\medskip
	
	To prove \eqref{e:lemma:X1*toprove2}, fix $\zeta\neq0$, the case $\zeta=0$ being immediate. By \eqref{eq:int-formula}, the causality of $f$, and the change of variables $s=Tu$, we have
	\begin{align*}
		C\left(\zeta;\, A_T^{-1}\Delta X_{1,2}^*(Tt)\right) &= \int_V\int_0^{Tt} \kappa_{L_1}\left(\zeta A_T^{-1} \left(f_1(x)-f_2(x,Tt-s)\right)\right) \, ds\,\pi(dx)\\
		&= T\int_V\int_0^t \kappa_{L_1}\left(\zeta A_T^{-1} \left(f_1(x)-f_2(x,T(t-u))\right) \right)\, du\,\pi(dx).
	\end{align*}
	For every $x\in V$ and $u\in(0,t)$,
	\begin{equation*}
		f_1(x)-f_2(x,T(t-u))
		\longrightarrow f_1(x).
	\end{equation*}
	Consequently, if $f_1(x)>0$, then \eqref{eq:kappaL1}, the homogeneity of the stable cumulant, together with $A_T^\gamma = T k^\#(T)$ and $k^\#(T)/k(A_T)\to 1$ give
	\begin{align*}
		T&\kappa_{L_1}\left(\zeta A_T^{-1}\left(f_1(x)-f_2(x,T(t-u))\right)\right)\\
		&\quad=Tk\left(\frac{A_T}{|\zeta|\left(f_1(x)-f_2(x,T(t-u))\right)}\right)\\
		&\qquad{}\times\kappa_{\mS_\gamma(\sigma,\rho,0)}\left(\zeta A_T^{-1}\left(f_1(x)-f_2(x,T(t-u))\right)\right)\left(1+o(1)\right)\\
		&\quad=TA_T^{-\gamma}k\left(\frac{A_T}{|\zeta|\left(f_1(x)-f_2(x,T(t-u))\right)}\right)\\
		&\qquad{}\times\left(f_1(x)-f_2(x,T(t-u))\right)^\gamma\kappa_{\mS_\gamma(\sigma,\rho,0)}(\zeta)\left(1+o(1)\right)\\
		&\quad=\frac{k\left(A_T/\left(|\zeta|\left(f_1(x)-f_2(x,T(t-u))\right)\right)\right)}{k(A_T)}\frac{k(A_T)}{k^\#(T)}\\
		&\qquad{}\times\left(f_1(x)-f_2(x,T(t-u))\right)^\gamma\kappa_{\mS_\gamma(\sigma,\rho,0)}(\zeta)\left(1+o(1)\right)\\
		&\quad\to\kappa_{\mS_\gamma(\sigma,\rho,0)}(\zeta)f_1(x)^\gamma.
	\end{align*}
	If $f_1(x)=0$, then the integrand is identically zero. Thus, the pointwise convergence holds for $\pi\times\Leb$-almost every $(x,u)\in V\times(0,t)$. Hence, if the limit can be passed under the integral, then
	\begin{equation*}
		C \left( \zeta ; \, A_T^{-1} \Delta X^*_{1,2}(Tt) \right) \to t \kappa_{\mS_{\gamma}(\sigma, \rho, 0)}(\zeta) \int_V f_1(x)^{\gamma} \, \pi(dx).
	\end{equation*}
	
	It remains to justify passing the limit under the integral. Fix $\varepsilon_0 \in(0,\min\{\varepsilon,\gamma\})$ and choose $\eta>0$ sufficiently small. When $0<|\zeta|A_T^{-1}\left(f_1(x)-f_2(x,T(t-u))\right)\leq\eta$, Potter's bounds \cite[Theorem~1.5.6]{bingham1989regular} give
	\begin{align*}
		&\frac{k\left(A_T/\left(|\zeta|\left(f_1(x)-f_2(x,T(t-u))\right)\right)\right)}{k(A_T)}\\
		&\quad\leq c_\zeta\left(
		\left(f_1(x)-f_2(x,T(t-u))\right)^{\varepsilon_0}+
		\left(f_1(x)-f_2(x,T(t-u))\right)^{-\varepsilon_0}\right).
	\end{align*}
	Using \eqref{eq:kappaL1:small}, $TA_T^{-\gamma}=1/k^\#(T)$, and $k(A_T)/k^\#(T)\to1$, we obtain
	\begin{align*}
		&T\left|\kappa_{L_1}\left(\zeta A_T^{-1}
		\left(f_1(x)-f_2(x,T(t-u))\right)\right)\right| \1\left(0<|\zeta|A_T^{-1}
		\left(f_1(x)-f_2(x,T(t-u))\right)\leq\eta\right)\\
		&\leq c\left[
		\left(f_1(x)-f_2(x,T(t-u))\right)^{\gamma-\varepsilon_0}+
		\left(f_1(x)-f_2(x,T(t-u))\right)^{\gamma+\varepsilon_0}\right]\\
		&\leq c\left[
		f_1(x)^{\gamma-\varepsilon_0}\1(f_1(x)\leq1)+
		f_1(x)^{\gamma+\varepsilon_0}\1(f_1(x)>1)\right].
	\end{align*}
	The last expression is integrable by \eqref{eq:X1*:assump}. Therefore, the dominated convergence theorem can be applied to give
	\begin{align*}
		&T\int_V\int_0^t\kappa_{L_1}\left(\zeta A_T^{-1}\left(f_1(x)-f_2(x,T(t-u))\right)\right)\\
		&\qquad{}\times\1\left(|\zeta|A_T^{-1}\left(f_1(x)-f_2(x,T(t-u))\right)\leq\eta\right)\,du\,\pi(dx)\\
		&\quad\to t\kappa_{\mS_\gamma(\sigma,\rho,0)}(\zeta)\int_V f_1(x)^\gamma\,\pi(dx).
	\end{align*}
	
	It remains to consider the region where the argument of the cumulant is bounded away from zero. By \eqref{eq:decomposition1}, $|\kappa_{L_1}(v)|\leq |a||v|+2\lambda(\{|z|>1\})\leq c_\eta|v|$ for $|v|>\eta$, where $c_\eta=|a|+2\lambda(\{|z|>1\})/\eta$. From here we obtain
	\begin{align*}
		&T\int_V\int_0^t\left|\kappa_{L_1}\left(\zeta A_T^{-1}\left(f_1(x)-f_2(x,T(t-u))\right)\right)\right|\\
		&\qquad{}\times\1\left(|\zeta|A_T^{-1}\left(f_1(x)-f_2(x,T(t-u))\right)>\eta\right)\,du\,\pi(dx)\\
		&\quad\leq c_\eta|\zeta|TA_T^{-1}\int_V\int_0^t\left(f_1(x)-f_2(x,T(t-u))\right)\\
		&\qquad{}\times\1\left(f_1(x)-f_2(x,T(t-u))>\eta A_T/|\zeta|\right)\,du\,\pi(dx)\\
		&\quad\leq c_\eta|\zeta|t\frac{T}{A_T}\int_V f_1(x)\1\left(f_1(x)>\eta A_T/|\zeta|\right)\,\pi(dx).
	\end{align*}
	
	If $\gamma\in(0,1)$, then $T/A_T\to0$. Since $f_1\in L^1(\pi)$, it follows that
	\begin{equation*}
		\frac{T}{A_T}\int_V f_1(x) \1\left(f_1(x)> \eta A_T/|\zeta|\right) \, \pi(dx) \leq\frac{T}{A_T}\int_Vf_1(x)\,\pi(dx)
		\to 0.
	\end{equation*}
	
	Suppose now that $\gamma\in[1,2)$. For all sufficiently large $T$,
	$\eta A_T/|\zeta|>1$, and hence
	\begin{align*}
		&c_\eta|\zeta|t\frac{T}{A_T} \int_Vf_1(x)\1\left(f_1(x) > \eta A_T/|\zeta| \right) \, \pi(dx)\\
		&\quad \leq c_\eta|\zeta|t\frac{T}{A_T} (\eta A_T / \ |\zeta|)^{1-\gamma-\varepsilon} \int_V f_1(x)^{\gamma+\varepsilon} \1(f_1(x)>1)\,\pi(dx) \to 0,
	\end{align*}
	since $T A_T^{-(\gamma+\varepsilon)} = T^{-\varepsilon/\gamma} k^\#(T)^{-(\gamma+\varepsilon)/\gamma} \to 0$. This completes the proof of \eqref{e:lemma:X1*toprove2}.
\end{proof}

Since $y^{\gamma-\varepsilon} \vee y^{\gamma+\varepsilon}$ equals $y^{\gamma-\varepsilon}$ for $y\leq1$ and $y^{\gamma+\varepsilon}$ for $y>1$, condition \eqref{eq:X1*:assump} is equivalent to
\begin{equation}\label{eq:X1*:assump:split}
	\int_V f_1(x)^{\gamma-\varepsilon}\1(f_1(x)\leq1)\,\pi(dx)<\infty
	\quad\text{and}\quad
	\int_V f_1(x)^{\gamma+\varepsilon}\1(f_1(x)>1)\,\pi(dx)<\infty.
\end{equation}
In particular, \eqref{eq:X1*:assump} implies $\int_V f_1(x)^\gamma\,\pi(dx)<\infty$, so that $\widetilde{\sigma}_{1,\gamma}$ is finite. Moreover, if \eqref{eq:X1*:assump} holds for some $\varepsilon>0$, then it holds for every smaller $\varepsilon$.

The first condition in \eqref{eq:X1*:assump:split} controls the contribution from small values of $f_1$. If $\gamma>1$, it follows from the standing assumption $f\in L^1(\pi\times\Leb)$. Indeed, we may assume that $\varepsilon<\gamma-1$. Then $\gamma-\varepsilon>1$, and hence
\begin{equation*}
	\int_V f_1(x)^{\gamma-\varepsilon}\1(f_1(x)\leq1)\,\pi(dx) \leq \int_V f_1(x)\,\pi(dx)<\infty.
\end{equation*}
For $\gamma\leq 1$, this condition does not follow from $f_1\in L^1(\pi)$, since $\pi$ need not be finite, and it must generally be imposed separately.

The second condition in \eqref{eq:X1*:assump:split} controls the contribution from large values of $f_1$. Suppose that Assumption~\Afour{} holds. For $0<v<1+\alpha$, we have $f_1(x)^v\leq f_1(x)^{1\vee v}$ whenever $f_1(x)>1$. Since $1\leq 1\vee v<1+\alpha$, \eqref{eq:f1-moments-alpha} gives
\begin{equation*}
	\int_V f_1(x)^v\1(f_1(x)>1)\,\pi(dx)
	\leq \int_V f_1(x)^{1\vee v}\,\pi(dx) < \infty.
\end{equation*}
Taking $v=\gamma+\varepsilon$, we conclude that if $\gamma<1+\alpha$, the second condition in \eqref{eq:X1*:assump:split} holds for every $\varepsilon\in(0,1+\alpha-\gamma)$.

\subsubsection{$(1+\alpha)$-stable limit}

Lemma~\ref{lemma:X1*:1} concerns a L\'evy seed with regularly varying tails of index $\gamma$, and under Assumption~\Afour{} its condition \eqref{eq:X1*:assump} requires $\gamma<1+\alpha$. We now turn to the complementary case, in which the L\'evy seed has a finite moment of order greater than $1+\alpha$. We first record an auxiliary result that identifies the stable cumulants arising below.

\begin{lemma}\label{lemma:stable-cumulant}
	Let $\alpha \in (0,1)$ and let $Q$ be a measure on $\R$ such that $0<\int_{\R}|z|^{1+\alpha}\,Q(dz)<\infty$ and $Q(\{0\})=0$. Put
	\begin{equation*}
		c^+\coloneqq\int_{(0,\infty)}z^{1+\alpha}\,Q(dz), \quad c^-\coloneqq\int_{(-\infty,0)}|z|^{1+\alpha}\,Q(dz),
	\end{equation*}
	and
	\begin{equation*}
		\kappa(v) \coloneqq \int_{\R}\left(e^{ivz}-1-ivz\right) \, Q(dz).
	\end{equation*}
	Then, for every $\zeta\in\R$,
	\begin{equation}\label{eq:int-kappa}
		(1+\alpha)\int_0^{\infty} \kappa(\zeta u)u^{-2-\alpha}\,du
		= -\widetilde{\sigma}^{1+\alpha}|\zeta|^{1+\alpha} \left(1-i\widetilde{\rho}\operatorname{sign}(\zeta) \tan\left(\frac{\pi(1+\alpha)}{2}\right)\right),
	\end{equation}
	where
	\begin{equation*}
		\widetilde{\sigma}^{1+\alpha} = -\frac{\Gamma(1-\alpha)}{\alpha}(c^++c^-) \cos\left(\frac{\pi(1+\alpha)}{2}\right)>0,
		\quad \widetilde{\rho} = \frac{c^+-c^-}{c^++c^-}.
	\end{equation*}
	Thus, the left-hand side in \eqref{eq:int-kappa} is the cumulant function of $\mS_{1+\alpha}(\widetilde{\sigma},\widetilde{\rho},0)$.
\end{lemma}

\begin{proof}
	For $\zeta\neq0$, Tonelli's theorem and the change of variables $v=|\zeta z|u$ give
	\begin{align*}
		\int_0^{\infty} |\kappa(\zeta u)|u^{-2-\alpha}\,du &\leq \int_{\R}\int_0^{\infty}\left|e^{i\zeta uz}-1-i\zeta uz\right|u^{-2-\alpha}\,du\,Q(dz) \\
		&=|\zeta|^{1+\alpha} \left(\int_{\R}|z|^{1+\alpha} \,Q(dz)\right) \int_0^{\infty} \left|e^{iv}-1-iv\right| v^{-2-\alpha} \,dv<\infty,
	\end{align*}
	where the finiteness follows from $|e^{iv}-1-iv|\leq c(v^2\wedge v)$ and $\alpha\in(0,1)$. Set
	\begin{equation*}
		I(\zeta)\coloneqq\int_0^{\infty} \left(e^{i\zeta v}-1-i\zeta v\right)v^{-2-\alpha}\,dv.
	\end{equation*}
	Splitting the integral over $z$ into the regions $z>0$ and $z<0$ and using the change of variables $v=|z|u$, we obtain
	\begin{equation*}
		(1+\alpha)\int_0^{\infty} \kappa(\zeta u)u^{-2-\alpha}\,du=(1+\alpha)\left(c^+I(\zeta)+c^-\overline{I(\zeta)}\right).
	\end{equation*}
	For $\zeta>0$, by \cite[Formulas~3.761.4 and 3.761.9]{GradshteynRyzhik2015} we obtain
	\begin{equation*}
		I(\zeta)=-\frac{\zeta^{1+\alpha}}{\alpha(1+\alpha)}\int_0^{\infty} e^{iv}v^{-\alpha}\,dv=-\frac{\Gamma(1-\alpha)}{\alpha(1+\alpha)}\zeta^{1+\alpha}e^{i\pi(1-\alpha)/2}=\frac{\Gamma(1-\alpha)}{\alpha(1+\alpha)}\zeta^{1+\alpha}e^{-i\pi(1+\alpha)/2}.
	\end{equation*}
	For $\zeta<0$, we have $I(\zeta)=\overline{I(|\zeta|)}$. Therefore,
	\begin{align*}
		&(1+\alpha)\int_0^{\infty} \kappa(\zeta u)u^{-2-\alpha}\,du \\
		&\quad =\frac{\Gamma(1-\alpha)}{\alpha}|\zeta|^{1+\alpha}\left[(c^++c^-)\cos\left(\frac{\pi(1+\alpha)}{2}\right)-i\operatorname{sign}(\zeta)(c^+-c^-)\sin\left(\frac{\pi(1+\alpha)}{2}\right)\right].
	\end{align*}
	The result now follows from the definitions of $\widetilde{\sigma}$ and $\widetilde{\rho}$.
\end{proof}

\begin{lemma}\label{lemma:X1*:2}
	Suppose that Assumption~\Aone{} holds and that Assumption~\Afour{} holds with $\alpha\in(0,1)$. Assume that $\E L=0$ and that, for some $r\in(1+\alpha,2]$,
	\begin{equation}\label{eq:X1-higher-moment}
		\int_{|z|>1}|z|^r\,\lambda(dz)<\infty.
	\end{equation}
	Then, as $T\to\infty$,
	\begin{equation*}
		\left\{ \frac{1}{T^{1/(1+\alpha)}\ell^\#(T)^{1/(1+\alpha)}}  X_1^*(Tt) \right\} \fdd \left\{S_{1+\alpha}^{(1)}(t)\right\},
	\end{equation*}
	where $\ell^\#$ is the de Bruijn conjugate of $1/\ell(x^{1/(1+\alpha)})$ and the limit $\left\{S_{1+\alpha}^{(1)}\right\}$ is a $(1+\alpha)$-stable L\'evy process such that $S_{1+\alpha}^{(1)}(1) \overset{d}{=} \mS_{1+\alpha}(\widetilde{\sigma}_{1,\alpha}, \widetilde{\rho}_1,0)$ with
	\begin{equation*}
		\widetilde{\sigma}_{1,\alpha} = \left( -\frac{\Gamma(1-\alpha)}{\alpha} (c_{1,\alpha}^++c_{1,\alpha}^-) \cos\left(\frac{\pi(1+\alpha)}2\right) \right)^{1/(1+\alpha)}, \quad \widetilde{\rho}_1=\frac{c_{1,\alpha}^+-c_{1,\alpha}^-}{c_{1,\alpha}^++c_{1,\alpha}^-},
	\end{equation*}
	and
	\begin{equation*}
		c_{1,\alpha}^-\coloneqq\int_{(-\infty,-1)}|z|^{1+\alpha}\,\lambda(dz),
		\quad c_{1,\alpha}^+\coloneqq\int_{(1,\infty)} z^{1+\alpha}\,\lambda(dz).
	\end{equation*}
\end{lemma}

\begin{proof}
	Let $A_T\coloneqq T^{1/(1+\alpha)}\ell^\#(T)^{1/(1+\alpha)}$. Condition \eqref{eq:X1-higher-moment} implies
	\begin{equation*}
		\int_{|z|>1}|z|\,\lambda(dz)<\infty, \quad \int_{|z|>1}|z|^{1+\alpha}\,\lambda(dz)<\infty.
	\end{equation*}
	In particular, $c_{1,\alpha}^-$ and $c_{1,\alpha}^+$ are finite. Furthermore, since $\E L=0$, $a+\int_{|z|>1}z\,\lambda(dz)=0$. It follows that
	\begin{equation*}
		\kappa_{L_1}(v) =\int_{|z|>1}(e^{ivz}-1-ivz)\,\lambda(dz).
	\end{equation*}
	For every $r\in[1,2]$, there exists $c_r>0$ such that 
	\begin{equation}\label{eq:eiubound}
		|e^{iu}-1-iu|\leq c_r|u|^r, \quad u\in\R.    
	\end{equation}
	Consequently, \eqref{eq:X1-higher-moment} gives
	\begin{equation}\label{eq:kappaL1-r-bound}
		|\kappa_{L_1}(v)| \leq c|v|^r, \quad v\in\R.
	\end{equation}
	Since $\int_{|z|>1}|z|\,\lambda(dz)<\infty$, \eqref{eq:kappaL1-r-bound} also holds with $r=1$.
	
	For $t\geq0$, write
	\begin{equation}\label{eq:X1-decomposition-alpha}
		X_1^*(Tt)=X_{1,1}^*(Tt) + X_{1,2}^*(Tt) - X_{1,3}^*(Tt)
	\end{equation}
	where
	\begin{align*}
		X_{1,1}^*(Tt) &\coloneqq\int_V\int_{-\infty}^0 F_{Tt}(x,s)\,\Lambda_1(dx,ds),\\
		X_{1,2}^*(Tt) &\coloneqq\int_V\int_0^{Tt} f_1(x)\,\Lambda_1(dx,ds),\\
		X_{1,3}^*(Tt) &\coloneqq\int_V\int_0^{Tt} f_2(x,Tt-s)\,\Lambda_1(dx,ds).
	\end{align*}
	We verify the Rajput--Rosiński conditions in \eqref{eq:rajros:gen} to show that these integrals are well defined. By using $f_2(x,Tt-s)\leq f_1(x)$, note first that
	\begin{align*}
		\int_V\int_{-\infty}^0F_{Tt}(x,s)\,ds\,\pi(dx) &= \int_V\int_0^{Tt}f_2(x,u)\,du\,\pi(dx) \leq Tt\int_Vf_1(x)\,\pi(dx)<\infty,\\
		\int_V \int_0^{Tt} f_1(x) \,ds\,\pi(dx) &= Tt\int_Vf_1(x)\,\pi(dx)<\infty,\\
		\int_V \int_0^{Tt} f_2(x,Tt-s) \,ds\,\pi(dx) &\leq Tt\int_Vf_1(x)\,\pi(dx)<\infty.
	\end{align*}
	Let $g$ denote any of the three integrands, extended by zero outside its integration domain. Since $\tau(z)=0$ for $\lambda_1$-almost every $z$ and $|\tau(zg)|\leq|zg|$,
	\begin{align*}
		&\int_V\int_{\R} \left| ag(x,s)+\int_{\R} \left(\tau(zg(x,s))-g(x,s)\tau(z)\right)\,\lambda_1(dz) \right|\,ds\,\pi(dx)\\
		&\quad\leq \left( |a|+\int_{\R}|z|\,\lambda_1(dz) \right) \int_V\int_{\R}|g(x,s)|\,ds\,\pi(dx)<\infty.
	\end{align*}
	The Gaussian condition is immediate because the Gaussian coefficient of $\Lambda_1$ is zero. Finally, using $1\wedge u^2\leq|u|$, we obtain
	\begin{align*}
		&\int_V\int_{\R}\int_{\R} \left(1\wedge|zg(x,s)|^2\right) \, \lambda_1(dz)\,ds\,\pi(dx)\\
		&\quad\leq \left(\int_{\R}|z|\,\lambda_1(dz)\right) \int_V\int_{\R}|g(x,s)|\,ds\,\pi(dx)<\infty.
	\end{align*}
	Thus, all three stochastic integrals in \eqref{eq:X1-decomposition-alpha} are well defined.
	
	\medskip
	
	We next show that $X_{1,1}^*(Tt)$ and $X_{1,3}^*(Tt)$ are negligible. By \eqref{eq:int-formula} and \eqref{eq:kappaL1-r-bound} for $r=1$,
	\begin{align*}
		\left|C\left(\zeta;\,A_T^{-1}X_{1,1}^*(Tt)\right)\right|
		&\leq c|\zeta|A_T^{-1}
		\int_V\int_{-\infty}^0F_{Tt}(x,s)\,ds\,\pi(dx),\\
		\left|C\left(\zeta;\,A_T^{-1}X_{1,3}^*(Tt)\right)\right|
		&\leq c|\zeta|A_T^{-1}
		\int_V\int_0^{Tt}f_2(x,Tt-s)\,ds\,\pi(dx).
	\end{align*}
	By the change of variables $u=Tt-s$ and \eqref{eq:Ftof2int}, the deterministic integrals on the right-hand sides are equal. Choose $\theta$ such that
	\begin{equation*}
		1-\alpha<\theta<\frac{1}{1+\alpha}.
	\end{equation*}
	By Tonelli's theorem, Assumption~\Aone{} and the inequality $a\wedge b\leq a^{\theta} b^{1-\theta}$, valid for $a,b>0$ and $\theta \in [0,1]$,
	\begin{align*}
		\int_0^{\infty} (f_2(x,u)-f_2(x,Tt+u))\,du &= \int_0^{\infty} (Tt\wedge v) f(x,v) \,dv\\
		&\leq (Tt f_1(x)) \wedge (c_1\, \omega_\delta(x) f_1(x))\\
		&\leq c_1^{1-\theta} T^{\theta} t^{\theta}\, \omega_\delta(x)^{1-\theta} f_1(x).
	\end{align*}
	Since $\theta>1-\alpha$, we have $\frac{1-\theta}{1+\delta}+1<1+\alpha$, and \eqref{eq:omega:moments} with $u=1-\theta$ and $v=1$ gives
	\begin{equation*}
		\int_V\omega_\delta(x)^{1-\theta}f_1(x)\,\pi(dx)<\infty.
	\end{equation*}
	Consequently,
	\begin{equation*}
		\max\left\{ \left|C\left(\zeta;\,A_T^{-1}X_{1,1}^*(Tt)\right)\right|, \, \left|C\left(\zeta;\,A_T^{-1}X_{1,3}^*(Tt)\right)\right| \right\} \leq c|\zeta|t^\theta\frac{T^\theta}{A_T} \int_V\omega_\delta(x)^{1-\theta}f_1(x)\,\pi(dx).
	\end{equation*}
	Since
	\begin{equation*}
		\frac{T^\theta}{A_T} = T^{\theta-\frac{1}{1+\alpha}} \ell^\#(T)^{-1/(1+\alpha)} \to 0,
	\end{equation*}
	we conclude that
	\begin{equation*}
		A_T^{-1}X_{1,1}^*(Tt) \overset{d}{\to} 0,  \quad A_T^{-1}X_{1,3}^*(Tt)\overset{d}{\to} 0.
	\end{equation*}
	
	\medskip
	
	It remains to establish the convergence of $X_{1,2}^*$. By the definition of $A_T$, $A_T^{1+\alpha}=T\ell^\#(T)$. Moreover, 
	\begin{equation*}
		T A_T^{-1-\alpha}\ell(A_T) = \frac{\ell(A_T)}{\ell^\#(T)} \to 1.
	\end{equation*}
	Combining this with the vague convergence in \eqref{assum-vague}, we obtain
	\begin{equation}\label{eq:scaled-pi-vague}
		T\widetilde{\pi}(A_T\,dy)\xrightarrow{v}\nu(dy),
	\end{equation}
	where $\nu((y,\infty))=y^{-1-\alpha}$ and $\nu(dy)=(1+\alpha)y^{-2-\alpha}\,dy$. 
	
	By \eqref{eq:int-formula},
	\begin{equation*}
		C\left(\zeta;\,A_T^{-1}X_{1,2}^*(Tt)\right) = Tt\int_V \kappa_{L_1}\left(\zeta A_T^{-1}f_1(x)\right) \, \pi(dx) =t\int_{(0,\infty)} \kappa_{L_1}(\zeta y)T \, \widetilde{\pi}(A_T\,dy).
	\end{equation*}
	Fix $\zeta\neq0$ and $0<\varepsilon<M<\infty$. Since $\kappa_{L_1}$ is continuous and $\nu$ has no atoms, the vague
	convergence in \eqref{eq:scaled-pi-vague} yields
	\begin{equation}\label{eq:X12-middle}
		T\int_{[\varepsilon,M]} \kappa_{L_1}(\zeta y) \, \widetilde{\pi}(A_T\,dy) \to \int_{[\varepsilon,M]}
		\kappa_{L_1}(\zeta y) \, \nu(dy).
	\end{equation}
	
	We next show that the contribution from a neighborhood of zero is
	negligible. By \eqref{eq:kappaL1-r-bound},
	\begin{equation*}
		T\int_{(0,\varepsilon)} \left|\kappa_{L_1}(\zeta y)\right| \, \widetilde{\pi}(A_T\,dy) \leq
		c|\zeta|^rT\int_{(0,\varepsilon)} y^r \, \widetilde{\pi}(A_T\,dy) = c|\zeta|^rT A_T^{-r} \int_{(0,A_T\varepsilon)}
		u^r \, \widetilde{\pi}(du).
	\end{equation*}
	Since $r>1+\alpha$, Karamata's theorem gives
	\begin{equation*}
		\int_{(0,x)}u^r \, \widetilde{\pi}(du) \sim \frac{1+\alpha}{r-1-\alpha} x^r\widetilde{\pi}((x,\infty)),\quad x\to\infty,
	\end{equation*}
	and therefore
	\begin{equation*}
		T A_T^{-r} \int_{(0,A_T\varepsilon)} u^r \, \widetilde{\pi}(du) \sim \frac{1+\alpha}{r-1-\alpha} T\varepsilon^r
		\widetilde{\pi}((A_T\varepsilon,\infty)) \to \frac{1+\alpha}{r-1-\alpha} \varepsilon^{r-1-\alpha}.
	\end{equation*}
	It follows that
	\begin{equation}\label{eq:X12-small}
		\lim_{\varepsilon\downarrow0}\limsup_{T\to\infty} T\int_{(0,\varepsilon)} \left|\kappa_{L_1}(\zeta y)\right|\,
		\widetilde{\pi}(A_T\,dy)=0.
	\end{equation}
	
	We now consider the contribution from $(M,\infty)$. By
	\eqref{eq:kappaL1-r-bound} for $r=1$,
	\begin{equation*}
		T\int_{(M,\infty)} \left|\kappa_{L_1}(\zeta y)\right| \, \widetilde{\pi}(A_T\,dy) \leq c|\zeta|T\int_{(M,\infty)}
		y\,\widetilde{\pi}(A_T\,dy) = c|\zeta|T A_T^{-1} \int_{(A_TM,\infty)} u\,\widetilde{\pi}(du).
	\end{equation*}
	Since $1+\alpha>1$, Karamata's theorem gives
	\begin{equation*}
		\int_{(x,\infty)}u\,\widetilde{\pi}(du) \sim \frac{1+\alpha}{\alpha} x\,\widetilde{\pi}((x,\infty)), \quad x\to\infty.
	\end{equation*}
	Hence,
	\begin{equation*}
		T A_T^{-1} \int_{(A_TM,\infty)} u\,\widetilde{\pi}(du) \sim \frac{1+\alpha}{\alpha} TM\widetilde{\pi}((A_TM,\infty)) \to \frac{1+\alpha}{\alpha}M^{-\alpha}.
	\end{equation*}
	Therefore,
	\begin{equation}\label{eq:X12-large}
		\lim_{M\to\infty}\limsup_{T\to\infty} T\int_{(M,\infty)} \left|\kappa_{L_1}(\zeta y)\right| \,\widetilde{\pi}(A_T\,dy)=0.
	\end{equation}
	
	Combining \eqref{eq:X12-middle}, \eqref{eq:X12-small}, and
	\eqref{eq:X12-large}, we conclude that
	\begin{equation*}
		C\left(\zeta;\,A_T^{-1}X_{1,2}^*(Tt)\right) \to t\int_0^\infty\kappa_{L_1}(\zeta y)\,\nu(dy).
	\end{equation*}
	Since $\nu(dy)=(1+\alpha)y^{-2-\alpha}\,dy$, Lemma \ref{lemma:stable-cumulant}, applied with $Q=\lambda_1$, shows that
	\begin{equation*}
		t \int_0^{\infty} \kappa_{L_1}(\zeta y)\,\nu(dy) = t\kappa_{\mS_{1+\alpha}(\widetilde{\sigma}_{1,\alpha}, \widetilde{\rho}_1, 0)}(\zeta).
	\end{equation*}
	
	For each $T$, the process $\{X_{1,2}^*(Tt)\}_{t\geq0}$ has stationary independent increments.
	Applying the preceding cumulant argument to each increment shows that
	\begin{equation*}
		\{A_T^{-1}X_{1,2}^*(Tt)\} \fdd \left\{S_{1+\alpha}^{(1)}(t)\right\}.
	\end{equation*}
	Together with the negligibility of $X_{1,1}^*$ and $X_{1,3}^*$, this completes the proof.
\end{proof}

\subsection{Small-jump component}

\subsubsection{$(1+\alpha)$-stable limit}

\begin{lemma}\label{lemma:X2*:1}
	Suppose that Assumption~\Aone{} holds and that Assumption~\Afour{} holds with $\alpha\in(0,1)$. Assume that the Blumenthal--Getoor index of $\lambda$ satisfies
	\begin{equation}\label{eq:BG:small}
		\beta_{BG} < 1+\alpha.
	\end{equation}
	Then, as $T \to \infty$,
	\begin{equation*}
		\left\{ \frac{1}{T^{1/(1+\alpha)} \ell^{\#}(T)^{1/(1+\alpha)}} X_2^*(Tt) \right\} \fdd \left\{ S_{1+\alpha}^{(2)}(t) \right\},
	\end{equation*}
	where $\ell^{\#}$ is the de Bruijn conjugate of $1/\ell(x^{1/(1+\alpha)})$, and the limit $\{S_{1+\alpha}^{(2)}\}$ is a $(1+\alpha)$-stable L\'evy process such that $S_{1+\alpha}^{(2)}(1) \overset{d}{=} \mS_{1+\alpha} \left(\widetilde{\sigma}_{2,\alpha}, \widetilde{\rho}_2, 0 \right)$ with
	\begin{equation*}
		\widetilde{\sigma}_{2,\alpha} = \left(-\frac{\Gamma(1-\alpha)}{\alpha} (c_{2,\alpha}^+ + c_{2,\alpha}^-) \cos\left(\frac{\pi(1+\alpha)}{2}\right) \right)^{1/(1+\alpha)}, \quad \widetilde{\rho}_2 = \frac{c_{2,\alpha}^+ - c_{2,\alpha}^-}{c_{2,\alpha}^- + c_{2,\alpha}^+},
	\end{equation*}
	and
	\begin{equation*}
		c_{2,\alpha}^- \coloneqq \int_{[-1,0)} |z|^{1+\alpha} \, \lambda(dz), \quad c_{2,\alpha}^+ \coloneqq \int_{(0,1]} z^{1+\alpha}\, \lambda(dz).
	\end{equation*}
\end{lemma}

\begin{proof}
	Let $A_T \coloneqq T^{1/(1+\alpha)} \ell^{\#}(T)^{1/(1+\alpha)}$. The proof follows that of Lemma \ref{lemma:X1*:2} with $\Lambda_1$ replaced by $\Lambda_2$. By \eqref{eq:BG:small} we may fix
	\begin{equation*}
		q \in \left( \max\{\beta_{BG},1\}, \, 1+\alpha \right),
	\end{equation*}
	so that $\int_{|z|\leq 1} |z|^{q} \, \lambda(dz) < \infty$, and hence also $c_{2,\alpha}^{\pm} < \infty$. Applying \eqref{eq:eiubound} with $r=2$ and $r=q$ in \eqref{eq:decomposition2} gives
	\begin{equation}\label{eq:kappaL2:bounds}
		\left| \kappa_{L_2}(v) \right| \leq c \left( v^{2} \wedge |v|^{q} \right), \quad v \in \R,
	\end{equation}
	the counterpart of \eqref{eq:kappaL1-r-bound}.
	
	As in Lemma \ref{lemma:X1*:2}, we make a decomposition
	\begin{equation*}
		X_2^*(Tt) = X_{2,1}^*(Tt) + X_{2,2}^*(Tt) - X_{2,3}^*(Tt),
	\end{equation*}
	with $X_{2,j}^*$ defined as $X_{1,j}^*$ in \eqref{eq:X1-decomposition-alpha} but with respect to $\Lambda_2$.
	
	Every measurable $g\geq0$ with $g\in L^q(\pi\times\Leb)$ is $\Lambda_2$-integrable. Indeed, the generating quadruple is $(0,0,\lambda_2,\pi)$, so the Gaussian condition in \eqref{eq:rajros:gen} is void. Since $\tau(z)=z$ on $\{|z|\leq1\}$ we have $\tau(zg)-g\tau(z) = -zg\1(|zg|>1)$. The first and third conditions in \eqref{eq:rajros:gen} follow from $|w|\1(|w|>1)\leq |w|^q$ and $1\wedge w^2\leq |w|^q$ for $1\leq q\leq2$, together with $\int_{|z|\leq1}|z|^q\,\lambda(dz)<\infty$. Let $g$ be any of the three integrands, extended by zero outside its integration domain. As in the proof of Lemma \ref{lemma:X1*:2}, we have $0\leq g(x,s)\leq f_1(x)$ and $\int_{\R}g(x,s)\,ds\leq Tt f_1(x)$. Hence, by \eqref{eq:f1-moments-alpha},
	\begin{equation*}
		\int_V\int_{\R}g(x,s)^q\,ds\,\pi(dx)
		\leq \int_V f_1(x)^{q-1}\int_{\R}g(x,s)\,ds\,\pi(dx)
		\leq Tt\int_V f_1(x)^q\,\pi(dx)<\infty.
	\end{equation*}
	Thus, all three stochastic integrals are well defined.
	
	Fix $\zeta \in \R$ and $t>0$. By \eqref{eq:int-formula} and \eqref{eq:kappaL2:bounds},
	\begin{align}
		\left| C\left( \zeta;\, A_T^{-1} X_{2,1}^*(Tt) \right) \right|
		&\leq \int_V \int_{-\infty}^0 \left| \kappa_{L_2}
		\left( \frac{\zeta}{A_T} F_{Tt}(x,s) \right) \right| \,ds \,
		\pi(dx)\notag\\
		&\leq \frac{c|\zeta|^{q}}{A_T^{q}} \int_V \int_0^{\infty}
		\left( f_2(x,u) - f_2(x,Tt+u) \right)^{q} \,du \, \pi(dx),
		\label{eq:X21:cumulant:bound}\\
		\left| C\left( \zeta;\, A_T^{-1} X_{2,3}^*(Tt) \right) \right|
		&\leq \int_V \int_0^{Tt} \left| \kappa_{L_2}
		\left( \frac{\zeta}{A_T} f_2(x,Tt-s) \right) \right| \,ds \,
		\pi(dx)\notag\\
		&\leq \frac{c|\zeta|^{q}}{A_T^{q}} \int_V \int_0^{Tt}
		f_2(x,u)^{q} \, du \, \pi(dx).
		\label{eq:X23:cumulant:bound}
	\end{align}
	Since $f_2(x,\cdot)$ is nonincreasing and nonnegative with $f_2(x,0) = f_1(x)$, we have $0 \leq f_2(x,u) - f_2(x,Tt+u) \leq f_1(x)$ and $0 \leq f_2(x,u) \leq f_1(x)$, and therefore, by bounding the first
	factor by $f_1(x)^{q-1}$, we get
	\begin{equation*}
		\begin{aligned}
			\left( f_2(x,u) - f_2(x,Tt+u) \right)^{q} &\leq f_1(x)^{q-1} \left( f_2(x,u) - f_2(x,Tt+u) \right),\\
			f_2(x,u)^{q} &\leq f_1(x)^{q-1} f_2(x,u) .
		\end{aligned}
	\end{equation*}
	Integrating over $u$, the first inequality together with \eqref{eq:Ftof2int} gives
	\begin{align*}
		\int_0^{\infty} \left( f_2(x,u) - f_2(x,Tt+u) \right)^{q}\, du
		&\leq f_1(x)^{q-1} \int_0^{\infty} \left( f_2(x,u) - f_2(x,Tt+u) \right) \, du\\
		&= f_1(x)^{q-1} \int_0^{Tt} f_2(x,u) \, du,
	\end{align*}
	while the second gives
	\begin{equation*}
		\int_0^{Tt} f_2(x,u)^{q}\, du \leq f_1(x)^{q-1} \int_0^{Tt} f_2(x,u) \, du.
	\end{equation*}
	Thus the two integrals in
	\eqref{eq:X21:cumulant:bound} and \eqref{eq:X23:cumulant:bound} are
	both bounded by the same quantity. By Tonelli's theorem and Assumption~\Aone{},
	\begin{equation*}
		\int_0^{Tt} f_2(x,u)\,du = \int_0^{\infty} (Tt\wedge v)f(x,v)\,dv \leq (Tt f_1(x))\wedge(c_1\, \omega_\delta(x) f_1(x)).
	\end{equation*}
	Consequently,
	\begin{align*}
		&\max\left\{ \left|C\left(\zeta;\,A_T^{-1}X_{2,1}^*(Tt)\right)\right|, \, \left|C\left(\zeta;\,A_T^{-1}X_{2,3}^*(Tt)\right)\right| \right\} \\
		&\quad\leq \frac{c|\zeta|^q}{A_T^q} \int_V f_1(x)^{q-1} \int_0^{Tt} f_2(x,u)\,du\,\pi(dx)\\
		&\quad\leq \frac{c|\zeta|^q}{A_T^q} \int_V f_1(x)^q \left(Tt\wedge c_1\, \omega_\delta(x)\right)\,\pi(dx).
	\end{align*}
	
	It remains to show that the right-hand side tends to $0$. Fix
	\begin{equation}\label{eq:vartheta:choice}
		\vartheta \in \left( q-\alpha, \, \frac{q}{1+\alpha} \right) .
	\end{equation}
	Note that $0<\vartheta<1$, since $q-\alpha>1-\alpha>0$ and $q/(1+\alpha)<1$. Using $a \wedge b \leq a^{\vartheta} b^{1-\vartheta}$, valid for $a,b>0$ and $\vartheta \in [0,1]$, we obtain
	\begin{equation*}
		\int_V f_1(x)^q \left(Tt\wedge c_1\, \omega_\delta(x)\right)\,\pi(dx) \leq c_1^{1-\vartheta}(Tt)^{\vartheta} \int_V \omega_\delta(x)^{1-\vartheta} f_1(x)^{q}\,\pi(dx).
	\end{equation*}
	The integral on the right is finite by \eqref{eq:omega:moments} with $u=1-\vartheta$ and $v=q>1$. Indeed, the condition $\frac{1-\vartheta}{1+\delta}+q<1+\alpha$ is equivalent to $\vartheta>1-(1+\delta)(1+\alpha-q)$, and by \eqref{eq:vartheta:choice} and $q<1+\alpha$ we have $\vartheta>q-\alpha=1-(1+\alpha-q)\geq1-(1+\delta)(1+\alpha-q)$. We thus arrive at
	\begin{align*}
		&\max \left\{ \left| C\left( \zeta;\, A_T^{-1} X_{2,1}^*(Tt) \right) \right|, \, \left| C\left( \zeta;\, A_T^{-1} X_{2,3}^*(Tt) \right) \right| \right\} \\
		&\quad \leq c |\zeta|^{q} c_1^{1-\vartheta} \, t^{\vartheta} \, T^{\vartheta - \frac{q}{1+\alpha}} \, \ell^{\#}(T)^{-\frac{q}{1+\alpha}} \int_V \omega_\delta(x)^{1-\vartheta} f_1(x)^{q} \, \pi(dx) .
	\end{align*}
	The right-hand side tends to $0$ as $T \to \infty$ and hence for $t \geq 0$
	\begin{equation*}
		A_T^{-1} X_{2,1}^*(Tt) \overset{d}{\to} 0, \quad
		A_T^{-1} X_{2,3}^*(Tt) \overset{d}{\to} 0.
	\end{equation*}
	The increment argument of Lemma \ref{lemma:X1*:2} applies to $X^*_{2,2}$. It reduces the finite-dimensional convergence to
	\begin{equation*}
		t\int_{(0,\infty)} \kappa_{L_2}(\zeta y) \, T\widetilde{\pi}(A_T \, dy) \to t\int_0^{\infty} \kappa_{L_2}(\zeta y) \, \nu(dy), \quad \zeta\in\R.
	\end{equation*}
	Indeed, fix $0<\varepsilon<M<\infty$. On $[\varepsilon,M]$, this follows from \eqref{eq:scaled-pi-vague}, as in \eqref{eq:X12-middle}. For the remaining parts, we use \eqref{eq:kappaL2:bounds}. Since $q<1+\alpha<2$, Karamata's theorem and $T A_T^{-1-\alpha}\ell(A_T)\to1$ give
	\begin{align*}
		\limsup_{T\to\infty} T\int_{(0,\varepsilon)} |\kappa_{L_2}(\zeta y)| \, \widetilde{\pi}(A_T \, dy)
		&\leq c\zeta^2 \limsup_{T\to\infty} T A_T^{-2}\int_{(0,A_T\varepsilon)} u^2 \, \widetilde{\pi}(du)\\
		&= c\zeta^2 \frac{1+\alpha}{1-\alpha}\varepsilon^{1-\alpha},\\
		\limsup_{T\to\infty} T\int_{(M,\infty)} |\kappa_{L_2}(\zeta y)| \, \widetilde{\pi}(A_T \, dy)
		&\leq c|\zeta|^q \limsup_{T\to\infty} T A_T^{-q}\int_{(A_T M,\infty)} u^q \, \widetilde{\pi}(du)\\
		&= c|\zeta|^q \frac{1+\alpha}{1+\alpha-q}M^{q-1-\alpha}.
	\end{align*}
	Both bounds tend to zero as $\varepsilon \downarrow 0$ and $M \to \infty$.
	
	Finally, Lemma \ref{lemma:stable-cumulant}, applied with $Q=\lambda_2$, gives
	\begin{equation*}
		\int_0^{\infty} \kappa_{L_2}(\zeta y) \, \nu(dy) = \kappa_{\mS_{1+\alpha}(\widetilde{\sigma}_{2,\alpha}, \widetilde{\rho}_2, 0)}(\zeta).
	\end{equation*}
	
\end{proof}

\subsubsection{$\beta$-stable limit}

The process $Z_{\alpha,\beta}$ in Proposition~\ref{prop:Zbeta} is defined through the kernel $y^\delta G_t(y,w)$, where $G_t$ is given by \eqref{eq:Gt:def}. For the small-jump limit, we take $\psi$ from Assumption~\Athree{}. We first prove Proposition~\ref{prop:Zbeta}, using Lemma~\ref{lemma:psi:Gt}. Lemma~\ref{lemma:X2*:2} then gives the $\beta$-stable limit of the small-jump component, using Lemma~\ref{lemma:bothcases}.

\begin{proof}[Proof of Proposition \ref{prop:Zbeta}]
	By Lemma~\ref{lemma:psi:Gt}(ii), the function $(y,w)\mapsto y^\delta G_t(y,w)$ belongs to $L^\beta(\nu_\delta\times\Leb)$ for every $t\geq0$. Hence the stochastic integral in \eqref{eq:Zalphabeta} is well defined by \cite[Proposition~3.8]{rajput1989spectral}.
	
	Moreover, for $0\leq t_1<\cdots<t_m$ and $\zeta_1,\dots,\zeta_m\in\R$,
	\begin{align}\label{eq:Z:cumulant}
		&C\left(\zeta_1,\dots,\zeta_m; \, (Z_{\alpha,\beta}(t_1), \dots, Z_{\alpha,\beta}(t_m)) \right) \notag\\
		&\quad= \int_0^\infty\int_\R
		\kappa_{\mS_\beta(\sigma_0,\rho_0,0)} \left(\sum_{j=1}^m\zeta_j\,y^{\delta}\,G_{t_j}(y,w)\right)\,dw\,\nu_\delta(dy).
	\end{align}
	By homogeneity of $\kappa_{\mS_\beta(\sigma_0,\rho_0,0)}$, the finite-dimensional distributions are $\beta$-stable. Taking $m=1$ and $t_1=1$ in \eqref{eq:Z:cumulant} gives the stated distribution of $Z_{\alpha,\beta}(1)$, since $y^\delta G_1(y,w)\geq0$. We have $c_{\psi,\beta}<\infty$ by Lemma~\ref{lemma:psi:Gt}(ii), and $c_{\psi,\beta}>0$ because, for $0<w<1/2$,
	\begin{equation*}
		G_1(y,w)=y\left(1-\psi\left(\frac{1-w}{y}\right)\right)\geq y\left(1-\psi\left(\frac{1}{2y}\right)\right),
	\end{equation*}
	which is positive for all sufficiently small $y>0$ since $\psi(v) \to 0$ as $v \to \infty$, and $\nu_\delta$ has a positive density on $(0,\infty)$. Stationarity of the increments follows from
	\begin{equation*}
		G_{t+h}(y,w)-G_h(y,w)=G_t(y,w-h), \quad t,h\geq0.
	\end{equation*}
	
	For every $c>0$, $(cy)^{\delta}G_{ct}(cy,cw) = c^{1+\delta}\, y^{\delta} G_t(y,w)$, and the control measure satisfies
	\begin{equation*}
		(\nu_\delta\times\Leb)(cB) = c^{-\alpha_\delta}(\nu_\delta \times \Leb)(B),
	\end{equation*}
	for every Borel set $B\subset (0,\infty) \times \R$. Since the cumulant function is homogeneous, these two scaling relations imply
	\begin{equation*}
		\{Z_{\alpha,\beta}(ct)\} \overset{\mathrm{fdd}}{=} \left\{ c^{1+\delta-\alpha_\delta/\beta}Z_{\alpha,\beta}(t) \right\}.
	\end{equation*}
	Hence, $\{Z_{\alpha,\beta}(t)\}$ is self-similar with index
	$H_{\beta}=1+\delta-\alpha_\delta/\beta$.
	
	Finally, by \eqref{eq:H:order} and $\beta > 1+\alpha$, we have $H_\beta > 1/\beta$. If $Z_{\alpha,\beta}$ had independent increments, stationarity of the increments and the distribution of $Z_{\alpha,\beta}(1)$ would give $Z_{\alpha,\beta}(2) \overset{d}{=} 2^{1/\beta} Z_{\alpha,\beta}(1)$. Self-similarity gives $Z_{\alpha,\beta}(2) \overset{d}{=} 2^{H_\beta} Z_{\alpha,\beta}(1)$. Since $Z_{\alpha,\beta}(1)$ is nondegenerate, this would require $H_\beta = 1/\beta$. Thus, the increments are not independent.
\end{proof}

\begin{lemma}\label{lemma:X2*:2}
	Suppose that Assumptions~\Atwo{}, \Athree{}, \Afour{} and~\Asix{} hold with $\alpha\in(0,1)$ and $\beta\in(1+\alpha,2)$ satisfying $\delta\beta<\alpha_\delta$. Then, as $T \to \infty$,
	\begin{equation*}
		\left\{ \frac{1}{T^{H_\beta}\ell(T^{1+\delta})^{1/\beta}}X_2^*(Tt) \right\} \fdd \left\{ Z_{\alpha,\beta}(t) \right\},
	\end{equation*}
	where $Z_{\alpha,\beta}$ is defined as in Theorem~\ref{thm:beta-stable}.
\end{lemma}

\begin{proof}
	Let $A_T = T^{H_\beta}\ell(T^{1+\delta})^{1/\beta}$ and let $0 \leq t_1 < \cdots < t_m$ and $\zeta_1,\dots,\zeta_m \in \R$. By the Cram\'er--Wold theorem, it is enough to prove that
	\begin{equation*}
		\sum_{j=1}^m \zeta_j A_T^{-1} X_2^*(Tt_j)
		\overset{d}{\to} \sum_{j=1}^m \zeta_j Z_{\alpha,\beta}(t_j).
	\end{equation*}
	
	By \eqref{eq:int-formula} and after the change of variables $s = Tw$, we get
	\begin{align*}
		C_T &:= C\left(\zeta_1,\dots,\zeta_m;\,
		\left(A_T^{-1}X_2^*(Tt_1),\dots,A_T^{-1}X_2^*(Tt_m)\right)\right) \\
		&= T \int_V \int_{\R}
		\kappa_{L_2}\left(\frac{T^{1+\delta}}{A_T}
		\frac{1}{T^{1+\delta}} \sum_{j=1}^m \zeta_j F_{Tt_j}(x,Tw)\right)
		\,dw\,\pi(dx).
	\end{align*}
	
	The argument of $\kappa_{L_2}$ is the product of the deterministic scaling factor $T^{1+\delta}/A_T$ and the function $v_T(x,w)$ from \eqref{e:proof:vT}. Define
	\begin{equation*}
		\Psi_T(u) := \frac{\kappa_{L_2}\left((T^{1+\delta}/A_T)u\right)}
		{(T^{1+\delta}/A_T)^\beta}, \quad u \in \R.
	\end{equation*}
	Since $T(T^{1+\delta}/A_T)^\beta = T^{1+\alpha_\delta}/\ell(T^{1+\delta})$, we have
	\begin{equation*}
		C_T = \frac{T^{1+\alpha_\delta}}{\ell(T^{1+\delta})}
		\int_V \int_{\R} \Psi_T(v_T(x,w))\,dw\,\pi(dx).
	\end{equation*}
	Note also that $T^{1+\delta}/A_T = T^{\alpha_\delta/\beta}\ell(T^{1+\delta})^{-1/\beta} \to \infty$ since $\alpha_\delta > 0$ and $\ell$ is slowly varying.
	
	We now verify that $\Psi_T$ and $\kappa_{\mS_\beta(\sigma_0,\rho_0,0)}$, with $\sigma_0$ and $\rho_0$ given by \eqref{eq:X2beta:parameters}, satisfy the hypotheses of Lemma \ref{lemma:bothcases}. By Assumption \Asix{} (see \cite[(41)--(42)]{philippe2014contemporaneous}, \cite[Theorem 4.15]{bismut1983calcul}), we have
	\begin{align}
		\lim_{h \downarrow 0} h\,\kappa_{L_2}\left(h^{-1/\beta}\zeta\right)
		&= \kappa_{\mS_\beta(\sigma_0,\rho_0,0)}(\zeta), \quad \zeta \in \R,
		\label{eq:kappaL2:stable-limit}\\
		|\kappa_{L_2}(\zeta)| &\leq c|\zeta|^\beta, \quad \zeta \in \R.
		\label{eq:kappaL2:stable-bound}
	\end{align}
	By \eqref{eq:kappaL2:stable-bound}, $|\Psi_T(u)| \leq c|u|^\beta$, which is \eqref{eq:key:bound}.
	
	Next we verify \eqref{eq:key:unif}. Since
	\begin{equation*}
		\Psi_T(-u) = \overline{\Psi_T(u)}, \quad
		\kappa_{\mS_\beta(\sigma_0,\rho_0,0)}(-u)
		= \overline{\kappa_{\mS_\beta(\sigma_0,\rho_0,0)}(u)},
	\end{equation*}
	it suffices to prove uniform convergence on $[0,K]$ for every $K > 0$. Fix $K > 0$ and $0 < \eta < K$. By homogeneity, $|\kappa_{\mS_\beta(\sigma_0,\rho_0,0)}(u)| \leq c|u|^\beta$, so \eqref{eq:key:bound} gives
	\begin{equation*}
		\sup_{0 \leq u \leq \eta}
		\left|\Psi_T(u) - \kappa_{\mS_\beta(\sigma_0,\rho_0,0)}(u)\right|
		\leq c\eta^\beta.
	\end{equation*}
	
	To handle $\eta \leq u \leq K$, note that
	\begin{equation*}
		\left|\Psi_T(u) - \kappa_{\mS_\beta(\sigma_0,\rho_0,0)}(u)\right|
		= u^\beta \left|
		\left(\frac{T^{1+\delta}u}{A_T}\right)^{-\beta}
		\kappa_{L_2}\left(\frac{T^{1+\delta}u}{A_T}\right)
		- \kappa_{\mS_\beta(\sigma_0,\rho_0,0)}(1)
		\right|.
	\end{equation*}
	Since $\eta T^{1+\delta}/A_T \to \infty$, \eqref{eq:kappaL2:stable-limit} yields
	\begin{align*}
		\sup_{\eta \leq u \leq K}
		\left|\Psi_T(u) - \kappa_{\mS_\beta(\sigma_0,\rho_0,0)}(u)\right|
		&\leq K^\beta \sup_{\eta T^{1+\delta}/A_T \leq v \leq K T^{1+\delta}/A_T}
		\left|v^{-\beta}\kappa_{L_2}(v) - \kappa_{\mS_\beta(\sigma_0,\rho_0,0)}(1)\right| \\
		&\leq K^\beta \sup_{v \geq \eta T^{1+\delta}/A_T}
		\left|v^{-\beta}\kappa_{L_2}(v) - \kappa_{\mS_\beta(\sigma_0,\rho_0,0)}(1)\right|
		\to 0.
	\end{align*}
	
	Combining the estimates on the two regions and using conjugacy, we obtain
	\begin{equation*}
		\limsup_{T \to \infty} \sup_{|u| \leq K}
		\left|\Psi_T(u) - \kappa_{\mS_\beta(\sigma_0,\rho_0,0)}(u)\right|
		\leq c\eta^\beta.
	\end{equation*}
	Since $\eta > 0$ is arbitrary, letting $\eta \downarrow 0$ yields the desired local uniform convergence \eqref{eq:key:unif}.
	
	Finally, since $\beta > 1$, the function $\kappa_{\mS_\beta(\sigma_0,\rho_0,0)}(u) = -\sigma_0^\beta |u|^\beta \left(1 - i\rho_0\operatorname{sign}(u)\tan(\pi\beta/2)\right)$ is continuously differentiable, and hence Lipschitz continuous on bounded intervals.
	
	Lemma \ref{lemma:bothcases} therefore applies and gives
	\begin{equation*}
		C_T \to \int_0^\infty \int_{\R}
		\kappa_{\mS_\beta(\sigma_0,\rho_0,0)}
		\Bigg(\sum_{j=1}^m \zeta_j y^\delta G_{t_j}(y,w)\Bigg)
		\,dw\,\nu_\delta(dy), \quad T \to \infty.
	\end{equation*}
	By \eqref{eq:Z:cumulant}, the right-hand side is the joint cumulant $C\left(\zeta_1,\dots,\zeta_m;\,(Z_{\alpha,\beta}(t_1),\dots,Z_{\alpha,\beta}(t_m))\right)$. L\'evy's continuity theorem then gives the desired convergence in distribution of the linear combination, which completes the proof.
\end{proof}

\subsection{Gaussian component}\label{subsec:gaussian}

Recall that $\Lambda_3$ is the Gaussian L\'evy basis with generating quadruple $(0,b,0,\pi)$. Hence, the L\'evy seed $L_3$ is a centered normal random variable with $\Var(L_3)=b$ and $\kappa_{L_3}(\zeta)=-\frac{\zeta^2}{2}b$. The limit of $X_3^*$ is a direct consequence of Proposition~\ref{prop:int-variance}.

\begin{lemma}\label{lemma:X3*}
	Suppose that Assumptions~\Atwo[2]{}, \Athree{} and~\Afour{} hold with $\alpha\in(0,1)$ and $2\delta<\alpha_\delta$. Then, as $T\to\infty$,
	\begin{equation*}
		\left\{ \frac{X_3^*(Tt)}{T^{H_2}\ell(T^{1+\delta})^{1/2}} \right\}
		\fdd
		\left\{ \widetilde{\sigma}_\psi B_{H_2}(t) \right\},
	\end{equation*}
	where $\widetilde{\sigma}_\psi$ and $B_{H_2}$ are defined as in Theorem~\ref{thm:fBMcase}.
\end{lemma}

\begin{proof}
	Let $A_T=T^{H_2}\ell(T^{1+\delta})^{1/2}$. Applying Proposition~\ref{prop:int-variance} to $X_3$ and using the slow variation of $\ell$, we obtain, for every $t>0$,
	\begin{equation*}
		\frac{\Var(X_3^*(Tt))}{A_T^2}
		\longrightarrow b\,c_\psi\,t^{2H_2},
		\quad T\to\infty.
	\end{equation*}
	
	Since $X_3^*(0)=0$ and $X_3^*$ has stationary increments,
	\begin{equation*}
		\Cov(X_3^*(t),X_3^*(s))
		= \frac{1}{2}\left(\Var(X_3^*(t))+\Var(X_3^*(s))-\Var(X_3^*(|t-s|))\right),
		\quad s,t\geq0.
	\end{equation*}
	The variance limit also holds at $t=0$. Hence, for every $s,t\geq0$,
	\begin{equation*}
		\Cov\left(\frac{X_3^*(Tt)}{A_T},\frac{X_3^*(Ts)}{A_T}\right)
		\longrightarrow \frac{b\,c_\psi}{2}
		\left(t^{2H_2}+s^{2H_2}-|t-s|^{2H_2}\right),
		\quad T\to\infty.
	\end{equation*}
	The limit on the right is the covariance of $\widetilde{\sigma}_\psi B_{H_2}$. Since $X_3^*$ is centered Gaussian, convergence of the covariances gives the claimed convergence of the finite-dimensional distributions.
\end{proof}

\subsection{Proofs of the main results}

\begin{proof}[\bfseries Proof of Theorem \ref{thm:BMcase}]
	By applying the same argument as in the proof of Lemma \ref{lemma:X1*:1}, it suffices to prove that, for every $t>0$,
	\begin{align}
		T^{-1/2} \Delta X^*_{1}(Tt) &\overset{d}{\to} 0, \label{e:thm:BMtoprove1}\\
		T^{-1/2} \Delta X^*_{2}(Tt) &\overset{d}{\to} \widetilde{\sigma} B(t), \notag
	\end{align}
	where
	\begin{equation*}
		\Delta X^*_{1}(Tt) \coloneqq \int_V \int_{-\infty}^{0} F_{Tt}(x,s)\,
		\Lambda(dx,ds),
		\quad
		\Delta X^*_{2}(Tt) \coloneqq \int_V \int_{0}^{Tt} F_{Tt}(x,s)\,
		\Lambda(dx,ds).
	\end{equation*}
	
	Since $\Var(L)<\infty$ and $\E L=0$, the cumulant function of $L$ can be written as
	\begin{equation*}
		\kappa_L(\zeta) = -\frac{b}{2}\zeta^2 + \int_{\R} \left( e^{i\zeta z} - 1 - i\zeta z \right) \, \lambda(dz),
	\end{equation*}
	and $|e^{iu}-1-iu|\leq u^2/2$ together with $\Var(L) = b + \int_{\R} z^2\,\lambda(dz)$ gives
	\begin{equation}\label{eq:kappaL}
		|\kappa_L(\zeta)| \leq \tfrac{1}{2} \Var(L)\, \zeta^2, \quad \zeta\in\R .
	\end{equation}
	
	We start with the proof of \eqref{e:thm:BMtoprove1}. Fix $\zeta\in\R$. By \eqref{eq:int-formula}, \eqref{eq:kappaL} and
	the substitution $u=-s$,    
	\begin{align*}
		\left |C \left( \zeta ; \, T^{-1/2} \Delta X^*_{1}(Tt)\right) \right | &\leq \frac{1}{2} \Var(L) \zeta^2 T^{-1} \int_V \int_{-\infty}^{0} F_{Tt}(x,s)^2 \, ds \, \pi(dx),\\
		&= \frac{1}{2} \Var(L) \zeta^2 T^{-1} \int_V \int_{0}^{\infty} \left ( f_2(x, s) - f_2(x, Tt + s) \right )^2 \, ds \, \pi(dx).
	\end{align*}
	Since $f_2(x,\cdot)$ is nonincreasing with $f_2(x,0)=f_1(x)$ and $f_2(x,u)\to0$ as $u\to\infty$, we have $0\leq f_2(x,u)-f_2(x,Tt+u) \leq f_1(x)$. Now by using \eqref{eq:Ftof2int}, we get    
	\begin{equation*}
		T^{-1} \int_{0}^{\infty} \left ( f_2(x, s) - f_2(x, Tt + s) \right )^2\, ds \leq t f_1(x) \frac{1}{Tt} \int_0^{Tt} f_2(x,u)\,du.
	\end{equation*}
	The Ces\`aro mean on the right is bounded by $f_1(x)$ and tends to $0$ as $T\to\infty$, because $f_2(x,u)\to0$. Thus 
	\begin{equation*}
		T^{-1} \int_{0}^{\infty} \left ( f_2(x, s) - f_2(x, Tt + s) \right )^2\, ds \to 0,
	\end{equation*}
	pointwise on $\{f_1<\infty\}$, which has full $\pi$-measure. Moreover, it is bounded by $t f_1^2\in L^1(\pi)$. The dominated convergence theorem now gives \eqref{e:thm:BMtoprove1}.
	
	For $\Delta X^*_{2}(Tt)$, we have
	\begin{equation*}
		C \left( \zeta ; \, T^{-1/2} \Delta X^*_{2}(Tt) \right) = \int_V \int_{0}^{Tt} \kappa_L \left (\zeta T^{-1/2} F_{Tt}(x,s) \right ) \, ds \, \pi(dx).
	\end{equation*}
	For $v\neq0$ put $h(v) \coloneqq -2\kappa_L(v)/(\Var(L)\,v^2)$ and $h(0)\coloneqq1$. Then
	\begin{align*}
		C\left(\zeta;\,T^{-1/2}\Delta X^*_{2}(Tt)\right)&=-\tfrac{1}{2}\Var(L)\zeta^2\int_V\int_0^t h\left(\zeta T^{-1/2}\left(f_1(x)-f_2(x,T(t-u))\right)\right)\\
		&\qquad \times\left(f_1(x)-f_2(x,T(t-u))\right)^2\,du\,\pi(dx).
	\end{align*}
	Since $\kappa_L(\zeta) = -\frac{1}{2} \Var(L) \zeta^2 + o(\zeta^2)$ as $\zeta \to 0$, we have $-2\kappa_L(\zeta)/(\Var(L) \zeta^2) \to 1$ as $\zeta \to 0$. Thus, $h(v)\to1$ as $v\to 0$. Since
	\begin{equation*}
		T^{-1/2} F_{Tt}(x,Tu) = T^{-1/2} \left( f_1(x) - f_2(x, T(t-u))\right) \to 0,
	\end{equation*}
	we conclude that for $\pi$-almost every $x\in V$, $u\in[0,t]$ and $\zeta \in \R$
	\begin{equation*}
		h \left( \zeta T^{-1/2} \left(f_1(x) - f_2(x,T(t-u))\right) \right) \to 1, \quad \text{ as } T \to \infty.
	\end{equation*}
	Together with $f_2(x,T(t-u))\to 0$ for $\pi$-almost every $x$ and every $u\in[0,t]$, this shows that the integrand converges to $f_1(x)^2$. Moreover, by \eqref{eq:kappaL}
	\begin{equation*}
		\left| \int_{0}^{t} h \left( \zeta T^{-1/2} \left(f_1(x) - f_2(x,T(t-u))\right) \right) \left( f_1(x) - f_2(x, T(t-u))\right)^2 \, du \right| \leq t f_1(x)^2.
	\end{equation*}
	Since $f_1 \in L^2(\pi)$, the right-hand side is integrable with respect to $\pi$ and by the dominated convergence theorem
	\begin{equation*}
		C \left( \zeta ; \, T^{-1/2} \Delta X^*_{2}(Tt) \right) \to - \frac{1}{2} \Var(L) t \int_{V} f_1(x)^2 \, \pi(dx) \, \zeta^2,
	\end{equation*}
	which completes the proof.
\end{proof}

\begin{proof}[\bfseries Proof of Theorem \ref{thm:fBMcase}]
	Put $A_T = T^{H_2}\ell(T^{1+\delta})^{1/2}$. By Lemma~\ref{lemma:X3*}, $\{ A_T^{-1} X_3^*(Tt) \} \fdd \{ \widetilde{\sigma}_\psi B_{H_2}(t) \}$. We show that the other two components converge to zero in probability at each fixed time on the scale $A_T$. Fix $t \geq 0$ and $\zeta \in \R$.
	
	For the small jumps, define
	\begin{equation*}
		\Psi_T(u) = \left( \frac{A_T}{T^{1+\delta}} \right)^2
		\kappa_{L_2}\left( \frac{T^{1+\delta}}{A_T} u \right).
	\end{equation*}
	By \eqref{eq:decomposition2} and $|e^{iv} - 1 - iv| \leq \min\{ v^2/2, 2|v| \}$, we have
	\begin{align*}
		|\Psi_T(u)| &\leq \frac{u^2}{2} \int_{|z| \leq 1} z^2 \,\lambda(dz), \\
		\sup_{|u| \leq K} |\Psi_T(u)| &\leq \int_{|z| \leq 1}
		\min\left\{ \frac{K^2 z^2}{2}, \frac{2K |z| A_T}{T^{1+\delta}} \right\} \,\lambda(dz)
		\longrightarrow 0
	\end{align*}
	for every $K > 0$, by dominated convergence, since $A_T / T^{1+\delta} = T^{-\alpha_\delta/2}\ell(T^{1+\delta})^{1/2} \to 0$. Since $T(T^{1+\delta}/A_T)^2 = T^{1+\alpha_\delta}/\ell(T^{1+\delta})$, \eqref{eq:int-formula} and the change of variables $s = Tw$ give
	\begin{equation*}
		C\left( \zeta ; \, A_T^{-1} X_2^*(Tt) \right)
		= \frac{T^{1+\alpha_\delta}}{\ell(T^{1+\delta})}
		\int_V \int_\R \Psi_T\left( \frac{\zeta F_{Tt}(x,Tw)}{T^{1+\delta}} \right) \,dw \,\pi(dx).
	\end{equation*}
	Lemma~\ref{lemma:bothcases} with $\beta = 2$, $m = 1$, $t_1 = t$, $\zeta_1 = \zeta$ and $\kappa \equiv 0$ gives convergence of this cumulant to zero. Thus $A_T^{-1} X_2^*(Tt) \to 0$ in probability.
	
	For the large jumps, let $r>1/H_2$ be as in the theorem. The moment condition then holds for every smaller exponent, so, since $1/H_2<1+\alpha$, we may assume that $r<1+\alpha$. Recall that it is equivalent to $\int_{|z|>1}|z|^r\,\lambda(dz)<\infty$. Since $\E L = 0$, the cumulant of $L_1$ is $\kappa_{L_1}(v) = \int_{|z| > 1} (e^{ivz} - 1 - ivz) \,\lambda(dz)$. By \eqref{eq:eiubound} and the moment assumption, $|\kappa_{L_1}(v)| \leq c |v|^r$. Since $0\leq F_{Tt}(x,s)\leq f_1(x)$ and $\int_\R F_{Tt}(x,s)\,ds=Ttf_1(x)$, we have $\int_\R F_{Tt}(x,s)^r\,ds\leq Ttf_1(x)^r$. By \eqref{eq:int-formula}, we obtain
	\begin{equation*}
		\left| C\left( \zeta ; \, A_T^{-1} X_1^*(Tt) \right) \right|
		\leq c |\zeta|^r \frac{Tt}{A_T^r} \int_V f_1(x)^r \,\pi(dx) \longrightarrow 0.
	\end{equation*}
	Indeed, the integral is finite by \eqref{eq:f1-moments-alpha} and $T / A_T^r \to 0$ since $r H_2 > 1$. Thus $A_T^{-1} X_1^*(Tt) \to 0$ in probability. The two jump components therefore converge to zero jointly at every finite set of times, and the result follows by Slutsky's theorem.
\end{proof}

\begin{proof}[\bfseries Proof of Theorem \ref{thm:1+alpha-stable}]
	Put $A_T = T^{1/(1+\alpha)}\ell^{\#}(T)^{1/(1+\alpha)}$. Since $b=0$, we have $X_3^*\equiv0$. The moment condition of the theorem holds for every smaller exponent, so we may assume that $r\leq2$. Then \eqref{eq:X1-higher-moment} holds. For each $i=1,2$ with $\lambda_i\not\equiv0$, Lemmas~\ref{lemma:X1*:2} and \ref{lemma:X2*:1}, respectively, give the limit $S_{1+\alpha}^{(i)}$ of $\{A_T^{-1}X_i^*(Tt)\}$. If $\lambda_i\equiv0$, then $\kappa_{L_i}\equiv0$ and $X_i^*\equiv0$, and we set $S_{1+\alpha}^{(i)}\equiv0$. By independence, this convergence holds jointly in finite-dimensional distributions, so the limit of $\{A_T^{-1}X^*(Tt)\}$ is the L\'evy process $S_{1+\alpha}\coloneqq S_{1+\alpha}^{(1)}+S_{1+\alpha}^{(2)}$, with independent summands.
	
	By the cumulant formulas in the proofs of Lemmas~\ref{lemma:X1*:2} and \ref{lemma:X2*:1}, we have
	\begin{equation*}
		C\left(\zeta;\,S_{1+\alpha}(1)\right)
		= \int_0^\infty \bigl(\kappa_{L_1}(\zeta y)+\kappa_{L_2}(\zeta y)\bigr)\,\nu(dy).
	\end{equation*}
	Since $\E L=0$, we have
	\begin{equation*}
		\kappa_{L_1}(v)+\kappa_{L_2}(v)
		= \int_\R (e^{ivz}-1-ivz)\,\lambda(dz).
	\end{equation*}
	The condition $\beta_{BG}<1+\alpha$ ensures integrability of $|z|^{1+\alpha}$ with respect to $\lambda$ on $\{|z|\leq1\}$, and the moment condition with $r>1+\alpha$ ensures integrability on $\{|z|>1\}$. Since $\lambda\not\equiv0$, we have $0<\int_\R |z|^{1+\alpha}\,\lambda(dz)<\infty$. Using $\nu(dy)=(1+\alpha)y^{-2-\alpha}\,dy$, we apply Lemma~\ref{lemma:stable-cumulant} with $Q=\lambda$ to obtain $S_{1+\alpha}(1) \overset{d}{=} \mS_{1+\alpha}(\widetilde{\sigma}_\alpha,\widetilde{\rho}_\alpha,0)$, with $\widetilde{\sigma}_\alpha$ and $\widetilde{\rho}_\alpha$ given by \eqref{eq:sigma-alpha}.
\end{proof}

The next lemma bounds the order of a component of $X^*$ without identifying its limit. It is used in the proof of Theorem~\ref{thm:gamma-stable}, where Assumption~\Athree{} is not available.

\begin{lemma}\label{lemma:negligible}
	Suppose that Assumption~\Afour{} holds with $\alpha \in (0,1)$ and that Assumption~\Atwo{} holds with $\beta \in (1+\alpha,2]$ satisfying $\delta\beta < \alpha_\delta$. Suppose also that $|\kappa_{L_i}(v)| \leq c |v|^\beta$ for all $v \in \R$ and some $i \in \{1,2,3\}$. If $A_T > 0$ satisfies
	\begin{equation}\label{eq:negligible:scale}
		\frac{A_T}{T^{H_\beta}\ell(T^{1+\delta})^{1/\beta}}
		\longrightarrow \infty, \quad T \to \infty,
	\end{equation}
	then $A_T^{-1}X_i^*(Tt)\overset{P}{\to} 0$
	for every $t \geq 0$.
\end{lemma}

\begin{proof}
	Fix $t \geq 0$ and $\zeta \in \R$. We first show that
	\begin{equation}\label{eq:Fbeta:bound}
		\limsup_{T \to \infty}
		\frac{1}{T^{\beta H_\beta}\ell(T^{1+\delta})}
		\int_V \int_\R F_{Tt}(x,s)^\beta \,ds\,\pi(dx) < \infty.
	\end{equation}
	Since $0 \leq F_{Tt}(x,s) \leq f_1(x)$ and $\int_\R F_{Tt}(x,s) \,ds = Tt f_1(x)$, we have $\int_\R F_{Tt}(x,s)^\beta \,ds \leq Tt f_1(x)^\beta$. Jensen's inequality and Assumption~\Atwo{} also give
	\begin{equation*}
		\int_\R F_{Tt}(x,s)^\beta \,ds
		\leq (Tt)^\beta \int_0^\infty f(x,v)^\beta \,dv
		\leq c_\beta (Tt)^\beta \omega_\delta(x)^{1+\delta\beta}.
	\end{equation*}
	Using the first bound on $\{\omega_\delta \leq T\}$ and the second on $\{\omega_\delta > T\}$, we obtain
	\begin{equation*}
		\int_V \int_\R F_{Tt}(x,s)^\beta \,ds\,\pi(dx)
		\leq Tt \int_{\{f_1 \leq T^{1+\delta}\}} f_1(x)^\beta \,\pi(dx)
		+ c_\beta (Tt)^\beta \int_{\{\omega_\delta > T\}} \omega_\delta(x)^{1+\delta\beta} \,\pi(dx).
	\end{equation*}
	
	Since $f_1 \in L^1(\pi)$ and $\beta > 1$, the integral of $(f_1 \wedge r)^\beta$ is finite for every $r > 0$. By \eqref{eq:pi_tilde:regvar} and Karamata's theorem, since $\beta > 1+\alpha$,
	\begin{align*}
		\int_{\{f_1 \leq r\}} f_1(x)^\beta \,\pi(dx)
		&\leq \int_V (f_1(x) \wedge r)^\beta \,\pi(dx) \\
		&= \beta \int_0^r u^{\beta-1} \widetilde{\pi}((u,\infty)) \,du
		\leq c r^{\beta-1-\alpha} \ell(r)
	\end{align*}
	for all sufficiently large $r$. By Tonelli's theorem, \eqref{eq:omega:tail} and Karamata's theorem, since $\delta\beta < \alpha_\delta$,
	\begin{align*}
		\int_{\{\omega_\delta > r\}} \omega_\delta(x)^{1+\delta\beta} \,\pi(dx)
		&= r^{1+\delta\beta}\pi(\{\omega_\delta > r\}) + (1+\delta\beta)\int_r^\infty u^{\delta\beta}\pi(\{\omega_\delta > u\}) \,du \\
		&\leq c r^{\delta\beta-\alpha_\delta}\ell(r^{1+\delta})
	\end{align*}
	for all sufficiently large $r$. Taking $r = T^{1+\delta}$ in the first bound and $r = T$ in the second, and using
	\begin{equation*}
		1+(1+\delta)(\beta-1-\alpha)
		= \beta+\delta\beta-\alpha_\delta
		= \beta H_\beta,
	\end{equation*}
	we obtain
	\begin{equation*}
		\int_V \int_\R F_{Tt}(x,s)^\beta \,ds\,\pi(dx)
		\leq c T^{\beta H_\beta}\ell(T^{1+\delta})
	\end{equation*}
	for all sufficiently large $T$. This proves \eqref{eq:Fbeta:bound}.
	
	By \eqref{eq:int-formula} and the bound on $\kappa_{L_i}$,
	\begin{equation*}
		\left|C\left( \zeta ; \, A_T^{-1}X_i^*(Tt) \right)\right|
		\leq c |\zeta|^\beta A_T^{-\beta}
		\int_V \int_\R F_{Tt}(x,s)^\beta \,ds\,\pi(dx).
	\end{equation*}
	The right-hand side tends to zero by \eqref{eq:Fbeta:bound} and \eqref{eq:negligible:scale}. Thus, $A_T^{-1}X_i^*(Tt)\overset{P}{\to} 0$.
\end{proof}

\begin{proof}[\bfseries Proof of Theorem \ref{thm:gamma-stable}]
	Put $A_T = T^{1/\gamma}k^{\#}(T)^{1/\gamma}$. By Lemma~\ref{lemma:X1*:1}, $\{A_T^{-1}X_1^*(Tt)\} \fdd \{S_\gamma(t)\}$. It remains to show that the other two components converge to zero.
	
	\emph{(i)} The processes $X_2$ and $X_3$ satisfy the standing assumptions, and their L\'evy seeds are centered and have finite variance. Since $f_1\in L^2(\pi)$, Theorem~\ref{thm:BMcase} gives convergence on the scale $T^{1/2}$ for both integrated components. As $\gamma<2$, we have $T^{1/2}/A_T\to 0$, and therefore $A_T^{-1}X_i^*(Tt)\overset{P}{\to} 0$.
	
	\emph{(ii)} For $i = 2,3$, we have $|\kappa_{L_i}(v)| \leq c|v|^2$. Since $1/\gamma > H_2$, we have 
	\begin{equation*}
		A_T/(T^{H_2}\ell(T^{1+\delta})^{1/2}) \to \infty.
	\end{equation*}
	Lemma~\ref{lemma:negligible} with $\beta = 2$ gives the desired convergence for both components.
	
	\emph{(iii)} By \eqref{eq:pi_tilde:regvar}, the moment of $f_1$ on $\{f_1 > 1\}$ is infinite at every order strictly greater than $1+\alpha$. Since \eqref{eq:X1*:assump} gives a finite moment of order $\gamma+\varepsilon$ on this set, we have $\gamma < 1+\alpha$. Lemma~\ref{lemma:X2*:1} gives the limit of the small-jump component on the scale $T^{1/(1+\alpha)}\ell^{\#}(T)^{1/(1+\alpha)}$. Since $\gamma < 1+\alpha$, we have
	\begin{equation*}
		\frac{T^{1/(1+\alpha)}\ell^{\#}(T)^{1/(1+\alpha)}}{A_T}
		\longrightarrow 0.
	\end{equation*}
	
	\emph{(iv)} By Assumption~\Asix{} and \eqref{eq:kappaL2:stable-bound}, $|\kappa_{L_2}(v)| \leq c|v|^\beta$. Since $\gamma H_\beta < 1$,
	\begin{equation*}
		A_T/(T^{H_\beta}\ell(T^{1+\delta})^{1/\beta}) \to \infty.
	\end{equation*}
	Lemma~\ref{lemma:negligible} gives $A_T^{-1}X_2^*(Tt) \overset{P}{\to} 0$ for every $t \geq 0$.
\end{proof}

\begin{proof}[\bfseries Proof of Theorem \ref{thm:beta-stable}]
	Put $A_T = T^{H_\beta}\ell(T^{1+\delta})^{1/\beta}$. By Lemma~\ref{lemma:psi:Gt}(i), $\psi$ is locally absolutely continuous on $\R$ and satisfies \eqref{eq:psi-derivative}. Proposition~\ref{prop:Zbeta} therefore ensures that the stochastic integral defining $Z_{\alpha,\beta}$ is well defined. By Lemma~\ref{lemma:X2*:2}, $\{ A_T^{-1} X_2^*(Tt) \} \fdd \{ Z_{\alpha,\beta}(t) \}$. Since $b = 0$, we have $X_3^* \equiv 0$.
	
	Fix $t \geq 0$ and $\zeta \in \R$. Let $r>1/H_\beta$ be as in the theorem. Since $1/H_\beta<1+\alpha$, we may assume that $r<1+\alpha$, as in the proof of Theorem~\ref{thm:fBMcase}. The estimate for the large jumps in that proof gives
	\begin{equation*}
		\left| C\left( \zeta;\, A_T^{-1} X_1^*(Tt) \right) \right|
		\leq c |\zeta|^r \frac{Tt}{A_T^r} \int_V f_1(x)^r \,\pi(dx) \longrightarrow 0,
	\end{equation*}
	since $rH_\beta > 1$ and the integral is finite by \eqref{eq:f1-moments-alpha}. Thus $A_T^{-1} X_1^*(Tt) \overset{P}{\to} 0$ for every $t \geq 0$.
\end{proof}


\end{document}